\documentclass[11pt,a4paper]{amsart}
\usepackage{amssymb}
\usepackage[margin=26mm]{geometry}
\usepackage[hidelinks,unicode]{hyperref}
\hypersetup{pdftitle={The Strong Oort Conjecture in Odd Characteristic},pdfauthor={Taro Hayashi}}
\theoremstyle{definition}
\newtheorem{theorem}{Theorem}[section]
\newtheorem{lemma}[theorem]{Lemma}
\newtheorem{proposition}[theorem]{Proposition}

\newtheorem{corollary}[theorem]{Corollary}
\newcommand{\ord}{\operatorname{ord}}
\newcommand{\Pic}{\operatorname{Pic}}
\newcommand{\red}{\operatorname{red}}

\newcommand{\kk}{\kappa}
\newcommand{\rc}{r_{\mathrm c}}
\newcommand{\rs}{r_{\mathrm s}}
\newcommand{\inr}{\mathrm{in}}
\newcommand{\outr}{\mathrm{out}}

\newcommand{\pa}{\varpi}
\newcommand{\QQ}{\mathbb{Q}}
\newcommand{\PP}{\mathbb{P}}
\newcommand{\Frac}{\operatorname{Frac}}

\title[The Strong Oort Conjecture in Odd Characteristic]{The Strong Oort Conjecture in Odd Characteristic}
\author{Taro Hayashi}
\address{Department of Mathematical Sciences, Ritsumeikan University,
1--1--1 Nojihigashi, Kusatsu, Shiga 525--8577, Japan}
\email{haya4taro@gmail.com}
\thanks{ORCID: \href{https://orcid.org/0009-0005-0145-8042}{0009-0005-0145-8042}.}
\subjclass[2020]{Primary 14H37, 12F10; Secondary 14H30, 11S15, 14G22}
\keywords{Local Oort groups, Strong Oort Conjecture,
dihedral groups, local lifting problem, wild ramification,
intersection multiplicities}
\date{}
\begin{document}
\begin{abstract}
We give a proof of the Strong Oort Conjecture in odd characteristic and a complete classification of local Oort groups. Let $k$ be an algebraically closed field of characteristic $p>2$. We show that the local Oort groups for $k$ are precisely the cyclic groups and the dihedral groups of order $2p^n$ with $n\ge1$. By the local--global principle, a finite group is an Oort group for $k$ if and only if each of its cyclic-by-$p$ subgroups is cyclic or dihedral of this form. The key step is to establish the dihedral local lifting conjecture for every odd prime $p$ and every $n\ge1$. The argument proceeds by induction on $n$ and treats every reduced final upper jump. Using polynomial representatives of Kummer characters, we express the depth in terms of coefficient valuations. A norm calculation and an analysis of boundary intersection multiplicities give a recurrence for the lengths of solution schemes. This positivity gives the required existence at each induction step.
\end{abstract}
\maketitle

\section{Introduction}
Let $k$ be an algebraically closed field of characteristic $p>0$.
The local lifting problem asks whether a faithful action of a finite
group on $k[[z]]$ lifts to characteristic zero. A finite group is
\emph{cyclic-by-$p$} if it has a normal Sylow $p$-subgroup with cyclic
quotient. Such a group is a \emph{local Oort group} for $k$ if every
faithful local action lifts.
Oort \cite[\S~I.7]{Oort} asked whether every automorphism of a smooth
projective curve over $k$ lifts to characteristic zero. 
The local--global
principle reduces the lifting of a given action on a curve to the
lifting of its inertia actions on completed local rings
\cite[Theorem~3.1]{OSurvey}. 
In the cyclic case, Sekiguchi, Oort and
Suwa \cite{SOS} treated covers of degree $p$, and Green and Matignon
\cite{GM} treated the case of degree $p^2$. The work of Obus and
Wewers \cite{OW} and Pop \cite{Pop} established the Oort conjecture
for all cyclic groups.
Suppose $p>2$. Chinburg, Guralnick and Harbater
\cite[Theorem~3.3]{CGH} showed that every local Oort group is
cyclic or dihedral of order $2p^n$ for some $n\ge1$.
By \cite[Theorem~2.1 and Corollary~2.3]{CGHglobal},
the Strong Oort Conjecture in odd characteristic
(\cite[Conjecture~1.2]{CGH}) is equivalent to the assertion
that every dihedral group of order $2p^n$ with $n\ge1$
is a local Oort group for $k$.
We prove this assertion.

\begin{theorem}\label{main}
Let $k$ be an algebraically closed field of characteristic $p>2$.
For $n\ge1$, let $D_{p^n}=C_{p^n}\rtimes C_2$ be the dihedral group of order $2p^n$. 
Every faithful action
$D_{p^n}\hookrightarrow\operatorname{Aut}_k(k[[z]])$
lifts to an action
$D_{p^n}\hookrightarrow\operatorname{Aut}_R(R[[Z]])$
over a complete discrete valuation ring $R$ of mixed characteristic finite over $W(k)$.
\end{theorem}

We obtain the following classification, which answers
\cite[Question~1.3]{CGHKGB} in odd characteristic.
\begin{corollary}\label{cor:local-oort}
Let $k$ be an algebraically closed field of characteristic $p>2$. A finite group $G$ is a local Oort group for $k$ if and only if it is cyclic or dihedral of order $2p^n$ for some $n\ge1$.
\end{corollary}
\begin{proof}
The necessary condition is \cite[Theorem~3.3]{CGH}.
Since $k$ is algebraically closed, every cyclic group is a local Oort
group for $k$ by the cyclic Oort theorem \cite[Theorem~1.1]{Pop}.
For dihedral groups of order $2p^n$, the assertion follows from
Theorem~\ref{main}.
\end{proof}

A finite group $G$ is an Oort group for $k$ if every faithful action of $G$ on a smooth connected projective curve over $k$ lifts to characteristic zero. 
For $p>2$, the Strong Oort Conjecture of Chinburg, Guralnick and
Harbater \cite[Conjecture~1.2]{CGH} predicts that the cyclic-by-$p$
Oort groups are precisely the groups in Corollary~\ref{cor:local-oort}.
As in \cite{CGHglobal}, we call a finite group an \emph{$O$-group}
for $p$ if each of its cyclic-by-$p$ subgroups is cyclic or dihedral
of order $2p^n$ for some $n\ge1$.

\begin{corollary}[Strong Oort conjecture in odd characteristic]\label{cor:global-oort}
Let $k$ be an algebraically closed field of characteristic $p>2$
and let $G$ be a finite group.
Then $G$ is an Oort group for $k$ if and only if it is an $O$-group for $p$.
In particular, a cyclic-by-$p$ group is an Oort group for $k$ if and only if
it is cyclic or isomorphic to $D_{p^n}$ for some $n\ge1$.
\end{corollary}
\begin{proof}
The local--global principle \cite[Theorem~3.1]{OSurvey}
tests a given action at its ramification points.
For all actions of $G$, \cite[Theorem~2.4, (i)$\Leftrightarrow$(iii)]{CGH}
gives the group criterion. Namely, $G$ is an Oort group for $k$
if and only if every cyclic-by-$p$ subgroup of $G$ is a local
Oort group for $k$.
By Corollary~\ref{cor:local-oort}, this is equivalent to $G$
being an $O$-group for $p$. If $G$ itself is cyclic-by-$p$,
then $G$ is one of the subgroups in the definition of an $O$-group.
Conversely, every subgroup of a cyclic group or of $D_{p^n}$
is cyclic or dihedral of order $2p^i$ for some $i\ge1$.
\end{proof}

Together with the group-theoretic characterization of $O$-groups in \cite[Theorem~2.4]{CGHglobal}, Corollary~\ref{cor:global-oort} determines the global Oort groups in odd characteristic.

We write $u_1,\ldots,u_n$ for the upper jumps of the extension
$k((z))/k((z))^{C_{p^n}}$.
Chinburg, Guralnick and Harbater
\cite[Theorem~1.2]{CGHKGB} showed that the Katz--Gabber--Bertin
(KGB) obstruction vanishes for every local $D_{p^n}$-action.
The erratum \cite{CGHerr} corrects \cite[Theorem~1.5]{CGHKGB}
and leaves the dihedral assertion at the beginning of
\cite[Proposition~17.2]{CGHKGB} unchanged.
Equivalently, the criterion in \cite[Proposition~1.6 and
Remark~1.10]{O} holds because $u_1\equiv-1\pmod 2$.
Theorem~\ref{main} is the dihedral case of Obus's conjecture that this obstruction suffices to decide liftability for groups with
cyclic Sylow $p$-subgroups \cite[Conjecture~1.9 and Remark~1.10]{O}.
Bouw and Wewers \cite{BW} proved the case $n=1$ using Hurwitz trees.
Bouw, Wewers and Zapponi \cite[Theorem~2.1]{BWZ} subsequently
gave a lifting criterion for 
$C_p\rtimes C_m$ with $p\nmid m$.
For higher powers of $p$, Obus \cite[Theorem~1.14]{O} gave a
sufficient condition in terms of isolated differential data.
His results include $D_9$, the case $n=2$ with $u_1\equiv1\pmod p$,
and, for arbitrary $n$, all actions with 
$u_i\equiv p^{i-1}\pmod{2p}$
for every $i$ \cite[Corollaries~1.18--1.20]{O}.
Dang, Das, Karagiannis, Obus and Thatte \cite[Theorem~1.3]{D} proved that $D_{25}$ and $D_{27}$ are local Oort groups.
Kalita and Ray \cite[Theorems~1.1--1.3]{KR} proved the case $n=2$
for every odd prime. 
For arbitrary $n$ they proved lifting when $u_i\equiv-1\pmod{2p}$ for all $i$. 
For $p=3$ they also treated
the case $u_i\equiv5\pmod6$ for $2\le i<n$ and $3\nmid u_n$.
Theorem~\ref{main} allows every admissible sequence of upper jumps.

Kontogeorgis and Terezakis \cite[\S5.1]{KT} proposed
a $D_{125}$-action in characteristic five as a counterexample
to the local lifting conjecture.
Dang and Vasiu
\cite[Theorems~1.2 and~1.5(2) and Example~14.5]{DV}
showed that the proposed representation-theoretic obstruction
vanishes.
Their result does not by itself establish the existence
of a lift of the local action.
See also \cite[\S1.1]{KR}.

\subsection{Outline of the proof}
We proceed by induction on $n$. Obus's reduction of upper jumps
\cite[Proposition~1.11]{O} reduces the induction step to extending
a fixed cyclic cover of degree $p^{n-1}$ with final upper jump $U$
to one of degree $p^n$ with final upper jump 
\[pU+2e,\qquad 0\le e\le p-1.\]
The induction retains 
the chosen cyclic generator, 
the reduction character in a common coordinate, the involution, 
and a strict bound on the valuations of all branch points of the cyclic cover.
For $n=2$, Kalita and Ray
\cite[Lemmas~3.4, 3.6 and~7.1]{KR} use finiteness and flatness
to lift the moment equations without a nonsingularity assumption
on their Jacobian. For the auxiliary parameters in
\cite[Lemma~6.1]{KR}, they use the invertible Jacobian of
\cite[Lemma~5.3]{KR}.
We combine finite flatness for the moment equations with radius
minimization to construct a reference cover with jump $pU$,
leaving the last Witt coordinate of its reduction unspecified.
The difference between a candidate cover and the reference cover is 
a Kummer character of order dividing $p$. 
We represent this difference by a
polynomial and express the prescribed reduction in terms of its
coefficients. 
The resulting system has as many equations as unknowns.
The algebra defined by these equations is finite-dimensional,
and its dimension is independent of the admissible target coefficients.

We prove that a suitable tuple of exponents gives positive length
at each level $e$ (Theorem~\ref{positive}).
To compare levels $e$ and $e-1$, we take the highest target
coefficient $z_0$ as the parameter in \eqref{last}.
For $r=v(z_0)/2$ in a fixed interval, the solutions in an
enlarged polydisk fall into two classes.
The solutions with $\min_i v(x_i)>r$ have the same total
length as the solutions for an ordinary target.
We call those with $\min_i v(x_i)=r$ boundary solutions.
We compute the norm of $\prod_i x_i$ in two ways.
The valuations of the $x_i$ give a weighted count of the
solutions, and setting $x_i=0$ relates the zeros of the norm
to the equations at level $e-1$.
For the tuples chosen in Theorem~\ref{positive} with $e\ge2$,
exactly two of the $x_i$ have valuation $r$ at each boundary solution.
Deleting both entries relates the boundary contribution to
level $e-2$ and gives a recurrence for the normalized lengths.
The resulting length formula gives a solution for every prescribed
reduction and completes the induction.

\section{The fixed cyclic quotient and ramification bounds}
\label{sec:depth}

\subsection{Reduction of the jumps and choice of coordinate}

Let $u_1,\ldots,u_n$ be the upper jumps with respect to
$C_{p^n}$. In the notation of \cite[Theorem~1.1 and Lemma~3.6]{OP},
our $u_i$ are the jumps of the cyclic subextension, twice the
corresponding jumps of the full extension. The action of $C_2$
on $C_{p^n}$ is faithful, hence $m=2$ and $m'=1$ there.
Conditions (b) and (d) of that theorem give
$\gcd(2,u_1)=1$ and $u_i\equiv u_1\pmod 2$.
Put $\tilde u_0=0$ and choose
$\tilde u_i\equiv u_i\pmod{2p}$ with
\[
p\tilde u_{i-1}\le\tilde u_i<p\tilde u_{i-1}+2p.
\]
Since the KGB obstruction vanishes for $D_{p^n}$ by
\cite[Theorem~1.2]{CGHKGB}, \cite[Proposition~1.11]{O}
reduces the problem to proving lifting for every action with upper jumps
$\tilde u_1,\ldots,\tilde u_n$ over every algebraically closed
field of characteristic $p$.
We fix one such action and write $u_i$ instead of $\tilde u_i$.
We do not assume that $p\nmid u_i$ for $i>1$.

Fix a generator of $C_{p^n}$ and use its images in all cyclic
quotients. 
Let $s$ be a parameter of $k[[z]]^{D_{p^n}}$.
Since $p\ne2$, the extension
\[
 k[[z]]^{D_{p^n}}\subset k[[z]]^{C_{p^n}}
\]
is a tame quadratic extension of complete discrete valuation rings
with algebraically closed residue field $k$.
We can therefore choose a parameter $x$ of $k[[z]]^{C_{p^n}}$
such that $s=x^2$. The involution acts by
\[
 x\mapsto-x.
\]
For the degree-$p$ cover, we apply
\cite[Claim~4.1 and Lemma~4.2]{O}, which allows us to
change the parameter of $k[[x^2]]$.
We make this change once and use the resulting parameter
throughout the tower.
Let $x^2a(x^2)$ be the new parameter of $k[[x^2]]$,
where $a(x^2)\in k[[x^2]]^\times$.
Since $p\ne2$ and $k$ is algebraically closed,
Hensel's lemma gives an element
$b(x^2)\in k[[x^2]]^\times$ such that
$b(x^2)^2=a(x^2)$.
Setting $x'=xb(x^2)$, we obtain a new parameter of $k[[x]]$
satisfying
\[
 (x')^2=x^2a(x^2),\qquad x'(-x)=-x'(x).
\]
We continue to denote this parameter by $x$.
In this common parameter, write the standard Artin--Schreier--Witt
representative of the full marked character as
\[
 (f_1(x^{-1}),\ldots,f_n(x^{-1})),\qquad
 f_i(S)\in k[S].
\]
Each $f_i$ has no constant term and has only exponents prime to $p$.
Since the involution conjugates the chosen cyclic generator to its
inverse, \cite[Proposition~4.3]{OP}, applied with the variable
$x^{-1}$ and $m=2$, gives $f_i(-S)=-f_i(S)$ for every $i$.
For $1\le i\le n$, let
\[
 \bar\chi_i\in H^1(k(x),\mathbb Z/p^i)
\]
be the character represented by $(f_1(x^{-1}),\ldots,f_i(x^{-1}))$. For $i\ge2$, these choices give
\[p\bar\chi_i=\bar\chi_{i-1},\]
with the usual identification of
the cyclic quotient. The associated cyclic covers of
$\mathbb P^1_k$ are branched only at $x=0$. Composing each
cover with $x\mapsto x^2$ gives the Katz--Gabber cover of the
corresponding quotient action \cite[Theorem~1.4.1 and Corollary~1.4.12]{Katz},
\cite[Claim~4.1]{O}.

\subsection{Common setting for the induction}\label{sec:setting}
Let $K_0$ be a finite extension of $\operatorname{Frac}W(k)$
containing all $p^n$th roots of unity. We enlarge $K_0$ by finite
extensions as necessary. Its residue field remains $k$.
Let $v$ be the valuation normalized by $v(p)=1$, extended to
$\overline{K_0}$, with $v(0)=+\infty$. We write $\mathcal O$ for
the valuation ring of the constant field in use and $|\cdot|$ for
the corresponding absolute value. 
Put 
\[c_p=\frac{1}{p-1}.\]
Choose an affine coordinate $T$ on $\mathbb P^1_{K_0}$ that reduces
to the fixed coordinate $x$ on $\mathbb P^1_k$. We use this
coordinate on the base of every cover in the tower and write
$K_0(T)$ for the function field of $\mathbb P^1_{K_0}$.
For each $1\le i\le n$, we construct a cyclic cover of
$\mathbb P^1_{K_0}$ of degree $p^i$ with good reduction whose
special fiber is the cover defined by $\bar\chi_i$.
We lift the chosen cyclic generator and the involution, with
the latter acting on the base by 
\[T\mapsto-T.\]
We require every branch point $T=\eta$ of this cover to satisfy
$v(\eta)>c_p/u_i$.
Write $\chi_i$ for the character of the degree-$p^i$ lift.
Using the chosen generators, we require
\[
 \overline{\chi_i}=\bar\chi_i\quad(1\le i\le n),\qquad
 p\chi_i=\chi_{i-1}\quad(2\le i\le n),
\]
where the second equality is taken after a common finite constant
extension.

Since the KGB obstruction vanishes for $D_p$ by
\cite[Theorem~1.2]{CGHKGB}, the case $i=1$ follows from
\cite[Claim~4.1 and Lemma~4.2]{O}.
More precisely, \cite[Lemma~4.2]{O} gives a cyclic cover
\'etale outside the open disk $\{v(T)>1/(u_1(p-1))\}$.
Thus every branch point $T=\eta$ satisfies the strict inequality
$v(\eta)>c_p/u_1$.

For the rest of the proof, suppose that $n\ge2$ and fix the cyclic
cover of degree $p^{n-1}$ constructed by induction. After enlarging
$K_0$ if necessary, we may assume that this cover and its chosen
group action are defined over $K_0$. Let
\[
 \psi\in H^1(K_0(T),\mathbb Z/p^{n-1})
\]
be the character of this fixed cover, with its chosen cyclic
generator. Put
\[
 U=u_{n-1},\qquad \alpha=pc_p,\qquad \rc=\frac{c_p}{U}.
\]
By the induction hypothesis, the following conditions hold.
\begin{enumerate}
\item[(a)] The cover has good reduction. Its reduction is the
cover defined by $\bar\psi=\bar\chi_{n-1}$, branched only at $x=0$
with upper jumps $u_1,\ldots,u_{n-1}$.
\item[(b)] The chosen involution $\tau$ lifts the prescribed
involution and conjugates every element of the cyclic Galois
group to its inverse. It acts on the base by $T\mapsto-T$.
We also write $\tau$ for this involution of the base.
\item[(c)] Every branch point $T=\eta$ of the fixed cover satisfies
$v(\eta)>\rc$.
\end{enumerate}
These assumptions on $\psi$ will be used throughout the proof.
For $1\le j\le n-1$, put
\[
 \psi_j=p^{n-1-j}\psi.
\]
Here and below we identify the quotient characters using the
chosen cyclic generators. In particular, $\psi_{n-1}=\psi$.
The reduction of jumps and their oddness give
$u_n=pU+2e$ for some integer $0\le e<p$. For every integer
$0\le e<p$, put
\[
 M_e=pU+2e,\qquad d_e=\frac{M_e-U}{2}.
\]
For the given jump $u_n$, the value of $e$ is uniquely determined.
In what follows, we consider every integer $0\le e<p$.

Put $X=T^{-1}$. For $B\in K_0(T)^\times$ and $1\le j\le n$, let
$\kk_j(B)$ denote the Kummer character associated with
\[
 z^{p^j}=B.
\]
We choose compatible roots of unity using the fixed cyclic
generators and write the characters additively. Then
$p\kk_j(B)=\kk_{j-1}(B)$ for $j\ge2$ and $p\kk_1(B)=0$.
For any finite set of rational numbers $s$, choose
multiplicatively compatible elements $\pa_s$ with
\[v(\pa_s)=s,\qquad \pa_{c_p}=\lambda=\zeta_p-1,\]
where $\zeta_p$ is a primitive $p$th root of unity.
Here multiplicative compatibility means that
$\pa_{s+s'}=\pa_s\pa_{s'}$ whenever the indicated constants are used.
We may make a finite constant extension to choose them.

For a rational radius $r\ge0$, let $v_r$ be the Gauss valuation
on $K_0(T)$ given on nonzero polynomials by
\[
 v_r\left(\sum_i c_iT^i\right)=\min_i\{v(c_i)+ir\}.
\]
In particular, $v_r(T)=r$. After a finite constant extension,
we may assume that $\pa_r\in K_0$. Since $v_r(T/\pa_r)=0$,
we can take the residue $t=\overline{T/\pa_r}$.
This element is transcendental over $k$ and generates the residue
field $k(t)$ of $v_r$ over $k$. For $r=0$, we have $\pa_0=1$
and $t=x$. For $r>0$, the residue of $T$ itself is zero.

\subsection{Kummer equations}
We first choose a Kummer representative of the fixed character
$\psi$ in the setting of \S\ref{sec:setting}.
For the branch counts and pole estimates below we use
\cite[Corollaries~5.13(i) and~5.15]{OW}.
The corrected vanishing cycles formula in
\cite[Proposition~2.7 and Remark~2.11]{OWS} gives
\cite[Corollaries~5.13 and~5.14]{OW}, and the latter corollary
together with \cite[Remark~5.8(ii)]{OW} gives the pole
estimate in \cite[Corollary~5.15]{OW}.

\begin{lemma}\label{fixedkummer}
After a finite extension of $K_0$, the cover associated with
$\psi$ has a Kummer equation
\[
 Y^{p^{n-1}}=A(T),\qquad
 A(T)\in K_0(T)^\times,\qquad A(-T)=A(T)^{-1}.
\]
Its $U+1$ branch points occur in pairs $\{\eta_i,-\eta_i\}$,
and we can write
\[
 A(T)=\prod_{i=1}^{(U+1)/2}
 \left(\frac{1-\eta_iX}{1+\eta_iX}\right)^{b_i},
 \qquad b_i\in\mathbb Z.
\]
Moreover, the involution acts by $Y\mapsto Y^{-1}$
and the chosen cyclic generator acts by $Y\mapsto\zeta Y$,
where $\zeta$ is a primitive $p^{n-1}$th root of unity.
\end{lemma}
\begin{proof}
By good reduction and \cite[Corollary~5.13(i)]{OW},
the number of branch points on the generic fiber is $U+1$.
Let $B(T)\in K_0(T)^\times$ be a Kummer representative
of $\psi$.
Since $\tau^*\psi=-\psi$, there exists
$H_0(T)\in K_0(T)^\times$ such that
\[
 B(-T)B(T)=H_0(T)^{p^{n-1}}.
\]
For every geometric point $P$ of $\mathbb P^1$, we have
$\ord_P(B(-T))=\ord_{-P}(B(T))$, where $-P$
is the image of $P$ under $T\mapsto-T$.
Taking orders at $P$, we obtain
\[
 \ord_P(B)+\ord_{-P}(B)\equiv0\pmod{p^{n-1}}.
\]
Since $-0=0$, $-\infty=\infty$, and $p$ is odd, we obtain
\[
 \ord_0(B)\equiv\ord_\infty(B)\equiv0
 \pmod{p^{n-1}}.
\]
Hence neither $0$ nor $\infty$ is a branch point,
and the branch points occur in pairs $\{\eta_i,-\eta_i\}$.
After a finite extension of $K_0$, we may assume that
all branch points are rational over $K_0$.
Choose integers $b_i$ such that
\[
 b_i\equiv\ord_{\eta_i}(B)\pmod{p^{n-1}},
\]
and put
\[
 A(T)=\prod_{i=1}^{(U+1)/2}
 \left(\frac{1-\eta_iX}{1+\eta_iX}\right)^{b_i}.
\]
By the choice of the $b_i$ and the congruence at opposite points,
$\ord_P(B/A)\equiv0\pmod{p^{n-1}}$ for every geometric point $P$.
Thus $\operatorname{div}(B/A)=p^{n-1}D$ for a divisor $D$ on
$\mathbb P^1_{K_0}$ of degree zero.
Since $\Pic^0(\mathbb P^1_{K_0})=0$, we have
\[
 B/A=cH^{p^{n-1}}
\]
for some $c\in K_0^\times$ and $H\in K_0(T)^\times$.
Extending $K_0$ further if necessary, we may assume that
$c$ is a $p^{n-1}$th power.
Thus the cover is defined by 
\[Y^{p^{n-1}}=A(T),\quad \text{and }\quad  A(-T)=A(T)^{-1}.\]
Since
$\tau(Y)^{p^{n-1}}=A(-T)=A(T)^{-1}=Y^{-p^{n-1}}$,
we have 
\[\tau(Y)=\frac{\zeta^b}{Y}\] for some integer $b$,
where $\zeta$ is a primitive $p^{n-1}$th root of unity
corresponding to the chosen cyclic generator.
Since $p$ is odd, we can choose an integer $a$ such that
$2a+b\equiv0\pmod{p^{n-1}}$.
Put $Y'=\zeta^aY$. Since $2a+b\equiv0\pmod{p^{n-1}}$,
we have
\[
 \tau(Y')=\frac{\zeta^{2a+b}}{Y'}=(Y')^{-1}.
\]
If $\sigma_0$ is the chosen cyclic generator, then
$\sigma_0(Y')=\zeta Y'$. We use $Y'$ as the new $Y$.
\end{proof}

We fix the representative $A(T)$ of Lemma~\ref{fixedkummer}.
Thus $\psi=\kk_{n-1}(A)$. We call the $U+1$ branch points of
this fixed cover the old branch points.
A lift with good reduction and final upper jump $M_e$ must have
$M_e+1$ branch points. Since the fixed cover has $U+1$ branch points,
the number of new branch points must be
\[
 (M_e+1)-(U+1)=2d_e.
\]
If $B$ represents the degree-$p^n$ character, then at a new branch
point $P$ the character $\kk_n(B)$ is ramified but its quotient
$\kk_{n-1}(B)$ is unramified. Thus
\[
 \ord_P(B)\equiv0\pmod{p^{n-1}},\qquad
 \ord_P(B)\not\equiv0\pmod{p^n}.
\] As in Lemma~\ref{fixedkummer}, the exponents at opposite
points of a dihedral lift are negatives of each other modulo $p^n$. By interchanging the two points in each pair
if necessary, we can take these exponents to be $p^{n-1}a_i$ and
$-p^{n-1}a_i$ with
\[
 \mathcal A=\{1,\ldots,(p-1)/2\},\qquad a_i\in\mathcal A.
\]
For an integer $0\le e<p$, choose an ordered tuple
$\mathbf a=(a_1,\ldots,a_{d_e})\in\mathcal A^{d_e}$ and let
\[
 x_1,\ldots,x_{d_e}\in\overline{K_0},\qquad
 v(x_i)>0\quad(1\le i\le d_e).
\]
We allow $x_i=0$, $x_i=\pm x_j$ for $i\ne j$, and coincidences
of the points $\pm x_i$ with old branch points. Over a finite
extension containing all the $x_i$, define
\begin{equation}\label{chi}
 \chi=\kk_n(A)+\kk_1(G),\qquad
 G(X)=\prod_{i=1}^{d_e}
 \left(\frac{1-x_iX}{1+x_iX}\right)^{a_i}.
\end{equation}
Unless otherwise stated, $\chi$ denotes a character of this form,
with $e$, $\mathbf a$, and the $x_i$ as specified above.
Each statement specifies the relevant integer $e$ and tuple $\mathbf a$.

\begin{lemma}\label{candidate}
For any character $\chi$ in \eqref{chi}, we have $p\chi=\psi$,
$\tau^*\chi=-\chi$, and $\chi$ has order $p^n$.
The cyclic cover associated with $\chi$ is defined by
\[
 Z^{p^n}=A(T)G(X)^{p^{n-1}}.
\]
\end{lemma}
\begin{proof}
Since $p\kk_1(G)=0$, we have
\[
 p\chi=\kk_{n-1}(A)=\psi.
\]
Since $\psi$ has order $p^{n-1}$ and $p^n\chi=0$,
the order of $\chi$ is $p^n$.
Since $A(-T)=A(T)^{-1}$ and $G(-X)=G(X)^{-1}$, we obtain
\[
 \tau^*\chi=\kk_n(A^{-1})+\kk_1(G^{-1})=-\chi.
\]
The defining equation follows from
$\chi=\kk_n(AG^{p^{n-1}})$.
\end{proof}

The points $\pm x_i$ need not be branch points of the cover
associated with $\chi$. We seek values of $x_i$ for which $\chi$
has good reduction and realizes the prescribed action in
characteristic $p$.

\subsection{Ramification facts}
We use Kato's refined Swan conductor \cite{KatoS} with the
normalizations of \cite[\S3]{W} and \cite[\S5.3]{OW}.
For a Kummer character $\theta$ of $p$-power order, let
$\delta_\theta(r)$ denote its depth Swan conductor at the Gauss
valuation $v_r$. If $\delta_\theta(r)>0$, let $\omega_\theta(r)$
denote its differential Swan conductor on $\PP^1_k$ with
coordinate $t$. In the coordinate $t=\overline{T/\pa_r}$, the reduction of a branch
point $T=\eta$ at radius $r$ is
\[
 \red_r(\eta)=
 \begin{cases}
 \overline{\eta/\pa_r} & (v(\eta)\ge r),\\
 \infty & (v(\eta)<r).
 \end{cases}
\]
We denote the Cartier operator by $\mathcal C$.
We work at rational radii and use continuity to extend slope
bounds to real radii. The next lemma applies to an arbitrary
character $\theta$ satisfying its stated hypothesis, independently
of the fixed quotient $\psi$.

\begin{lemma}\label{ram-slopes}
Let $\theta$ be a Kummer character of $p$-power order over
$K_0(T)$. Suppose that all branch points of the cover
associated with $\theta$ lie in the open unit disk
$\{v(T)>0\}$.
Then the following hold.
\begin{enumerate}
\item[(i)]
The function $\delta_\theta$ is continuous and piecewise
linear with rational breakpoints.

\item[(ii)]
Let $r\in\QQ_{>0}$ with $\delta_\theta(r)>0$. Then
\[
 \delta_\theta'(r-)=1+\ord_\infty\omega_\theta(r),
 \qquad
 \delta_\theta'(r+)=-1-\ord_0\omega_\theta(r).
\]
Moreover, for each $a\in k$, we have
\[
 \ord_a\omega_\theta(r)\ge -n_a(r),
\]
where $n_a(r)$ is the number of distinct branch points
reducing to $a$.

\item[(iii)]
Let $r\in\QQ_{>0}$ with $\delta_\theta(r)>0$.
If all branch points have valuation at least $r$,
then $\omega_\theta(r)$ is regular at infinity.

\item[(iv)]
Let $r\in\QQ_{>0}$. If no branch point has valuation $r$, then
\[
 \delta_\theta'(r+)\ge\delta_\theta'(r-).
\]
\end{enumerate}
\end{lemma}

\begin{proof}
Since all branch points lie in the open unit disk, $\theta$
is admissible in the sense of \cite[Definition~5.2]{OW}.
Assertion (i) follows from \cite[Proposition~5.10]{OW}.
For $r>0$ with $\delta_\theta(r)>0$, the two slope formulas in (ii)
follow from \cite[Corollary~5.11]{OW}, and the pole bound follows
from \cite[Corollary~5.15]{OW}, with the correction explained
in \cite[Proposition~2.7 and Remark~2.11]{OWS}.
To prove (iii), choose $a\in k$ outside the finite set of
reductions of the branch points in the coordinate
$t=\overline{T/\pa_r}$, and choose an integral lift $\widetilde a$.
Use the coordinate change
\[
 T'=\frac{\pa_r^2}{T-\pa_r\widetilde a},\qquad t'=\frac{1}{t-a}.
\]
For each branch point $T=\eta$, the assumption $v(\eta)\ge r$
and the choice of $a$ give
\[
 v\left(\frac{\pa_r^2}{\eta-\pa_r\widetilde a}\right)=r,
 \qquad \overline{T'/\pa_r}=\frac{1}{\red_r(\eta)-a}\ne0.
\]
In particular the cover is still admissible, since $r>0$.
The fractional linear transformation on $T/\pa_r$ has integral
coefficients and unit determinant. It fixes the Gauss valuation
and induces $t'=1/(t-a)$ on the residue field. Thus the depth is
unchanged and functoriality of the refined Swan conductor identifies
the two differentials by $t=a+1/t'$ and $dt=-t'^{-2}\,dt'$.
Since no branch point reduces to $t'=0$, part~(ii) gives regularity
there, which is regularity at $t=\infty$.
To prove (iv), first suppose that $\delta_\theta(r)>0$.
Since no branch point has valuation $r$, we have $n_a(r)=0$
for every $a\in k^\times$. By (ii), $\omega_\theta(r)$ is regular
at every such point. Since
$\deg\operatorname{div}(\omega_\theta(r))=-2$, we obtain
\[
 \ord_0\omega_\theta(r)+\ord_\infty\omega_\theta(r)\le -2.
\]
The slope formulas in (ii) give the desired inequality.
If $\delta_\theta(r)=0$, the inequality follows from the
nonnegativity of $\delta_\theta$ on both sides of $r$.
\end{proof}

We now apply the ramification facts to the fixed quotient and
its characters $\psi_j$ defined in the common setting of
\S\ref{sec:depth}.

\begin{lemma}\label{ram-quotient}
For $1\le j\le n-1$ and rational $0<r\le\rc$, we have
\[
 \delta_{\psi_j}(r)=u_jr,\qquad \omega_{\psi_j}(r)=c_{j,r}t^{-u_j-1}dt
\]
for some $c_{j,r}\in k^\times$.
\end{lemma}

\begin{proof}
Fix $1\le j\le n-1$. Let $R$ be the valuation ring of $K_0$,
and let $f\colon\mathcal Y\to\mathbb P^1_R$ be the good reduction
model of the fixed cover, with cyclic group $G=C_{p^{n-1}}$.
Let $G_j\subset G$ be the subgroup of order $p^{n-1-j}$.
The generic fiber of the quotient
\[
 f_j\colon\mathcal Y/G_j\longrightarrow\mathbb P^1_R
\]
is the cover associated with $\psi_j$.
Since the fixed cover has good reduction, at each closed point
$P$ of $\mathcal Y_k$ we have
\[
 \widehat{\mathcal O}_{\mathcal Y,P}\simeq R[[Z]],
\]
where $Z$ lifts a local parameter of the special fiber.
Put $H=\{h\in G_j\mid h(P)=P\}$ and
$W=\prod_{h\in H}h(Z)$. Since each $\overline{h(Z)}$ has order one,
$\ord_Z(\bar W)=|H|$. By Weierstrass division, $R[[Z]]$ is finite
free of rank $|H|$ over $R[[W]]$. Since $W$ is invariant under $H$,
\[
 R[[W]]\subset R[[Z]]^H.
\]
By finite freeness and Artin's fixed field theorem,
\[
 [\Frac(R[[Z]]):\Frac(R[[W]])]
 =[\Frac(R[[Z]]):\Frac(R[[Z]])^H]=|H|.
\]
Hence $\Frac(R[[W]])=\Frac(R[[Z]])^H$.
Every element of $R[[Z]]^H$ is integral over $R[[W]]$ and
belongs to its fraction field. Since $R[[W]]$ is integrally closed,
we obtain
\[
 \widehat{\mathcal O}_{\mathcal Y/G_j,\,\bar P}
 \simeq R[[Z]]^H=R[[W]],
\]
where $\bar P$ is the image of $P$ in $\mathcal Y/G_j$.
Thus $f_j$ has good reduction.

Let $I_Q\subset G$ be the inertia group of the generic cover $f$
at a geometric point $Q$ of the base. The inertia group of the
quotient cover is $I_QG_j/G_j\simeq I_Q/(I_Q\cap G_j)$.
Writing $\operatorname{Br}$ for the set of geometric branch points
of a cover or of its associated character, we obtain
\[
 \operatorname{Br}(f_{j,K_0})\subseteq\operatorname{Br}(f_{K_0})
 \subseteq\{v(T)>\rc\}.
\]
Since reduction commutes with multiplication of characters,
\[
 \overline{\psi_j}=p^{n-1-j}\bar\psi
 =p^{n-1-j}\bar\chi_{n-1}=\bar\chi_j.
\]
Thus the upper jumps of the reduction are $u_1,\ldots,u_j$.
By \cite[Proposition~6.18]{O}, good reduction gives
$\delta_{\psi_j}(0)=0$ and $\delta_{\psi_j}'(0+)=u_j$.
By \cite[Corollary~5.13(i)]{OW}, there are $u_j+1$ branch points.
All have valuation greater than $\rc$. Lemma~\ref{ram-slopes}(i) and (iv)
therefore implies convexity on $[0,\rc]$, whence
$\delta_{\psi_j}(r)\ge u_jr>0$ for $0<r\le\rc$.
At every such rational $r$, all branch points reduce to zero.
The pole bound in Lemma~\ref{ram-slopes}(ii) gives
$\delta_{\psi_j}'(r+)\le -1+(u_j+1)=u_j$.
Together with convexity this proves
$\delta_{\psi_j}(r)=u_jr$ throughout $[0,\rc]$.
The equality case of \cite[Corollary~5.15]{OW} gives
\[
 \ord_0\omega_{\psi_j}(r)=-u_j-1,\qquad
 \ord_a\omega_{\psi_j}(r)=0\quad(a\in k^\times).
\]
Since a nonzero differential on $\mathbb P^1_k$ has divisor
of degree $-2$, we have
$\ord_\infty\omega_{\psi_j}(r)=u_j-1$. Consequently,
\[
 \omega_{\psi_j}(r)=c_{j,r}t^{-u_j-1}dt
\]
for some $c_{j,r}\in k^\times$.
\end{proof}

For the rest of this subsection, we study characters $\chi$ of
the form \eqref{chi}, using the common setting above. In
particular, $p\chi=\psi$ by Lemma~\ref{candidate}, and all branch
points of $\chi$ have positive valuation. We state separately any
facts that apply to more general Kummer characters.

\begin{lemma}\label{ram-cartier}
For $\chi$ as in \eqref{chi} and rational $0<r\le\rc$, the
following hold.
\begin{enumerate}
\item[(i)]
\begin{equation}\label{depth}
 pUr\le\delta_\chi(r)\le\alpha,\qquad\delta_\chi(\rc)=\alpha.
\end{equation}
\item[(ii)] At $r=\rc$, we have
\begin{equation}\label{cart}
 \mathcal C\omega_\chi(\rc)=\omega_\chi(\rc)+\omega_\psi(\rc).
\end{equation}
\item[(iii)]
If $0<r<\rc$ and $pUr<\delta_\chi(r)<\alpha$,
then $\omega_\chi(r)$ is exact, that is,
\[
 \omega_\chi(r)=df
\]
for some $f\in k(t)$.
\item[(iv)] If $0<r<\rc$ and $\delta_\chi(r)=pUr$, then
$\mathcal C\omega_\chi(r)=\omega_\psi(r)$.
\end{enumerate}
\end{lemma}
\begin{proof}
Fix a rational number $0<r\le\rc$.
Write $e_{\rm ram}(L/F)$ for the ramification index
of an extension of discretely valued fields.
We first use Epp's theorem to reduce to the case where
$e_{\rm ram}(L_r/F_r)=1$.
After a finite extension of $K_0$, we may assume that
$\chi$ is defined over $K_0(T)$ and $\pa_r\in K_0$.
Put $S=T/\pa_r$.
Since $v(\pa_r)=r$, we have
\[
 v_r(S)=0,\qquad
 v_r\left(\sum_i b_iS^i\right)=\min_i v(b_i)
\]
for every nonzero polynomial $\sum_i b_iS^i\in K_0[S]$.
Thus the value group of $K_0(T)$ with respect to $v_r$
is $v(K_0^\times)$, and its residue field is $k(t)$,
where $t=\overline S$ is transcendental over $k$.
Let $F_r$ be the completion of $K_0(T)$ with respect to $v_r$,
and let $L_r/F_r$ be the extension associated with
$\chi|_{F_r}$.
Since completion preserves the value group and the residue field,
we have
\[
 v_r(F_r^\times)=v(K_0^\times),\qquad
 \kappa(F_r)=k(t),
\]
where $\kappa$ denotes the residue field.
Since $k$ is perfect and a nonconstant rational function
on $\mathbb P^1_k$ has a zero or a pole, we have
\[
 \bigcap_{a\ge0} k(t)^{p^a}=k.
\]
Let $K_1$ be a finite extension of $K_0$ contained in $F_r$.
Since $v_r(F_r^\times)=v(K_0^\times)$, we have
$e_{\rm ram}(K_1/K_0)=1$. Since $k$ is algebraically closed,
$\kappa(K_1)=k$. By the degree formula for finite extensions
of complete discrete valuation fields, we have $K_1=K_0$.
Thus $K_0$ is algebraically closed in $F_r$.
Since the characteristic is zero, $F_r$ is linearly disjoint
from every finite extension of $K_0$.
We apply \cite[Theorem~(1.0)]{Epp} (see also \cite{Kuhlmann})
to the complete discrete valuation rings
\[
 \mathcal O_{K_0}\subseteq
 \mathcal O_{F_r}\subseteq
 \mathcal O_{L_r}.
\]
The ring $\mathcal O_{L_r}$ is finite over $\mathcal O_{F_r}$.
Moreover, we have
\[
 e_{\rm ram}(F_r/K_0)=1,\qquad
 \bigcap_{a\ge0}\kappa(F_r)^{p^a}
 =k=\kappa(K_0).
\]
In the notation of Epp's theorem, these three rings are
$R$, $S_0$ and $S$, respectively. In particular $S_0/R$ is
weakly unramified and the largest perfect subfield of the residue
field of $S_0$ is the residue field of $R$.
There exists a finite extension $K_0'/K_0$ such that,
putting
\[
 F_r'=F_rK_0',\qquad L_r'=L_rK_0',
\]
we have $e_{\rm ram}(L_r'/K_0')=1$.
By the multiplicativity of ramification indices,
\[
 1=e_{\rm ram}(L_r'/K_0')
  =e_{\rm ram}(L_r'/F_r')e_{\rm ram}(F_r'/K_0').
\]
Hence
\[
 e_{\rm ram}(L_r'/F_r')=e_{\rm ram}(F_r'/K_0')=1.
\]
Since $k$ is algebraically closed, the residue field of $K_0'$
is again $k$. Since $K_0(S)$ is dense in $F_r$, the field
$K_0'(S)$ is dense in the finite complete extension $F_r'$.
Thus $F_r'$ is the completion of $K_0'(S)$ for the extended
valuation. Since the residue of $S$ is
transcendental over $k$, this is the Gauss valuation on $K_0'(S)$.
In particular, $\kappa(F_r')=k(t)$ and
$v_r((F_r')^\times)=v((K_0')^\times)$.
Replacing $K_0$, $F_r$ and $L_r$ by $K_0'$, $F_r'$ and
$L_r'$, respectively, we may assume that
\[
 e_{\rm ram}(L_r/F_r)=1.
\]
The depth and differential Swan conductors are unchanged
under this constant extension by \cite[\S5.3.2]{OW}.

We next show that $\chi|_{F_r}$ is a fierce character
of order $p^n$.
Since $p^{n-1}\chi=\psi_1$, Lemma~\ref{ram-quotient} gives
\[
 \delta_{p^{n-1}\chi}(r)
 =\delta_{\psi_1}(r)=u_1r>0.
\]
In particular, $\psi_1|_{F_r}$ is nontrivial.
Thus the image of the decomposition group
$D_r\subseteq C_{p^n}$ under the natural map
\[
 C_{p^n}\longrightarrow C_p
\]
is all of $C_p$.
Since every proper subgroup of $C_{p^n}$ is contained
in the kernel of this map, we obtain
\[
 D_r=C_{p^n},\qquad
 \operatorname{Gal}(L_r/F_r)\simeq C_{p^n},
 \qquad [L_r:F_r]=p^n.
\]
We show that the residue extension $k_{L_r}/k(t)$
is purely inseparable.
Suppose otherwise.
Choose an element $\bar\beta\in k_{L_r}$ that is separable
over $k(t)$ and does not belong to $k(t)$.
Let $\bar f(Q)\in k(t)[Q]$ be its monic minimal polynomial
and put $d=\deg\bar f>1$.
Since $\bar\beta$ is separable over $k(t)$, we have
\[
 \bar f(\bar\beta)=0,\qquad
 \bar f'(\bar\beta)\ne0.
\]
Choose a monic lift $f(Q)\in\mathcal O_{F_r}[Q]$
of $\bar f(Q)$.
By Hensel's lemma, there exists $\beta\in\mathcal O_{L_r}$
such that
\[
 f(\beta)=0,\qquad \overline\beta=\bar\beta.
\]
Put $M=F_r(\beta)\subseteq L_r$.
Since $\deg f=d$ and $k_M$ contains $k(t)(\bar\beta)$,
we have
\[
 d=[k(t)(\bar\beta):k(t)]
 \le [k_M:k(t)]
 \le [M:F_r]\le d.
\]
Hence
\[
 [M:F_r]=[k_M:k(t)]=d,\qquad
 k_M=k(t)(\bar\beta).
\]
It follows that $e_{\rm ram}(M/F_r)=1$ and $k_M/k(t)$ is separable.
Thus $M/F_r$ is a nontrivial unramified extension.
Since $L_r/F_r$ is cyclic of degree $p^n$,
its intermediate fields are totally ordered by inclusion.
Let $E_r$ be its unique intermediate field of degree $p$
over $F_r$.
Since $M\ne F_r$, we have
\[
 F_r\subsetneq E_r\subseteq M\subseteq L_r.
\]
Since $M/F_r$ is unramified, $E_r/F_r$ is also unramified.
On the other hand, the character associated with $E_r/F_r$
is $\psi_1|_{F_r}$.
Thus
\[
 \delta_{\psi_1}(r)=0,
\]
contradicting $\delta_{\psi_1}(r)=u_1r>0$.
Therefore $k_{L_r}/k(t)$ is purely inseparable.
By \cite[Tag~09E8]{Stacks}, we have
\[
 [L_r:F_r]=e_{\rm ram}(L_r/F_r)[k_{L_r}:k(t)].
\]
Since $e_{\rm ram}(L_r/F_r)=1$, we obtain
\[
 [k_{L_r}:k(t)]=[L_r:F_r]=p^n.
\]
Hence $\chi|_{F_r}$ is a fierce character of order $p^n$.

We now show that the remaining hypotheses of
\cite[Theorem~4.3]{W} hold.
Since $k$ is perfect, we have
\[
 k(t)^p=k(t^p),\qquad [k(t):k(t)^p]=p.
\]
If $g\in k(t)$ has a pole at infinity, then
\[
 \ord_\infty(g^p-g)=p\ord_\infty(g).
\]
If $g$ is regular at infinity, then $g^p-g$ is also regular there.
Since $\ord_\infty(t)=-1$, we obtain
\[
 t\notin\{g^p-g\mid g\in k(t)\}.
\]
By Artin--Schreier theory, this gives
\[
 H^1(k(t),\mathbb Z/p\mathbb Z)\ne0.
\]
Thus both conditions in \cite[Assumption~2.1]{W} hold.
The same value-group and residue-field argument as above
shows that the possibly enlarged $K_0$ is algebraically
closed in $F_r$.
Since $\bigcap_{a\ge0}k(t)^{p^a}=k$, the field $K_0$
is the field of constants of $F_r$ in the sense of
\cite[\S2.2]{W}.
We have already shown that
\[
 v_r(F_r^\times)=v(K_0^\times).
\]
Thus the assumptions on the field of constants in
\cite[\S2.2]{W} are also satisfied.
We use the compatible choices of $\pa_s$ fixed above
for the differential Swan conductors.

We now apply \cite[Theorem~4.3]{W} to prove (i)--(iv).
Since $p\chi=\psi$, Lemma~\ref{ram-quotient} gives
\[
 \delta_{p\chi}(r)=\delta_\psi(r)
 =Ur\le U\rc=c_p.
\]
By \cite[Theorem~4.3(iii)]{W}, we have
\[
 pUr\le\delta_\chi(r)\le\alpha.
\]
Since $pU\rc=pc_p=\alpha$, we obtain
$\delta_\chi(\rc)=\alpha$.
This proves (i).
For $r=\rc$, we have
\[
 p\delta_\psi(\rc)=\delta_\chi(\rc)=\alpha.
\]
By \cite[Theorem~4.3(iii)(d)]{W}, we obtain
\[
 \mathcal C\omega_\chi(\rc)
 =\omega_\chi(\rc)+\omega_\psi(\rc).
\]
This proves (ii).
Suppose that $0<r<\rc$ and
$pUr<\delta_\chi(r)<\alpha$.
By \cite[Theorem~4.3(iii)(b)]{W}, we have
\[
 \mathcal C\omega_\chi(r)=0.
\]
Since the kernel of the Cartier operator on
$\Omega^1_{k(t)/k}$ is $d(k(t))$, there exists $f\in k(t)$
such that
\[
 \omega_\chi(r)=df.
\]
This proves (iii).
Finally, suppose that $0<r<\rc$ and $\delta_\chi(r)=pUr$.
Since $\delta_\psi(r)=Ur$ and $r<\rc$, we have
\[
 \delta_\chi(r)=p\delta_\psi(r)
 =pUr<pU\rc=\alpha.
\]
By \cite[Theorem~4.3(iii)(a)]{W}, we obtain
\[
 \mathcal C\omega_\chi(r)=\omega_\psi(r).
\]
This proves (iv).
\end{proof}
We also use the additivity rule of \cite[Proposition~5.9]{OW}.
For two characters $\theta_1,\theta_2$ at a fixed radius $r$, if
$\delta_{\theta_1}(r)>\delta_{\theta_2}(r)$, then
\[
 \delta_{\theta_1+\theta_2}(r)=\delta_{\theta_1}(r),\qquad
 \omega_{\theta_1+\theta_2}(r)=\omega_{\theta_1}(r).
\]
If $\delta_{\theta_1}(r)=\delta_{\theta_2}(r)=d>0$, then
$\delta_{\theta_1+\theta_2}(r)<d$ if and only if
$\omega_{\theta_1}(r)+\omega_{\theta_2}(r)=0$.
Otherwise, the depth is $d$ and
$\omega_{\theta_1+\theta_2}(r)=\omega_{\theta_1}(r)+\omega_{\theta_2}(r)$.

\begin{lemma}\label{ram-propagation}
For $\chi$ as in \eqref{chi}, the following hold.
\begin{enumerate}
\item[(i)] For $0<r\le\rc$, we have
\begin{equation}\label{slope}
 \begin{aligned}
 \delta_\chi'(r+)&\le U+2\#\{i:v(x_i)>r\},\\
 \delta_\chi'(r-)&\le U+2\#\{i:v(x_i)\ge r\}.
 \end{aligned}
\end{equation}
\item[(ii)] For $0<r\le\rc$, equality in the bound for
$\delta_\chi'(r-)$ implies equality in the bound for
$\delta_\chi'(r+)$. If equality holds in the latter bound at $r$,
then it holds in the right slope bound at every radius in $[r,\rc]$.
\item[(iii)] We have $\delta_\chi'(\rc+)=U$.
In particular, if equality holds in the right slope bound at $\rc$,
then $v(x_i)\le\rc$ for every $i$.
\end{enumerate}
\end{lemma}
\begin{proof}
For (i), write $n_a(r)$ for the number of distinct branch points
of $\chi$ reducing to $a\in k$. Since all $U+1$ old branch points
have valuation greater than $\rc$, we have
\[
 n_0(r)\le U+1+2\#\{i:v(x_i)>r\},\qquad
 \sum_{a\in k}n_a(r)\le U+1+2\#\{i:v(x_i)\ge r\}.
\]
By Lemma~\ref{ram-slopes}(ii) and the degree $-2$ of the
canonical divisor, we obtain
\[
 \begin{aligned}
 \delta_\chi'(r+)&=-1-\ord_0\omega_\chi(r)\le n_0(r)-1,\\
 \delta_\chi'(r-)&=-1-\sum_{a\in k}\ord_a\omega_\chi(r)
 \le \sum_{a\in k}n_a(r)-1.
 \end{aligned}
\]
These inequalities give \eqref{slope}.
For (ii), equality in the second bound of \eqref{slope} implies
$\ord_a\omega_\chi(r)=-n_a(r)$ for every $a\in k$ and equality
in the bound on $\sum_{a\in k}n_a(r)$. In particular,
$n_0(r)=U+1+2\#\{i:v(x_i)>r\}$, and hence equality holds in the
first bound. Between successive valuations of the $x_i$,
Lemma~\ref{ram-slopes}(iv) gives
$\delta_\chi'(s+)\ge\delta_\chi'(s-)$, while the upper bound on
the slope is constant. The preceding implication at each
successive valuation proves propagation up to $\rc$.
For (iii), by Lemma~\ref{ram-quotient}, $\omega_\psi(\rc)$
has a pole of order $U+1$ at zero.
Since $\omega_\psi(\rc)$ has pole order $U+1>1$, the identity
\[
 \omega_\psi(\rc)=\mathcal C\omega_\chi(\rc)-\omega_\chi(\rc)
\]
forces $\omega_\chi(\rc)$ to have pole order greater than one.
Since Cartier strictly lowers such pole orders, we obtain
$\ord_0\omega_\chi(\rc)=-U-1$.
Hence $\delta_\chi'(\rc+)=U$ by
Lemma~\ref{ram-slopes}(ii).
The last assertion follows from \eqref{slope}.
\end{proof}

The following general fact about degree-$p$ Kummer characters
will be used to compute the depth of differences of characters.

\begin{lemma}\label{ram-degreep}
Fix a rational radius $r$ and work with the Gauss valuation
$v_r$. Let $B\in K_0(T)^\times$ satisfy $v_r(B)=0$, and
consider the character $\kk_1(B)$.
In this lemma, integrality and reduction refer to $v_r$.
In particular, $\bar B$ belongs to $k(t)^\times$.
Then the following hold.
\begin{enumerate}
\item If $\bar B$ is not a $p$th power, the depth is
$\alpha$ and the differential is $d\log\bar B$.

\item If $B=1+\pa_\beta F$ with $F$ integral,
$0<\beta<\alpha$ and $d\bar F\ne0$, the depth is
$\alpha-\beta$ and the differential is $d\bar F$.

\item If $B=1+\pa_\beta F$ with $F$ integral
and $\beta\ge\alpha$, the depth is zero.
\end{enumerate}
\end{lemma}

\begin{proof}
The first two assertions follow from
\cite[Propositions~5.2 and~5.3]{W}.
Our compatible choice of constants gives
\[
 \pa_\beta=\pa_{\beta/p}^p,\qquad
 \pa_\beta\lambda^{-p}=\pa_{\alpha-\beta}^{-1}.
\]
Thus the differential in part~{\rm(2)} is exactly $d\bar F$
with the stated normalization.
For the last assertion, write $B=1+\pa_\beta F$ with
$\beta\ge\alpha$. Substituting $Z_0=1+\lambda Z_1$ in
$Z_0^p=B$ gives
\[
 Z_1^p+\sum_{j=1}^{p-1}\binom pj\lambda^{j-p}Z_1^j
 =\pa_\beta\lambda^{-p}F.
\]
Since $v(\lambda)=c_p$ and $\beta\ge pc_p$, the equation is
integral. The coefficient $p\lambda^{1-p}$ reduces to $-1$
because $(1+\lambda)^p=1$. The other coefficients in the sum
reduce to zero. Thus the reduced equation is
\[
 z_1^p-z_1=\overline{\pa_\beta\lambda^{-p}F}.
\]
Its derivative is $-1$, and hence the corresponding algebra
is unramified at the Gauss valuation. Therefore the depth is zero.
\end{proof}

We return to the characters $\chi$ in \eqref{chi}.
By the coefficient of degree $q$ of a differential, we mean the
coefficient of $t^{-q-1}dt$ in its Laurent expansion at infinity.

\begin{lemma}\label{ram-good}
Let $\chi$ be a character of the form \eqref{chi}.
Suppose that $\delta_\chi(0)=0$ and that its reduction has final
upper jump $M$ at $x=0$. Then the following hold.
\begin{enumerate}
\item[(i)] $\delta_\chi'(0+)=M$.
\item[(ii)] If $\chi$ has exactly $M+1$ distinct branch points,
then it has good reduction.
\item[(iii)] If $\delta_\chi'(0+)=M_e$, then all $2d_e$ points
$\pm x_i$ are distinct nonzero branch points disjoint from
the old branch points.
\end{enumerate}
\end{lemma}

\begin{proof}
Since $\delta_\chi(0)=0$, reduction is defined for $\chi$ at $v_0$
by \cite[\S5.3.1]{OW}.
By \cite[Proposition~5.9(iii)]{OW}, reduction commutes with
multiplication of unramified characters, giving
\[
 p\bar\chi=\overline{p\chi}=\bar\psi.
\]
Since $\bar\psi|_{k((x))}$ has order $p^{n-1}$ and
$p^n\bar\chi=0$, the restriction $\bar\chi|_{k((x))}$ has
order $p^n$. Since $k$ is algebraically closed, the corresponding
local extension is totally ramified at $x=0$.
Since all branch points of $\chi$ have positive valuation,
$\chi$ is admissible in the sense of \cite[Definition~5.2]{OW},
and its reduction is unramified away from $x=0$ by
\cite[Remark~5.5]{OW}.
For $r>0$, \cite[Proposition~5.10(i)]{OW} identifies the right
slope of $\delta_\chi$ at $r$ with the boundary Swan conductor.
The same formula holds at $r=0$, as noted in the proof of
\cite[Proposition~6.18]{O}.
Since $\delta_\chi(0)=0$, the boundary Swan conductor at zero
is the classical Swan conductor of $\bar\chi$ by
\cite[Remark~5.8(i)]{OW}. The final upper jump of $\bar\chi$
is $M$, and hence $\delta_\chi'(0+)=M$.
This proves (i).

For (ii), write $b(\chi)=\#\operatorname{Br}(\chi)$.
By \cite[Corollary~5.13(i)]{OW},
\[
 b(\chi)\ge \operatorname{sw}_\chi(0,0)+1=M+1.
\]
Since $\delta_\chi(0)=0$, equality is equivalent to good reduction.
This criterion uses the total number of distinct geometric branch points.

The counts by ramification index in \cite[Proposition~6.18]{O}
also follow directly in the equality case. The quotient map
$C_{p^n}\to C_{p^{n-1}}$ has kernel of order $p$, contained
in every nontrivial inertia subgroup. Thus the ramification index
of $\chi$ at each old branch point is $p$ times its index for
$\psi$, and every new branch point has index $p$.
For this count put $u_0=-1$. Since $\psi$ has good reduction,
\cite[Corollary~5.13(ii)]{OW} gives $u_i-u_{i-1}$ old points
of index $p^{n-i}$ for $\psi$ for each $1\le i<n$.
Their indices for $\chi$ are $p^{n-i+1}$, and the number of
points of index $p$ is $(M+1)-(U+1)=M-U$.

For (iii), part~(i) gives $M=M_e$. By construction,
\[
 M_e+1\le b(\chi)\le U+1+2d_e=M_e+1.
\]
Thus the $2d_e$ marked points are distinct and disjoint from the
old branch locus. None is zero, since $x_i=0$ would give
$x_i=-x_i$.
\end{proof}

\begin{lemma}\label{exact}
Let $\chi$ be as in \eqref{chi}, with $1\le e<p$, and let
$0<s<\rc$ be a rational radius. Suppose exactly $l$ of the
$d_e$ coordinates $x_i$ have valuation $s$, with $1\le l\le e$,
and all remaining coordinates have valuation greater than $s$.
Assume that $\delta_\chi(s)<\alpha$ and that $\omega_\chi(s)$
is exact. Then the following hold.
\begin{enumerate}
\item[(i)] $\delta_\chi'(s-)\ne M_e$.
\item[(ii)] Suppose that $\delta_\chi'(s-)=M_{e-1}$.
Then $2\le l\le e$, and all $l$ pairs of valuation $s$ reduce
to the same pair $\{\xi,-\xi\}$ in the coordinate $t$.
Put $z=t^2$ and $b=\xi^2$. We have
\begin{equation}\label{primitive}
 \omega_\chi(s)=d\left(\frac{C t^{-pU}}{z^{e-l}(z-b)^{l-1}}\right),
 \qquad C\ne0 .
\end{equation}
Moreover,
\[
 \delta_\chi'(s+)=
 \begin{cases}
 M_e-2l & (l<e),\\
 pU-2 & (l=e).
 \end{cases}
\]
The coefficients of $t^{-M_{e-1}}$ and $t^{-M_e}$ in the
expansion at infinity of the primitive in \eqref{primitive}
are $C$ and $C(l-1)b$, respectively.
\end{enumerate}
\end{lemma}

\begin{proof}
We first construct an exact differential $\omega_z$ on the
$z$-line, where $z=t^2$.
Put $\omega=\omega_\chi(s)$.
Since $\omega$ is anti-invariant and $U$ is odd,
$t^{pU}\omega$ is invariant under $t\mapsto-t$. Thus there
is a differential $\omega_z$ on the $z$-line whose pullback by
$z=t^2$ is $t^{pU}\omega$.
Choose $f\in k(t)$ with $df=\omega$. Since $d(t^{pU})=0$,
we have $d(t^{pU}f)=t^{pU}\omega$. Averaging this primitive gives
\[
 J(t)=\frac{t^{pU}f(t)+(-t)^{pU}f(-t)}{2}\in k(t^2),
 \qquad dJ=t^{pU}\omega.
\]
Writing $J(t)=J_0(t^2)$ gives $\omega_z=dJ_0$.

We next estimate the orders of $\omega_z$ at zero, infinity,
and the points corresponding to the marked pairs.
Let $\{\xi_j,-\xi_j\}$, $1\le j\le h$, be the
distinct residue pairs of the $l$ marked pairs,
with multiplicities $l_j$.
Put $b_j=\xi_j^2$.
By Lemma~\ref{ram-slopes}(ii),
$\ord_0\omega\ge-(M_e-2l+1)$ and
$\ord_{\xi_j}\omega,\ord_{-\xi_j}\omega\ge-l_j$.
Since multiplication by $t^{pU}$ adds $pU$ to the order at zero,
and the map $t\mapsto z=t^2$ has ramification index two there,
\[
 2\ord_0\omega_z+1=\ord_0(t^{pU}\omega)\ge-2(e-l)-1.
\]
Since the map is unramified at $\pm\xi_j$, we obtain
$\ord_{b_j}\omega_z\ge-l_j$. The preceding inequality gives
$\ord_0\omega_z\ge-(e-l+1)$.
Since the map also has ramification index two at infinity,
we have
\[
 2\ord_\infty\omega_z+1=\ord_\infty\omega-pU
 =\delta_\chi'(s-)-1-pU.
\]
Thus $\ord_\infty\omega_z=e-1$ if the left slope is $M_e$,
and $\ord_\infty\omega_z=e-2$ if it is $M_{e-1}$.

We now use these estimates to prove (i) and to show that
$h=1$ under the assumption of (ii).
Since an exact differential cannot have a simple pole,
the case $e=1$ with left slope $M_{e-1}$ is impossible.
In the remaining cases under consideration, $\omega_z$ is
regular at infinity.
Since all pole orders are less than $p$,
partial fraction integration gives a primitive
vanishing at infinity of the form
\[
 J_1(z)=
 \frac{Q(z)}
 {z^{e-l}\prod_{j=1}^h(z-b_j)^{l_j-1}}.
\]
Since the denominator has degree $e-h<p$, we have
$1\le\ord_\infty J_1\le e-h<p$.
Hence $\ord_\infty\omega_z=\ord_\infty J_1-1$.
If the left slope is $M_e$, then $\ord_\infty J_1=e$,
a contradiction. This proves (i).
For (ii), suppose that the left slope is $M_{e-1}$.
Since $\ord_\infty J_1=e-1$, we obtain $h=1$ and
$Q$ is a nonzero constant.

We next show that $l\ge2$ and determine the primitive
of $\omega$.
Suppose that $l=1$.
The character contributed by the unique boundary pair
has depth $\alpha$ and its differential has simple
poles at $\xi_1$ and $-\xi_1$ by
Lemma~\ref{ram-degreep}(1).
The remaining character has depth at most $\alpha$,
and its differential is regular at these points
whenever its depth is positive.
By additivity, we obtain $\delta_\chi(s)=\alpha$,
a contradiction.
Therefore $2\le l\le e$, and
\[
 J_1(z)=\frac{C}{z^{e-l}(z-b)^{l-1}},
 \qquad C\ne0,
\]
where $b=b_1$.
Since $d(t^{-pU})=0$, we obtain \eqref{primitive}.

Finally, we compute the right slope and the coefficients
of the primitive in \eqref{primitive} at infinity.
If $l<e$, the leading term at zero has exponent
$-(M_e-2l)$.
Since this exponent is prime to $p$, we obtain
$\delta_\chi'(s+)=M_e-2l$.
If $l=e$, the term of exponent $-pU$ has zero
derivative. The next term has exponent $-pU+2$ and nonzero
coefficient $C(-b)^{1-e}(e-1)/b$, giving right slope $pU-2$.
Since
\[
 t^{-pU}J_1(t^2)
 =Ct^{-M_{e-1}}
  \left(1+(l-1)bt^{-2}+O(t^{-4})\right),
\]
the coefficients of $t^{-M_{e-1}}$ and $t^{-M_e}$ are
$C$ and $C(l-1)b$, respectively.
This completes the proof of (ii).
\end{proof}
\begin{lemma}\label{radius}
Let $\chi$ be as in \eqref{chi}. Suppose that its cyclic cover
has good reduction and that its reduction has final upper jump
$M=M_e$. Then every branch point satisfies $v(T)>c_p/M$.
\end{lemma}
\begin{proof}
By Lemma~\ref{ram-good}(i), (iii), the initial right slope is $M$,
and all new marked points are distinct nonzero branch points.
Put $s=\min_i v(x_i)$. The initial slope attains the bound
in \eqref{slope} for small positive radii.
By Lemma~\ref{ram-propagation}(ii)--(iii), we have $s\le\rc$.
If $s=\rc$, the assertion holds because $M>U$ and the old
branch points have valuation greater than $\rc$.
Suppose $s<\rc$ and exactly $l\ge1$ pairs have valuation $s$.
Then \eqref{depth} and \eqref{slope} give
\[
 pU\rc\le Ms+(M-2l)(\rc-s),\qquad l(\rc-s)\le e\rc .
\]
The displayed inequality excludes $e=0$.
For $e>0$, we have $\delta_\chi(s)=Ms>pUs$.
If $l\le e$, the right slope equals $M-2l\ge pU>0$.
Hence $\delta_\chi(s)<\alpha$ by \eqref{depth}.
Exactness contradicts Lemma~\ref{exact}(i) for the maximal left
slope. Thus $l\ge e+1$ and $s\ge\rc/(e+1)>c_p/M$.
The strict inequality follows from
$M-(e+1)U=(p-e-1)U+2e>0$.
The old branch points satisfy the same bound.
\end{proof}

\subsection{Constraints at small radii}
For the characters in \eqref{chi}, fix a positive rational radius
$\rs$ satisfying $(M_{p-1}+2)\rs<\rc$.
Since $\rc=1/((p-1)U)\le 1/2$, this also gives
$(M_{p-1}+2)\rs<1$.

\begin{lemma}\label{position}
Let $0\le j<p$ and let $\chi$ be a character
of the form \eqref{chi} with $e=j$. Fix $0\le r\le\rs$
such that $v(x_i)>r$ for every $i$.
Suppose that $\gamma$ satisfies one of the following two conditions,
according to the value of $j$.
\begin{enumerate}
\item[(a)] $j=0$, $0\le\gamma\le\rs$, and
$\delta_\chi(r)\le pUr+\gamma$.
\item[(b)] $j>0$, $|\gamma|\le\rs$, and
\[
 \delta_\chi(r)=M_jr+\gamma,\qquad \delta_\chi'(r+)=M_j.
\]
\end{enumerate}
Then $v(x_i)>\rs$ for every $i$, and all points $\pm x_i$
are distinct nonzero branch points disjoint from the old branch
points. Moreover,
\begin{equation}\label{positionmass}
 \begin{cases}
   v(x_i)=\rc\ \text{for all }i,\quad
   2\sum_i v(x_i)=1 & (j=0),\\
   v(x_i)\le\rc\ \text{for all }i,\quad
   2\sum_i v(x_i)=1-\gamma & (j>0).
 \end{cases}
\end{equation}
\end{lemma}

\begin{proof}
We first prove the assertion for $j=0$.
By \eqref{depth} and \eqref{slope}, the function
$g(s)=\delta_\chi(s)-pUs$ is nonnegative and
nonincreasing up to $\rc$.
Put $s_0=r+\gamma/2$. Since $0\le r,\gamma\le\rs$ and
$2\rs<\rc$, we have $s_0\le 3\rs/2<\rc$.
For $r\le s\le s_0$, monotonicity gives $g(s)\le g(r)\le\gamma$.
Since $pU\ge3$, it follows that
\[
 \delta_\chi(s)\le pUs_0+\gamma
 \le (3pU/2+1)\rs\le 2pU\rs<pU\rc=\alpha.
\]
At each rational $s>0$ in this interval with $g(s)>0$,
Lemma~\ref{ram-cartier}(iii) implies that $\omega_\chi(s)$
is exact.
By anti-invariance, $\delta_\chi'(s+)=-1-\ord_0\omega_\chi(s)$
is odd. If it were $pU$, the leading term at zero would be
a nonzero multiple of $t^{-pU-1}dt$, which cannot occur in an
exact differential in characteristic $p$.
By \eqref{slope}, $g'(s+)\le-2$ at each such $s$.
Each nonempty open interval of linearity contains a rational
point. Hence, if $g(s_0)>0$, monotonicity and piecewise
linearity would give $g(s_0)\le g(r)-2(s_0-r)\le0$.
Hence $g(s_0)=0$.
Since $g$ is nonnegative and nonincreasing, we have
$\delta_\chi(s)=pUs$ for $s_0\le s\le\rc$.
The right slope bound in \eqref{slope} gives
$v(x_i)\ge\rc$ for every $i$.
Equality in the left slope bound at $\rc$ and
Lemma~\ref{ram-propagation}(ii)--(iii) give $v(x_i)=\rc$
for every $i$.
Equality in the left slope bound gives
$\#\operatorname{Br}(\chi)=U+1+2d_0$.
Thus the $2d_0$ points $\pm x_i$ must be distinct,
nonzero, and disjoint from the old branch points.
Finally, $2\sum_i v(x_i)=2d_0\rc=1$.
This proves the assertion for $j=0$.

We now assume that $j>0$ and first reduce to the case
where $r>0$.
If $r=0$, then $\delta_\chi(0)=\gamma$ and
$\delta_\chi'(0+)=M_j$.
Since $\delta_\chi$ is continuous and piecewise linear
by Lemma~\ref{ram-slopes}(i), there exists $\varepsilon>0$
such that
\[
 \delta_\chi(s)=M_js+\gamma
 \qquad(0\le s\le\varepsilon).
\]
Since $v(x_i)>0$ for every $i$, we can replace $r=0$
by a positive rational number $r$ satisfying
\[
 0<r<\min\{\varepsilon,\rs,\min_i v(x_i)\}.
\]
Then we have
\[
 v(x_i)>r\quad\text{for all }i,\qquad
 \delta_\chi(r)=M_jr+\gamma,\qquad
 \delta_\chi'(r+)=M_j.
\]
Thus we may assume that $r>0$.

We next show that the $2d_j$ points $\pm x_i$ are
distinct nonzero branch points of $\chi$ and are
disjoint from the old branch points.
By Lemma~\ref{ram-propagation}(ii), we have
$v(x_i)\le\rc$ for every $i$, and
\[
 \delta_\chi'(s+)
 =U+2\#\{i\mid v(x_i)>s\}
 \qquad(r\le s<\rc).
\]
Since $\delta_\chi'(r+)=M_j=U+2d_j$, the slope bound gives
\[
 M_j\le\#\operatorname{Br}(\chi)-1
 \le U+2d_j=M_j.
\]
Hence
\[
 \#\operatorname{Br}(\chi)=U+1+2d_j.
\]
Since the fixed cover has $U+1$ branch points,
the $2d_j$ points $\pm x_i$ must be distinct nonzero
branch points of $\chi$, and none of them is an old
branch point.

We next show that $v(x_i)>\rs$ for every $i$.
Suppose that $s=\min_i v(x_i)\le\rs$ and that
exactly $a$ pairs have valuation $s$.
Since $s>r$ and $2jr+\gamma\ge0$ by \eqref{depth}, we have
\[
 pUs<\delta_\chi(s)=M_js+\gamma
 \le(M_{p-1}+1)\rs<\rc<\alpha.
\]
If $a\ge j+1$, then \eqref{slope} gives
\[
 \alpha\le M_js+\gamma+(pU-2)(\rc-s)<\alpha,
\]
where the strict inequality follows from
$2(j+1)s+\gamma\le(2j+3)\rs\le(M_{p-1}+2)\rs<\rc$.
If $1\le a\le j$, exactness and the maximal
left slope contradict Lemma~\ref{exact}(i).
Therefore $v(x_i)>\rs$ for every $i$.

Finally, we prove the asserted equality by integrating
the right slope.
We have
\[
\begin{aligned}
 \alpha
 &=M_jr+\gamma+U(\rc-r)+2\sum_i(v(x_i)-r)\\
 &=U\rc+\gamma+2\sum_i v(x_i).
\end{aligned}
\]
Since $\alpha-U\rc=1$, we obtain
\[
 2\sum_i v(x_i)=1-\gamma.
\]
This completes the proof.
\end{proof}
\section{Comparison polynomials and the reference cover}
\subsection{A polynomial for comparing characters}\label{sec:poly}
Choose a comparison product
\[
 G_*(X)=\prod_{i=1}^{d_0}
 \left(\frac{1-\xi_i^*X}{1+\xi_i^*X}\right)^{a_i^*},
\]
where $v(\xi_i^*)=\rc$ and $a_i^*\in\mathcal A$. Put
\[
 \chi_*=\kk_n(A)+\kk_1(G_*).
\] 
We do not assume good reduction of
$\chi_*$ in this subsection. 
Fix $0\le e<p$, a tuple $\mathbf a\in\mathcal A^{d_e}$ and
$M=M_e$. In this subsection, $\chi$ denotes the character in
\eqref{chi} for this tuple and $\chi_*$ is the comparison
character just defined. We write $\mathbf a^*$ for the tuple
$(a_1^*,\ldots,a_{d_0}^*)$.

\begin{lemma}\label{comparison}
Let $\chi$ and $\chi_*$ be the characters for the tuples
$\mathbf a$ and $\mathbf a^*$ fixed above. Put
\begin{equation}\label{polynomial}
 \begin{aligned}
 F(X)&=\prod_{i=1}^{d_e}(1-x_iX)^{a_i}
             \prod_{i=1}^{d_0}(1+\xi_i^*X)^{a_i^*},\\
 E(X)&=F(X)F(-X)^{p-1}.
 \end{aligned}
\end{equation}
Then $\chi-\chi_*=\kk_1(E)$ and $\tau^*(\chi-\chi_*)=-(\chi-\chi_*)$.
Putting $N_0=(p-1)d_{p-1}$, we also have
$\deg F\le N_0$ and $\deg E\le pN_0$.
\end{lemma}
\begin{proof}
Subtracting the two characters gives
\[
 \chi-\chi_*=\kk_1(G/G_*),\qquad
 \frac{G}{G_*}=\frac{F(X)}{F(-X)}=\frac{E(X)}{F(-X)^p}.
\]
Thus $\chi-\chi_*=\kk_1(E)$. Since
$E(X)E(-X)=(F(X)F(-X))^p$, we have
$\tau^*(\chi-\chi_*)=\kk_1(E(-X))=-\kk_1(E)$.
Since each exponent in $F$ is at most $(p-1)/2$ and
$d_e+d_0\le2d_{p-1}$, we have $\deg F\le N_0$.
The definition of $E(X)$ then gives $\deg E(X)\le pN_0$.
\end{proof}

Put $N_e=N_0+e$ and let $y_1,\ldots,y_{N_e}$
be indeterminates. Define
\begin{equation}\label{map}
 \begin{gathered}
 H(X)=1+\sum_{i=1}^{N_e}y_iX^i,\\
 \Phi(X)=E(X)-H(X)^p,\qquad \Phi_q=[X^q]\Phi(X).
 \end{gathered}
\end{equation}
Unless otherwise specified, a solution of the coefficient equations
means a tuple of elements of $\overline K_0$ satisfying the equations
and the specified valuation conditions.
Dividing $E(X)$ by $H^p$ does not change its Kummer character.
We use this freedom to eliminate the terms of positive degree
divisible by $p$ in $\Phi$.
Define the index sets
\[
 \begin{aligned}
 Q_e&=\{q\mid 1\le q\le M_e,\ q\text{ is odd},\ p\nmid q\},\\
 I_e&=Q_e\sqcup\{p,2p,\ldots,N_ep\}.
 \end{aligned}
\]

\begin{lemma}\label{indexcount}
For $0\le e<p$, we have $\#Q_e=d_e$ and $\#I_e=d_e+N_e$.
For $1\le e<p$, one has
$I_e=I_{e-1}\sqcup\{M_e,pN_e\}$.
\end{lemma}
\begin{proof}
Of the $(pU+1)/2$ odd integers up to $pU$, exactly $(U+1)/2$
are divisible by $p$. No odd multiple of $p$ lies strictly
between $pU$ and $pU+2p$. Thus
$\#Q_e=(p-1)U/2+e=d_e$. The remaining assertions follow from
the definition of $I_e$ and $N_e=N_{e-1}+1$.
\end{proof}
Therefore 
the number of prescribed coefficients is the number
of unknowns. 
Subsections~\ref{sec:norm} and~\ref{sec:pair} explain
why the auxiliary degree increases by one at each step.

Put $Z=\pa_sX$. For a polynomial $J$, write
$J_s(Z)=J(Z/\pa_s)$ and
\[
 v_s(J)=\min_q\{v([X^q]J)-qs\}.
\]
A polynomial in $Z$ is called integral if all its coefficients
belong to the valuation ring. 
For rational $0\le s\le\rc$
with $v(x_i)\ge s$ for every $i$, 
the polynomial $E_s$ is integral.
The bar on an integral polynomial denotes coefficientwise reduction.
Whenever $E_s$ is integral, its constant term is $1$.
By \cite[Lemma~3.16(i)]{OWS}, after a finite extension we can
choose an integral polynomial $H_s$ of degree at most $N_e$
with constant term $1$ such that
$[Z^{pi}](E_s-H_s^p)=0$
for $1\le i\le N_e$.
The next lemma also gives the rank of the algebra defined by these equations and an estimate for approximate solutions.

\begin{lemma}\label{aux}
Fix a rational radius $0\le s\le\rc$ and choose values of the
variables $x_i$ in $E$ such that $E_s$ is integral.
Let $H$ and $\Phi=E-H^p$
be as in \eqref{map}. All coefficient indices $i$ below satisfy
$1\le i\le N_e$. Then the following hold.
\begin{enumerate}
\item If every $[Z^{pi}]\Phi_s$ is integral,
then $H_s$ is integral.
If moreover $\bar E_s=1$ and these coefficients
lie in the maximal ideal, then $\bar H_s=1$.

\item After a finite extension, there exists $H_s$
such that $[Z^{pi}]\Phi_s=0$ for every $i$.
The integral model of these equations is finite
free of rank $p^{N_e}$ over the valuation ring
of the constant field.

\item Suppose $0<\beta<\alpha$ and
$v(\Phi_{pi})\ge\beta+pis$ for every $i$.
For any solution $H_s^\circ$ in part~{\rm(2)},
put $H^\circ(X)=H_s^\circ(\pa_s X)$.
Then
\[
 v_s(H-H^\circ)\ge\beta/p,\qquad
 \overline{(H_s^p-(H_s^\circ)^p)/\pa_\beta}
 \in k[Z^p].
\]
\end{enumerate}
\end{lemma}

\begin{proof}
(1) Suppose that the minimum coefficient valuation $b$ of
$H_s$ is negative. Since $H_s(0)=1$, the reduction of
$H_s/\pa_b$ is nonzero with zero constant term.
Its $p$th power is a nonzero polynomial in $Z^p$ with zero
constant term. Hence some coefficient $[Z^{pi}]H_s^p$ has
valuation $pb<0$, contradicting the integrality of $E_s$
and $[Z^{pi}]\Phi_s$.
The remaining assertion follows from
$\bar H_s^p=\bar E_s=1$.

(2) Let $\mathcal O$ be the valuation ring of the
constant field, with uniformizer $\pi$.
Put $h_i=[Z^i]H_s$.
The equations in
$\mathcal O\langle h_1,\ldots,h_{N_e}\rangle$
reduce to
\[
 h_i^p=[Z^{pi}]\bar E_s.
\]
Put $A_H=\mathcal O\langle h_1,\ldots,h_{N_e}\rangle$ and
$g_i=[Z^{pi}](E_s-H_s^p)$. The quotient
$B_H=A_H/(g_1,\ldots,g_{N_e})$ satisfies
\[
 B_H/\pi B_H\simeq
 k[h_1,\ldots,h_{N_e}]/(h_i^p-[Z^{pi}]\bar E_s\mid 1\le i\le N_e).
\]
The monomials $\prod_i h_i^{b_i}$ with $0\le b_i<p$ form a
$k$-basis. Hence $\dim_k(B_H/\pi B_H)=p^{N_e}$.
By completeness, $B_H$ is finite over $\mathcal O$.
At each point of its special fiber, $g_1,\ldots,g_{N_e},\pi$
form a system of parameters in the ambient regular local ring,
and hence a regular sequence.
In particular, $\pi$ is a nonzerodivisor on $B_H$.
Thus $B_H$ is finite free over $\mathcal O$ of rank $p^{N_e}$.
Writing $L=\Frac(\mathcal O)$, we obtain
\[
 \dim_L(B_H\otimes_{\mathcal O}L)=p^{N_e}>0.
\]
Let $\mathfrak m$ be a maximal ideal of
$B_H\otimes_{\mathcal O}L$ and put
\[
 L'=(B_H\otimes_{\mathcal O}L)/\mathfrak m.
\]
Then $L'/L$ is a finite extension.
Let $h_i^\circ$ be the image of $h_i$ in $L'$ and put
\[
 H_s^\circ(Z)=1+\sum_{i=1}^{N_e}h_i^\circ Z^i.
\]
Since $g_i=0$ in $B_H$, we have
\[
 [Z^{pi}](E_s-(H_s^\circ)^p)=0
 \qquad(1\le i\le N_e).
\]
By (1), $H_s^\circ$ is integral.

(3) Put $\Delta=H_s-H_s^\circ$ and
$b=v_s(H-H^\circ)$.
By (1), both polynomials are integral.
If $b<\beta/p$, then $pb<1+b$.
Hence only $\Delta^p$ contributes at valuation $pb$
in the binomial expansion of
$H_s^p-(H_s^\circ)^p$.
Some coefficient of degree $pi$ then has valuation
$pb<\beta$, a contradiction.
Thus $b\ge\beta/p$.
Since $1+\beta/p>\beta$, we obtain
\[
 \overline{\frac{H_s^p-(H_s^\circ)^p}{\pa_\beta}}
 =
 \left(\overline{\frac{\Delta}{\pa_{\beta/p}}}\right)^p
 \in k[Z^p].
\]
\end{proof}

\begin{lemma}\label{lead}
Let $0<s<\rc$ be rational, and let $E,H,\Phi$ be as in
\eqref{polynomial} and \eqref{map}. Suppose that $v(x_i)\ge s$
for every $i$ and that $\Phi_{pi}=0$ for $1\le i\le N_e$.
Put $\mu=v_s(\Phi)$. Then the following hold.
\begin{enumerate}
\item[(i)] The depth of $\chi-\chi_*$ is
\[
 \delta_{\chi-\chi_*}(s)=\max\{0,\alpha-\mu\}.
\]
\item[(ii)] Suppose that $\mu<\alpha$, and put
$\Pi_s=\overline{\Phi_s/\pa_\mu}$. Then
\begin{equation}\label{dlead}
 \omega_{\chi-\chi_*}(s)=
 \begin{cases}
      d\Pi_s/\bar E_s &(\mu=0),\\
      d\Pi_s/\bar H_s^{\,p} &(0<\mu<\alpha).
 \end{cases}
\end{equation}
The least degree occurring in $\Pi_s$ is odd.
If $\bar E_s=1$, every nonzero term of $\Pi_s$ has odd degree
prime to $p$.
\end{enumerate}
\end{lemma}

\begin{proof}
By Lemma~\ref{aux}(1), $H_s$ is integral.
Since
$E_s/H_s^p=1+\Phi_s/H_s^p$,
Lemma~\ref{ram-degreep}(3) gives depth zero
for $\mu\ge\alpha$.
Suppose $\mu<\alpha$.
Since $\Pi_s\ne0$ and has no terms of degree divisible
by $p$, we have $d\Pi_s\ne0$.
The depth formula and \eqref{dlead} follow from
Lemma~\ref{ram-degreep}(1)--(2), using $d\bar E_s=d\Pi_s$ for
$\mu=0$ and
$d(\Pi_s/\bar H_s^p)=d\Pi_s/\bar H_s^p$ for $\mu>0$.
Let $q_0$ be the least degree occurring in $\Pi_s$.
Since both denominators in \eqref{dlead} have constant term one,
the leading term at zero is a nonzero multiple of $Z^{q_0-1}dZ$.
Anti-invariance implies that $q_0$ is odd.
If $\bar E_s=1$, Lemma~\ref{aux}(1) gives $\bar H_s=1$.
Then $\omega_{\chi-\chi_*}(s)=d\Pi_s$, and
anti-invariance implies that every nonzero term
of $\Pi_s$ has odd degree.
\end{proof}

\subsection{Residue equations at the critical radius}\label{sec:equal}
Write $U=up^\nu$ with $p\nmid u$.
By Lemma~\ref{ram-quotient}, in the coordinate
$t_0=\overline{T/\rho_0}$ with $v(\rho_0)=\rc$, we have
\[
 \omega_\psi(\rc)=ct_0^{-U-1}dt_0
\]
for some $c\in k^\times$.
Since $k$ is algebraically closed and $p\nmid u$, we can choose
$\xi_0\in k^\times$ such that $\xi_0^U=c/u$.
Let $\widetilde{\xi}_0$ be a unit lifting $\xi_0$ and put
$\rho=\widetilde{\xi}_0\rho_0$ and $t=\overline{T/\rho}$.
Since $t_0=\xi_0 t$, we obtain
\[
 \omega_\psi(\rc)=ut^{-U-1}dt.
\]
In this coordinate, we claim that
\[
 \omega_{\kk_n(A)}(\rc)=-\sum_{a=0}^\nu ut^{-up^a-1}dt.
\]
Put $\omega_0=-\sum_{a=0}^\nu ut^{-up^a-1}dt$ and
$\omega_{\rm d}=\omega_{\kk_n(A)}(\rc)-\omega_0$.
Since $\kk_n(A)$ is of the form \eqref{chi} with $x_i=0$
for every $i$, Lemma~\ref{ram-cartier}(i)--(ii) applies.
Since $\mathcal C\omega_0=\omega_0+\omega_\psi(\rc)$,
\eqref{cart} gives $\mathcal C\omega_{\rm d}=\omega_{\rm d}$.
Since all branch points of $\kk_n(A)$ have valuation greater
than $\rc$, they all reduce to $t=0$ at radius $\rc$.
By Lemma~\ref{ram-slopes}(ii)--(iii), the differential
$\omega_{\kk_n(A)}(\rc)$ is regular outside $t=0$.
The differential $\omega_0$ is also regular outside $t=0$.
In fact, for $w=1/t$, we have
\[
 t^{-up^a-1}dt=-w^{up^a-1}dw.
\]
Thus $\omega_{\rm d}$ is regular outside $t=0$.
Since $\mathcal C\omega_{\rm d}=\omega_{\rm d}$ and the Cartier operator strictly
lowers pole orders greater than one, we have $\ord_0\omega_{\rm d}\ge-1$
if $\omega_{\rm d}\ne0$. If $\omega_{\rm d}\ne0$, then
\[
 -2=\deg\operatorname{div}(\omega_{\rm d})\ge-1,
\]
a contradiction. Hence $\omega_{\rm d}=0$.

For $\mathbf b=(b_1,\ldots,b_{d_0})\in\mathcal A^{d_0}$,
define
\begin{equation}\label{moment}
 \mathcal M_{\mathbf b}
 =\operatorname{Spec}
 \frac{k[z_1,\ldots,z_{d_0}]}
 {\left(2\sum_i b_i z_i^q-u\mathbf1_{q=u}
 \ \middle|\ q\in Q_0\right)}.
\end{equation}
Here $\mathbf1_{q=u}$ is $1$ if $q=u$ and $0$ otherwise.
These moment equations are the dihedral case of
the equations in \cite[Proposition~7.8(iii)]{O}.

\begin{lemma}\label{moments}
Let $\mathcal M_{\mathbf b}$ be the scheme defined by
\eqref{moment} for a tuple $\mathbf b\in\mathcal A^{d_0}$.
Then the following hold.
\begin{enumerate}
\item[(i)] For every $\mathbf b\in\mathcal A^{d_0}$,
the scheme $\mathcal M_{\mathbf b}$ is finite over $k$, and every
point satisfies
\[
 z_i\ne0,\qquad z_i^2\ne z_{i'}^2\quad(i\ne i').
\]
\item[(ii)] There exists $\mathbf b\in\mathcal A^{d_0}$
such that $\mathcal M_{\mathbf b}$ is nonempty.
\item[(iii)] Let $\chi$ be the character in \eqref{chi} with $e=0$
and tuple $\mathbf b$. Suppose that all $x_i$ have valuation
$\rc$ and that their residue pairs are nonzero and distinct.
Put $z_i=\overline{x_i/\rho}$. Then $(z_i)_i$ belongs to
$\mathcal M_{\mathbf b}$ if and only if
$\delta_\chi'(\rc-)=pU$.
\end{enumerate}
\end{lemma}

\begin{proof}
We first express the moment equations in terms of
the order of a differential at infinity.
Fix $\mathbf b\in\mathcal A^{d_0}$. For arbitrary residues
$z_1,\ldots,z_{d_0}\in k$, put
\[
 \omega_{\mathbf b}=-\sum_{a=0}^{\nu}u t^{-up^a-1}dt
       +\sum_i b_i\,d\log\frac{t-z_i}{t+z_i}.
\]
Write $\omega_{\mathbf b}=\sum_{q\ge1}c_qt^{-q-1}dt$ at infinity.
Expanding the logarithmic derivatives gives
\[
 c_q=\sum_i b_i\bigl(z_i^q-(-z_i)^q\bigr)
       -u\sum_{a=0}^{\nu}\mathbf1_{q=up^a}.
\]
Since $u$ is odd, $c_q=0$ for even $q$.
Since $b_i,u\in\mathbb F_p$, we have $c_q=c_{q/p}^p$
if $q<pU$ is divisible by $p$.
For $q\in Q_0$, the equation $c_q=0$ is exactly
the equation in \eqref{moment}.
Thus \eqref{moment} is equivalent to $c_q=0$ for all
$1\le q<pU$, or equivalently $\ord_\infty\omega_{\mathbf b}\ge pU-1$.

We next prove the assertions on the coordinates in (i)
and the equivalence in (iii).
Since $\omega_{\mathbf b}$ has a pole of order $U+1$ at zero,
we have $\omega_{\mathbf b}\ne0$.
Suppose that $(z_i)_i$ belongs to $\mathcal M_{\mathbf b}$.
Since $\ord_\infty\omega_{\mathbf b}\ge pU-1$ and
$\deg\operatorname{div}(\omega_{\mathbf b})=-2$, we obtain
\[
 pU+1\le -\sum_{a\in k}\ord_a\omega_{\mathbf b}\le U+1+2d_0=pU+1.
\]
Thus equality holds and $\ord_\infty\omega_{\mathbf b}=pU-1$.
Since each of the $2d_0$ possible nonzero simple poles
must occur, we obtain $z_i\ne0$ and
$z_i^2\ne z_{i'}^2$ for $i\ne i'$.
For the character in (iii), we have
$\omega_{\mathbf b}=\omega_\chi(\rc)$ by additivity and
Lemma~\ref{ram-degreep}(1).
The left slope formula in Lemma~\ref{ram-slopes}(ii)
then gives the equivalence in (iii).

We now prove (ii) by describing the solution given in
\cite[Lemma~8.3]{O} in the case of the final jump $pU$.
Here $U=up^\nu$ with $p\nmid u$ and $u$ odd, and the tame
quotient has order two.
Put $L=u(p^{\nu+1}-1)$.
For $z\in\mu_L\subset k^\times$, define
\[
 b(z)=-\operatorname{Tr}_{\mathbb F_{p^{\nu+1}}/\mathbb F_p}
          (z^{-u}).
\]
There are $u(p^{\nu+1}-p^\nu)=2d_0$ points with
$b(z)\ne0$, and $b(-z)=-b(z)$.
For $q\in Q_0$, we have
\[
 \sum_{z\in\mu_L}b(z)z^q
 =-\sum_{a=0}^{\nu}\sum_{z\in\mu_L}z^{q-up^a}
 =u\mathbf1_{q=u}.
\]
Here $-L<q-up^a<L$, and $q=up^a$ with $p\nmid q$
forces $a=0$.
Orient each of the $d_0$ pairs with nonzero
weight such that its weight belongs to $\mathcal A$.
The resulting tuple satisfies \eqref{moment}.
This proves (ii).

Finally, we prove the finiteness assertion in (i)
using the coefficient equations of
\cite[Proposition~3.1]{D}.
At any solution, the differential has the form
\[
 \omega_{\mathbf b}=\frac{dt}{t^{U+1}f(t)},
\]
where $f\in k[t^2]$ has degree $D_f=(p-1)U$.
Since $\mathcal C\omega_{\mathbf b}=\omega_{\mathbf b}+ut^{-U-1}dt$, we obtain
\[
 \mathcal C\bigl(t^{(p-1)U-1}f^{p-1}dt\bigr)
 =(1+uf)\frac{dt}{t}.
\]
Write $f=\sum_{i=0}^{D_f}f_it^i$, with coefficients outside
this range interpreted as zero. Comparing coefficients and
raising to the $p$th power yields
\[
 [t^{pi-(p-1)U}]f^{p-1}
 =\mathbf1_{i=0}+u^pf_i^p\qquad(0\le i\le D_f).
\]
Each relation has the form $f_i^p=P_i(f_0,\ldots,f_{D_f})$ with
$\deg P_i\le p-1$. Put
\[
 B_f=k[f_0,\ldots,f_{D_f}]/(f_i^p-P_i\mid 0\le i\le D_f).
\]
Since replacing a factor $f_i^p$ by $P_i$ reduces total
degree, induction on total degree shows that $B_f$ is
spanned by the monomials $\prod_{i=0}^{D_f} f_i^{a_i}$
with $0\le a_i<p$.
In particular, $\dim_k B_f\le p^{D_f+1}$.
Thus there are only finitely many possible $f$.
Since the $z_i$ are roots of $f$, there are only
finitely many tuples $(z_1,\ldots,z_{d_0})$.
Hence the finite type $k$-scheme $\mathcal M_{\mathbf b}$
is zero-dimensional and therefore finite over $k$,
including its possible nilpotent structure.
This completes the proof of (i).
\end{proof}
Note that $\mathcal M_{\mathbf b}$ need not be reduced.
We use its scheme-theoretic length rather than
the isolated differential data criterion.

\subsection{Finite freeness at the critical radius}
\begin{lemma}\label{critical}
Suppose that the comparison product
$G_*$ has residue tuple
$(\overline{\xi_i^*/\rho})_i$ in $\mathcal M_{\mathbf a^*}$.
We do not assume good reduction of $\chi_*$.
Take $e=0$ and fix 
$\mathbf b\in\mathcal A^{d_0}$ as the tuple
of exponents for the unknowns $x_i$ in the comparison polynomial $E$.
On the domain defined by
\[
 v(x_i)\ge\rc,\qquad v(y_i)\ge i\rc,
\]
consider
\begin{equation}\label{critgoal}
 \Phi_q=D_q\qquad(q\in I_0),\qquad v(D_q)>q\rc.
\end{equation}
Then the following hold.
\begin{enumerate}
\item[(i)] The integral model of \eqref{critgoal} is finite free
over the valuation ring of the constant field of rank
$p^{N_0}\operatorname{length}_k\mathcal M_{\mathbf b}$.
\item[(ii)] Every solution satisfies $v(x_i)=\rc$ for all $i$,
and the residue tuple $(\overline{x_i/\rho})_i$ belongs to
$\mathcal M_{\mathbf b}$.
\end{enumerate}
\end{lemma}

\begin{proof}
To prove (i), we first determine the equations of the
special fiber.
Put
\[
 Z=\rho X,\qquad z_i=x_i/\rho,\qquad w_i=y_i/\rho^i,
\]
and
\[
 \widetilde E=E(Z/\rho),\qquad \widetilde H=H(Z/\rho).
\]
The integral model has coordinate ring
\[
 \frac{\mathcal O\langle z_1,\ldots,z_{d_0},
 w_1,\ldots,w_{N_0}\rangle}
 {\left([Z^q](\widetilde E-\widetilde H^p)
 -D_q/\rho^q\mid q\in I_0\right)}.
\]
Since $v(D_q)>q\rc$ for every $q\in I_0$,
the equations of the special fiber are
\[
 [Z^q]\bar E=0\quad(q\in Q_0),\qquad
 w_i^p=[Z^{pi}]\bar E\quad(1\le i\le N_0),
\]
where $\bar E=\overline{\widetilde E}$.

We next compute the coefficients of the logarithmic
derivative of $\bar E$.
Put $A_{\rm pol}=k[z_1,\ldots,z_{d_0}]$ and
$\zeta_i^*=\overline{\xi_i^*/\rho}$.
Since $\bar E(0)=1$, we can write
\[
 \frac{\bar E'}{\bar E}=\sum_{q\ge1}c_qZ^{q-1}
\]
in $A_{\rm pol}[[Z]]$.
By \eqref{polynomial}, this is the logarithmic
derivative of the reduction of $G/G_*$.
Expanding the logarithmic derivatives gives
\[
 c_q=-\sum_i b_i\bigl(z_i^q-(-z_i)^q\bigr)
 +\sum_i a_i^*
 \bigl((\zeta_i^*)^q-(-\zeta_i^*)^q\bigr).
\]
Hence $c_q=0$ for even $q$.
Since $b_i,a_i^*\in\mathbb F_p$, we have $c_{pq}=c_q^p$.
Since $(\zeta_i^*)_i$ belongs to $\mathcal M_{\mathbf a^*}$,
we obtain
\[
 c_q=-2\sum_i b_i z_i^q+u\mathbf1_{q=u}
 \qquad(q\in Q_0).
\]
These identities hold in the polynomial ring $A_{\rm pol}$
before taking the quotient by the moment equations.
No reducedness assumption is involved.

We now show that the equations $[Z^q]\bar E=0$
for $q\in Q_0$ generate the ideal defining
$\mathcal M_{\mathbf b}$.
Put $\epsilon_q=[Z^q]\bar E$.
Since $\bar E'=\bar E\sum_{q\ge1}c_qZ^{q-1}$,
comparison of coefficients gives
\[
 q\epsilon_q=c_q+\sum_{1\le a<q}c_a\epsilon_{q-a}.
\]
Write $Q_0=\{q_1<\cdots<q_{d_0}\}$.
For every positive integer $a<q_j$, either $a$ is even
and $c_a=0$, or $a=p^m b$ for some $m\ge0$ and
$b\in Q_0$ with $b<q_j$.
In the latter case, we have $c_a=c_b^{p^m}$.
Hence
\[
 q_j\epsilon_{q_j}-c_{q_j}
 \in(c_{q_1},\ldots,c_{q_{j-1}})
 \qquad(1\le j\le d_0).
\]
Since $q_1=1$, we have $\epsilon_{q_1}=c_{q_1}$.
Suppose by induction that
\[
 (\epsilon_{q_1},\ldots,\epsilon_{q_{j-1}})
 =(c_{q_1},\ldots,c_{q_{j-1}}).
\]
Since $p\nmid q_j$, the element $q_j$ is invertible in $k$.
Hence
\[
\begin{aligned}
 (\epsilon_{q_1},\ldots,\epsilon_{q_j})
 &=(c_{q_1},\ldots,c_{q_{j-1}},q_j\epsilon_{q_j})\\
 &=(c_{q_1},\ldots,c_{q_{j-1}},c_{q_j}).
\end{aligned}
\]
By induction, we obtain the equality of ideals in $A_{\rm pol}$
\[
 ([Z^q]\bar E\mid q\in Q_0)
 =(c_q\mid q\in Q_0).
\]

We next prove that the integral model is finite free
over $\mathcal O$ and compute its rank.
Put
$A_{\mathbf b}=\Gamma(\mathcal M_{\mathbf b},
\mathcal O_{\mathcal M_{\mathbf b}})$.
Since
\[
 A_{\rm pol}/(c_q\mid q\in Q_0)=A_{\mathbf b},
\]
the special fiber algebra is
\[
 A_{\mathbf b}[w_1,\ldots,w_{N_0}]/
 (w_i^p-[Z^{pi}]\bar E\mid 1\le i\le N_0).
\]
It is free over $A_{\mathbf b}$ with basis
$\prod_i w_i^{a_i}$ for $0\le a_i<p$.
Hence its dimension over $k$ is
\[
 p^{N_0}\dim_k A_{\mathbf b}
 =p^{N_0}\operatorname{length}_k\mathcal M_{\mathbf b}.
\]
Since $\mathcal M_{\mathbf b}$ is finite by
Lemma~\ref{moments}(i) and the number of equations
equals the number of variables by Lemma~\ref{indexcount},
the regular sequence argument of Lemma~\ref{aux}(2)
gives finite freeness over $\mathcal O$ of rank
\[
 p^{N_0}\operatorname{length}_k\mathcal M_{\mathbf b}.
\]
This proves (i).

Finally, we prove (ii).
For any solution of \eqref{critgoal}, the residue tuple
$(\bar z_i)_i$ belongs to $\mathcal M_{\mathbf b}$.
By Lemma~\ref{moments}(i), we have $\bar z_i\ne0$
for every $i$.
Since $x_i=\rho z_i$ and $v(z_i)=0$, we obtain
\[
 v(x_i)=\rc,\qquad
 \overline{x_i/\rho}=\bar z_i.
\]
This proves (ii).
\end{proof}

\subsection{Construction of the reference cover}
We use the finite freeness result of Lemma~\ref{critical}
to lift a solution of the moment equations in Lemma~\ref{moments}.
We construct the reference cover without prescribing the last
Witt coordinate of its reduction.
Following the strategy in \cite[\S\S7.2 and~7.4]{O}, we
minimize the radius at which the left slope is less than $pU$.
We apply \cite[Corollary~5.3(ii)]{OWS} to obtain a minimum
and use Lemma~\ref{critical} for the coefficient correction.

By Lemma~\ref{moments}(ii), fix a tuple $\mathbf b\in\mathcal A^{d_0}$
with $\mathcal M_{\mathbf b}\ne\varnothing$.
Write $x_i=\rho y'_i$ and let $\mathcal B$ be the affinoid parameter
space for the characters
\eqref{chi} with this tuple, defined by
\[
 v(y'_i)=0,\qquad v((y'_i)^2-(y'_{i'})^2)=0\quad(i\ne i').
\]
These conditions say that the $x_i$ have valuation
$\rc$ and distinct nonzero residue pairs.
For each character $\chi'$ corresponding to a point of $\mathcal B$
defined over a finite extension of $K_0$, put
\[
 r(\chi')=
 \max\bigl(
 \{s\in(0,\rc]:\delta_{\chi'}'(s-)<pU\}
 \cup\{0\}\bigr).
\]
This maximum exists. By Lemma~\ref{ram-slopes}(i) the left
slope is constant on each of finitely many intervals $(s_{i-1},s_i]$
partitioning $(0,\rc]$. If any of these slopes is less than $pU$,
the last such interval contains its right endpoint.
If $r(\chi')<\rc$, then
all left slopes on $(r(\chi'),\rc]$ are $pU$ by \eqref{slope}.
Since $\delta_{\chi'}(\rc)=pU\rc$ by \eqref{depth}, we obtain
\[
 \delta_{\chi'}(s)=pUs\qquad(r(\chi')\le s\le\rc).
\]
\begin{lemma}\label{minimum}
The function $r$ attains its minimum on the characters in
$\mathcal B$ defined over finite extensions of $K_0$.
Moreover, the minimum is strictly smaller than $\rc$.
\end{lemma}
\begin{proof}
We first construct a relative Galois cover over
$\mathcal B$ in order to apply
\cite[Corollary~5.3(ii)]{OWS}.
Put
\[
 \Delta=
 \prod_i x_i
 \prod_{i<i'}(x_i^2-x_{i'}^2)
 \prod_{i,j}(x_i^2-\eta_j^2)
\]
and let
\[
 S=\operatorname{Spec}
 K_0[x_1,\ldots,x_{d_0},\Delta^{-1}].
\]
Since $v(\eta_j)>\rc=v(x_i)$ and
$v(x_i^2-x_{i'}^2)=2\rc$ for $i\ne i'$,
the parameter space $\mathcal B$ maps naturally to
$S^{\mathrm{an}}$.
By the definition of $S$, all branch sections of
$\mathbb P^1_{K_0}\times S\to S$ are pairwise disjoint.
Let $\mathcal Y_S$ be the normalization of
$\mathbb P^1_{K_0}\times S$ in the Kummer extension
defined by
\[
 Y^{p^n}=A(T)G(X)^{p^{n-1}}.
\]
Since $\mathbb P^1_{K_0}\times S$ is smooth over $K_0$,
the normalization morphism
\[
 \mathcal Y_S\longrightarrow\mathbb P^1_{K_0}\times S
\]
is finite.
Near a branch section, the Kummer equation can be written as
$Y^{p^n}=s^aV$, where $s$ is a local equation of the section
and $V$ is a unit.
After adjoining a $p^n$th root of $V$ in an \'etale
neighborhood and rescaling $Y$, the equation becomes
$Y'^{p^n}=s^a$ with $0<a<p^n$.
Putting $g=\gcd(a,p^n)$, its normalization is
\'etale locally the disjoint union of $g$ covers,
each given by
\[
 s=w^{p^n/g}.
\]
Hence the normalization morphism is finite flat of degree
$p^n$ and is \'etale away from the branch sections.
The cyclic action extends to $\mathcal Y_S$.
Since $\mathbb P^1_{K_0}\times S$ is normal, we have
\[
 \mathcal Y_S/C_{p^n}=\mathbb P^1_{K_0}\times S.
\]
Taking the analytification and pulling back along
$\mathcal B\to S^{\mathrm{an}}$, we obtain a finite flat cover
\[
 \mathcal Y_{\mathcal B}\longrightarrow
 (\mathbb P^1_{K_0})^{\mathrm{an}}\times\mathcal B
\]
of degree $p^n$ with the prescribed cyclic action and quotient.
Since the branch divisor is a disjoint union of sections
over $\mathcal B$, it is finite \'etale over $\mathcal B$.
The same branch condition holds at every step of the tower.
In the local model $s=w^{p^n/g}$, an intermediate quotient
has parameter $u=w^a$ for a divisor $a$ of $p^n/g$ on each
component, up to permutation of the components.
The reduced inverse image of $s=0$ on that quotient is given
by $u=0$, hence is locally a disjoint union of sections after
an \'etale base change. These reduced inverse images are finite
over $\mathcal B$, and \'etaleness descends. The branch locus
of each degree-$p$ step is the union of the components where
the ramification index of that step is $p$. It is therefore
finite \'etale over $\mathcal B$. The same local models give
smooth intermediate curves and finite flat quotient maps.
This gives a tower of relative Galois covers in the sense
of \cite[Definition~4.3]{OWS}.

We next show that the conditions on the branch points
and the geometric connectedness of the inverse images
of open disks are satisfied.
Put $D(s)=\{v(T)>s\}$. The family of open disks on the base
is the constant family $D(0)\times\mathcal B$.
Let $Q$ be a branch point of the degree-$p$ quotient
of the fixed cover.
Since this quotient has Galois group $C_p$,
its inertia group at $Q$ is $C_p$.
For any candidate cover $f\colon Y\to\mathbb P^1$,
let $I$ be the inertia group at a geometric point above $Q$.
Since the natural quotient map
\[
 \varphi\colon C_{p^n}\longrightarrow C_p
\]
maps $I$ onto the inertia group of the degree-$p$ quotient,
we have $\varphi(I)=C_p$.
Since every proper subgroup of $C_{p^n}$ is contained
in $\ker\varphi$, we obtain $I=C_{p^n}$.
Hence $Q$ is totally ramified in every candidate cover.
Since $v(Q)>\rc$, we have $Q\in D(s)$ for every
$0<s<\rc$.
Suppose that $f^{-1}(D(s))$ is not geometrically connected.
After passing to an algebraically closed complete extension
of the base field, we can write
\[
 f^{-1}(D(s))=V_1\sqcup V_2,
\]
where $V_1$ and $V_2$ are nonempty open and closed subsets.
Since $f$ is finite flat and $D(s)$ is connected,
both restrictions $f|_{V_1}$ and $f|_{V_2}$ are
surjective onto $D(s)$.
Hence
\[
 V_1\cap f^{-1}(Q)\ne\varnothing,\qquad
 V_2\cap f^{-1}(Q)\ne\varnothing.
\]
This contradicts the fact that $f^{-1}(Q)$ consists
of a single geometric point.
Therefore $f^{-1}(D(s))$ is geometrically connected.
Since all branch sections lie in $v(T)\ge\rc$ and are
finite \'etale over $\mathcal B$,
\cite[Assumptions~4.10 and~4.12 and
Notation~4.15]{OWS} hold with $r_0=\rc$.

We next show that every candidate is residually purely
inseparable.
By the proof of Lemma~\ref{ram-cartier}, this holds at
every geometric point of $\mathcal B$ and every rational
radius $0<s\le\rc$.
The finite extension of the constant field may depend
on the parameter and the radius, as allowed in
\cite[\S2.5.3]{OWS}.
Since every intermediate field of a purely inseparable
extension is purely inseparable over the base field,
the same condition holds for every nontrivial
cyclic quotient of the fixed cover.

We now show that the fixed cover satisfies the closed-disk
condition in \cite[Corollary~5.3(ii)]{OWS}.
Let $f_i\colon X_i\to\mathbb P^1$ be the quotient of
degree $p^i$ of the fixed cover for $1\le i\le n-1$,
and let $f_0$ be the identity.
Write $u_i$ for the final upper jump of $f_i$.
Fix a rational number $0<s\le\rc$ and put
\[
 D[s]=\{v(T)\ge s\}.
\]
We show by induction on $i$ that
$f_i^{-1}(D[s])$ is a closed disk.
Since $f_0$ is the identity, the assertion holds for $i=0$.
Suppose that $f_{i-1}^{-1}(D[s])$ is a closed disk.
Since all $u_i+1$ branch points of $f_i$ lie in $D[s]$,
\cite[Corollary~2.20(iv)]{OWS} gives
\[
 m_{\rm Swan}(s)=u_i.
\]
By Lemma~\ref{ram-quotient}, we have
\[
 \delta_{\psi_i}'(s-)=u_i=m_{\rm Swan}(s).
\]
Hence \cite[Corollary~2.20(iii)]{OWS}, applied with
$H=G=C_{p^i}$, shows that $f_i^{-1}(D[s])$
is a closed disk.
By induction, $f_{n-1}^{-1}(D[s])$ is a closed disk.
Since the quotient of every candidate by the unique subgroup
of order $p$ of $C_{p^n}$ is the fixed cover $f_{n-1}$,
the closed-disk condition in
\cite[Corollary~5.3(ii)]{OWS} is satisfied.

We now show that $r$ attains its minimum.
Since each candidate has $U+1+2d_0=pU+1$ branch points
in $D[s]$ for $0<s\le\rc$ and $\chi'$ is a faithful
character of $C_{p^n}$,
\cite[Corollary~2.20(iv)]{OWS} gives
\[
 m_{\rm Swan}(s)=pU.
\]
Thus the radii where the left slope is strictly less than
$m_{\rm Swan}(s)$ are exactly those in the definition of $r$.
With the same value zero for the empty set, we have
\[
 r(\chi')=\lambda_{\rm Swan}(\chi'),
\]
where $\lambda_{\rm Swan}$ is the function defined in
\cite[Corollary~5.3(ii)]{OWS}.
Since $\mathcal B$ is affinoid, it is quasi-compact
and quasi-separated.
Thus, by \cite[Corollary~5.3(ii)]{OWS},
there exists a character $\chi_0$ in $\mathcal B$,
defined over a finite extension of $K_0$, such that
\[
 r(\chi_0)=\min_{\chi'\in\mathcal B}r(\chi').
\]

Finally, we show that $r(\chi_0)<\rc$.
By Lemma~\ref{moments}(ii), there exists a residue solution.
Lifting this solution and applying Lemma~\ref{moments}(iii),
we obtain a character $\chi'\in\mathcal B$ satisfying
\[
 \delta_{\chi'}'(\rc-)=pU.
\]
Since $\delta_{\chi'}$ is piecewise linear by
Lemma~\ref{ram-slopes}(i), there exists $\varepsilon>0$
such that
\[
 \delta_{\chi'}'(s-)=pU
 \qquad(\rc-\varepsilon<s\le\rc).
\]
Hence, by the definition of $r(\chi')$, we obtain
\[
 r(\chi_0)\le r(\chi')\le\rc-\varepsilon<\rc.
\]
This completes the proof.
\end{proof}

\begin{lemma}\label{correction}
Let $\chi_*$ be a character in $\mathcal B$ with
$0<r(\chi_*)<\rc$. After a finite extension of $K_0$,
there exists a character $\chi$ in $\mathcal B$ such that
\[
 r(\chi)<r(\chi_*).
\]
\end{lemma}

\begin{proof}
Write $\chi_*=\kk_n(A)+\kk_1(G_*)$ and put $r=r(\chi_*)$.
We first determine the form of $\omega_{\chi_*}(r)$.
Since $0<r<\rc$, the definition of $r(\chi_*)$ gives
\[
 \delta_{\chi_*}(s)=pUs\quad(r\le s\le\rc),\qquad
 \delta_{\chi_*}'(r-)<pU.
\]
In particular, $r$ is a rational breakpoint by
Lemma~\ref{ram-slopes}(i).
Since $\delta_{\chi_*}'(\rc-)=pU$, the residue tuple of
$G_*$ belongs to $\mathcal M_{\mathbf b}$ by
Lemma~\ref{moments}(iii).
Since $\delta_{\chi_*}(r)=pUr$, Lemma~\ref{ram-cartier}(iv)
gives $\mathcal C\omega_{\chi_*}(r)=\omega_\psi(r)$.
By Lemma~\ref{ram-quotient}, we have
$\omega_\psi(r)=ct^{-U-1}dt$ for some $c\in k^\times$.
Since all branch points of $\chi_*$ have valuation greater
than $r$ and $\delta_{\chi_*}'(r+)=pU$,
Lemma~\ref{ram-slopes}(ii)--(iii) shows that
$\omega_{\chi_*}(r)$ is regular outside zero and
has a pole of order $pU+1$ at zero.
Hence it is a linear combination of $t^{-q-1}dt$ for
$1\le q\le pU$.
Since $\omega_{\chi_*}(r)$ is anti-invariant,
only odd $q$ occur.
Since
\[
 \mathcal C(t^{-q-1}dt)=
 \begin{cases}
 t^{-q/p-1}dt & (p\mid q),\\
 0 & (p\nmid q),
 \end{cases}
\]
comparison with $\omega_\psi(r)=ct^{-U-1}dt$ gives
\[
 \omega_{\chi_*}(r)=Ct^{-pU-1}dt+df,
 \qquad f=\sum_{q\in Q_0}\bar f_qt^{-q},
\]
where $C=c^p\ne0$.
Since $\delta_{\chi_*}'(r-)<pU$, the left slope formula in
Lemma~\ref{ram-slopes}(ii) gives $df\ne0$.

We next construct a coefficient solution that will
cancel the exact differential $df$.
Put $\beta=pU(\rc-r)$ and choose integral lifts
$f_q$ of $\bar f_q$.
In Lemma~\ref{critical}, take $G_*$ as the comparison
product and prescribe
\[
 D_{pi}=0\quad(1\le i\le N_0),\qquad
 D_q=-\pa_\beta\pa_r^qf_q\quad(q\in Q_0).
\]
Since $f_q$ is integral and $q<pU$ for every $q\in Q_0$,
we have
\[
\begin{aligned}
 v(D_q)-q\rc
 &\ge\beta+qr-q\rc\\
 &=(pU-q)(\rc-r)>0.
\end{aligned}
\]
Since $D_{pi}=0$, we also have $v(D_{pi})>pi\rc$.
Hence the hypotheses of Lemma~\ref{critical} are satisfied.
By Lemma~\ref{critical}(i), the coefficient equations
define a finite free algebra of rank
$p^{N_0}\operatorname{length}_k\mathcal M_{\mathbf b}$.
Since $\mathcal M_{\mathbf b}\ne\varnothing$,
this rank is positive.
As in the proof of Lemma~\ref{aux}(2), a solution exists
after a finite extension of $K_0$.
By Lemmas~\ref{critical}(ii) and \ref{moments}(i),
its parameter belongs to $\mathcal B$.

We now determine the valuation $v_r(\Phi)$ and the
reduction of $\Phi_r/\pa_\beta$.
Since $v(x_i)\ge\rc$, $v(\xi_i^*)=\rc$ and
$v(y_i)\ge i\rc$, we have
\[
 E(Z/\rho),\ H(Z/\rho)\in\mathcal O[Z].
\]
Hence
\[
 \Phi(Z/\rho)
 =E(Z/\rho)-H(Z/\rho)^p
 =\sum_q\frac{\Phi_q}{\rho^q}Z^q
 \in\mathcal O[Z],
\]
which gives $v(\Phi_q)\ge q\rc$ for every $q$.
Since $r<\rc$, we have $v(\rho/\pa_r)=\rc-r>0$.
Since $E(0)=H(0)=1$ and
\[
 E_r(Z)=E\left(\frac{(\rho/\pa_r)Z}{\rho}\right),
 \qquad
 H_r(Z)=H\left(\frac{(\rho/\pa_r)Z}{\rho}\right),
\]
we obtain $\bar E_r=\bar H_r=1$.
For $q>pU$, we have
\[
 v(\Phi_q)-qr\ge q(\rc-r)>\beta.
\]
Since $\deg\Phi\le pN_0$ and $\Phi_{pi}=0$
for $1\le i\le N_0$, every coefficient of positive
degree divisible by $p$ vanishes, including $\Phi_{pU}$.
Suppose that $v_r(\Phi)<\beta$.
Since $\beta<\alpha$, Lemma~\ref{lead}(ii) gives an
odd integer $q$ prime to $p$ such that
\[
 v(\Phi_q)-qr=v_r(\Phi)<\beta.
\]
If $q\in Q_0$, then the prescribed coefficient
$\Phi_q=D_q$ gives
\[
 v(\Phi_q)-qr=\beta+v(f_q)\ge\beta,
\]
a contradiction.
If $q>pU$, then the preceding bound also gives a
contradiction.
Hence $v_r(\Phi)\ge\beta$.
Since $df\ne0$, there exists $q\in Q_0$ with
$\bar f_q\ne0$.
Since $v(f_q)=0$ for such $q$, we have
$v(\Phi_q)-qr=\beta$.
Consequently, $v_r(\Phi)=\beta$.
Applying Lemma~\ref{lead}(ii) once more gives
\[
 \overline{\Phi_r/\pa_\beta}
 =-\sum_{q\in Q_0}\bar f_qZ^q.
\]

We next compute the depth and the differential Swan
conductor of the character $\chi$ obtained from
this coefficient solution.
By Lemma~\ref{lead}, we have
\[
 \delta_{\chi-\chi_*}(r)=\alpha-\beta=pUr,
 \qquad \omega_{\chi-\chi_*}(r)=-df.
\]
Since
\[
 \omega_{\chi_*}(r)+\omega_{\chi-\chi_*}(r)
 =Ct^{-pU-1}dt\ne0,
\]
additivity gives
\[
 \omega_\chi(r)=Ct^{-pU-1}dt,\qquad
 \delta_\chi(r)=pUr.
\]
By the left slope formula in
Lemma~\ref{ram-slopes}(ii), we obtain
$\delta_\chi'(r-)=pU$.

Finally, we show that $r(\chi)<r(\chi_*)$.
Since $\delta_\chi(\rc)-\delta_\chi(r)=pU(\rc-r)$ and
all slopes on $[r,\rc]$ are at most $pU$, we have
\[
 \delta_\chi(s)=pUs\qquad(r\le s\le\rc).
\]
Since $\delta_\chi'(r-)=pU$ and $\delta_\chi$ is
piecewise linear, there exists $\varepsilon>0$ such that
\[
 \delta_\chi(s)=pUs\qquad(r-\varepsilon\le s\le\rc).
\]
Taking $\varepsilon<r$, we obtain
\[
 r(\chi)\le r-\varepsilon<r(\chi_*).
\]
\end{proof}

\begin{proposition}\label{equal}
Let $\psi=\kk_{n-1}(A)$ be the character of the fixed quotient
satisfying the induction hypothesis. After a finite extension of
$K_0$, there exists a character $\chi_*=\kk_n(A)+\kk_1(G_*)$
of the form \eqref{chi} with $e=0$, having good reduction
and final upper jump $M_0=pU$.
All its $d_0$ new pairs have valuation $\rc$.
\end{proposition}

\begin{proof}
By Lemma~\ref{minimum}, after a finite extension of $K_0$,
there exists a character $\chi_*$ in $\mathcal B$ minimizing $r$,
and $r(\chi_*)<\rc$.
If $r(\chi_*)>0$, Lemma~\ref{correction} gives a character
$\chi$ in $\mathcal B$ over a finite extension of $K_0$ such that
$r(\chi)<r(\chi_*)$, contradicting minimality.
Hence $r(\chi_*)=0$.
Since $r(\chi_*)=0$, the definition of $r$ and
\eqref{depth}--\eqref{slope} give
\[
 \delta_{\chi_*}(s)=pUs\qquad(0\le s\le\rc).
\]
In particular,
\[
 \delta_{\chi_*}(0)=0,\qquad \delta_{\chi_*}'(0+)=pU.
\]
Since $\delta_{\chi_*}(0)=0$, the reduction $\bar\chi_*$ is
well defined by \cite[\S5.3.1]{OW} and satisfies
$p\bar\chi_*=\bar\psi$ by \cite[Proposition~5.9(iii)]{OW}.
The restriction of $\bar\psi$ to $k((x))$ has order $p^{n-1}$
by the induction hypothesis. Since $p^n\bar\chi_*=0$,
the restriction of $\bar\chi_*$ to $k((x))$ has order $p^n$.
Since $k$ is algebraically closed, this local extension is
totally ramified at $x=0$.
Let $M$ be its final upper jump. By Lemma~\ref{ram-good}(i),
we have
\[
 M=\delta_{\chi_*}'(0+)=pU.
\]
By the definition of $\mathcal B$, the $2d_0$ new branch points
are distinct, have valuation $\rc$, and are disjoint from the
$U+1$ old branch points, which have valuation greater than $\rc$.
Thus $\chi_*$ has exactly $U+1+2d_0=pU+1$ branch points.
By Lemma~\ref{ram-good}(ii), it has good reduction
(cf. \cite[Proposition~6.11]{OW}).
\end{proof}

\subsection{Computing depth from a polynomial}
\label{sec:map}

Fix the reference character $\chi_*$ of
Proposition~\ref{equal} and its product $G_*$.
By the proof of Proposition~\ref{equal}, we have
\[
 \delta_{\chi_*}(s)=pUs\qquad(0\le s\le\rc).
\]
For every rational $0<s<\rc$, all $pU+1$ branch
points reduce to zero.
Since $\chi_*$ has good reduction,
equality in \cite[Corollary~5.15]{OW} gives
\[
 \ord_0(\omega_{\chi_*}(s))=-pU-1,\qquad
 \ord_a(\omega_{\chi_*}(s))=0
 \quad(a\in k^\times).
\]
Since the divisor of $\omega_{\chi_*}(s)$ has degree $-2$,
we obtain
\[
 \omega_{\chi_*}(s)=ct^{-pU-1}dt
\]
for some $c\in k^\times$ depending on $s$.

\begin{proposition}\label{test}
Fix $0\le e<p$ and a tuple $\mathbf a\in\mathcal A^{d_e}$.
Let $\chi$ be the corresponding character \eqref{chi}, use the
comparison polynomial $E$ for the reference character $\chi_*$,
and let $H,\Phi$ be as in \eqref{map}.
Let $0<s<\rc$ be rational and suppose that $v(x_i)\ge s$
for every $i$. Then the following hold.
\begin{enumerate}
\item[(i)] If $\Phi_{pi}=0$ for $1\le i\le N_e$, then
\begin{equation}\label{depthformula}
 \delta_\chi(s)=
 \max\left(\{pUs\}\cup
 \{\alpha+qs-v(\Phi_q)\mid q\in Q_e\}\right).
\end{equation}
\item[(ii)] Let $pUs\le\delta<\alpha$ be rational and put
$\beta=\alpha-\delta$. Suppose that
$v(\Phi_{pi})\ge\beta+pis$ for $1\le i\le N_e$.
Then
\begin{equation}\label{iff}
 \delta_\chi(s)\le\delta
 \ \Longleftrightarrow\
 v(\Phi_q)\ge\beta+qs\ (q\in Q_e)
 \ \Longleftrightarrow\
 v_s(\Phi)\ge\beta.
\end{equation}
Under these equivalent conditions, the differential of
$\chi-\chi_*$ at depth $\delta$ is
\begin{equation}\label{coef}
 \frac{d\,\overline{\Phi_s/\pa_\beta}}
      {\bar H_s^{\,p}},
 \qquad Z=t^{-1},
\end{equation}
where the differential is interpreted as zero if the difference
has depth less than $\delta$.
\end{enumerate}
\end{proposition}

\begin{proof}
Suppose first that $\Phi_{pi}=0$ for every $i$
and put $\mu=v_s(\Phi)$.
If $\mu<\alpha-pUs$, Lemma~\ref{lead}(i) and
additivity give $\delta_\chi(s)=\alpha-\mu$.
Let $q_0$ be the least degree occurring in
$\Pi_s=\overline{\Phi_s/\pa_\mu}$.
By Lemma~\ref{lead}(ii), $q_0$ is odd and prime to $p$.
Since $\ord_\infty\omega_\chi(s)=q_0-1$,
the left slope bound in \eqref{slope} gives
$q_0\le M_e$.
Thus $q_0\in Q_e$ and
$\mu=v(\Phi_{q_0})-q_0s$.
If $\mu\ge\alpha-pUs$, the difference character has
depth at most $pUs$.
Additivity gives $\delta_\chi(s)\le pUs$, while
\eqref{depth} gives the reverse inequality.
Thus $\delta_\chi(s)=pUs$, including the case in which
the two summands have equal depth.
This proves \eqref{depthformula} and \eqref{iff}.
Formula \eqref{coef} follows from Lemma~\ref{lead}(ii).
In the general case, take $H^\circ$ as in
Lemma~\ref{aux}(2) and put $\Phi^\circ=E-(H^\circ)^p$.
By Lemma~\ref{aux}(3), we have
\[
 v_s(\Phi-\Phi^\circ)\ge\beta,\qquad
 \overline{(\Phi_s-\Phi_s^\circ)/\pa_\beta}
 \in k[Z^p].
\]
Since $v_s(\Phi-\Phi^\circ)\ge\beta$, for every $q$ we have
$v(\Phi_q-\Phi_q^\circ)\ge\beta+qs$. Hence
\[
 \begin{aligned}
 v(\Phi_q)\ge\beta+qs&\Longleftrightarrow
 v(\Phi_q^\circ)\ge\beta+qs,\\
 v_s(\Phi)\ge\beta&\Longleftrightarrow v_s(\Phi^\circ)\ge\beta.
 \end{aligned}
\]
Since $d\overline{(\Phi_s-\Phi_s^\circ)/\pa_\beta}=0$ and
$\bar H_s^\circ=\bar H_s$, formula \eqref{coef} is also unchanged.
\end{proof}

\begin{corollary}\label{gauss}
With $\chi$, $\chi_*$ and $\Phi$ as in Proposition~\ref{test},
suppose that $v(x_i)>0$ for every $i$ and that
\[
 \Phi_{pi}=0\quad(1\le i\le N_e),\qquad
 \Phi_q=\lambda^p f_q\quad(q\in Q_e),
\]
where the $f_q$ are integral. Then the following hold.
\begin{enumerate}
\item[(i)] We have $\delta_\chi(0)=0$, and the reduction of $\chi$
is the sum of the reference reduction and the Artin--Schreier
character defined by
\[
 \sum_{q\in Q_e}\bar f_qx^{-q}.
\]
\item[(ii)] If $e=0$, or if $e>0$ and $|f_{M_e}|=1$,
then $\chi$ has good reduction with final upper jump $M_e$.
\end{enumerate}
\end{corollary}

\begin{proof}
For sufficiently small $s>0$, apply \eqref{iff}
with $\delta=M_es$ to obtain
$v_s(\Phi)\ge\alpha-M_es$.
Consequently every coefficient satisfies
$v(\Phi_q)\ge\alpha+(q-M_e)s$.
Letting $s$ tend to zero gives $v_0(\Phi)\ge\alpha$.
For $q>M_e$, fixing any one such positive $s$
gives the strict inequality $v(\Phi_q)>\alpha$.
By Lemma~\ref{aux}(1), we have $\bar H_0=1$.
Since $p/\lambda^{p-1}\equiv-1$, the substitution
$Y_0=1+\lambda Y_1$ in $Y_0^p=E/H^p$ gives the
Artin--Schreier reduction
\[
 Y_1^p-Y_1=\overline{\Phi/\lambda^p}.
\]
The reduced polynomial has no terms of degree
divisible by $p$.
By anti-invariance and uniqueness of the standard
Artin--Schreier representative, it has no terms
of even degree.
Writing $[b]_{\rm AS}$ for the Artin--Schreier class of $b$, we obtain
\[\overline{\chi-\chi_*}=\left[\sum_{q\in Q_e}\bar f_qx^{-q}\right]_{\rm AS}.\]
Since $\chi_*$ has good reduction, this gives (i).
Under the final hypothesis, \eqref{depthformula}
gives $\delta_\chi(s)=M_es$ for sufficiently
small $s>0$.
Hence $\delta_\chi'(0+)=M_e$.
By Lemma~\ref{ram-good}(i), the final upper jump
of the reduction is $M_e$.
By Lemma~\ref{ram-good}(iii), $\chi$ has exactly
$M_e+1$ distinct branch points.
Thus $\chi$ has good reduction by
Lemma~\ref{ram-good}(ii).
\end{proof}

\section{The coefficient equations and their solutions}\label{sec:chart}
\begin{lemma}\label{flat}
Let $\mathcal S$ be a smooth connected affinoid space over $K_0$ and
$Y\subset \mathcal S\times\mathbb D^m$ be the closed subspace defined by
$m$ analytic equations $F_1=\cdots=F_m=0$, where $\mathbb D^m$
is the closed unit polydisk with coordinates $Z_1,\ldots,Z_m$.
If, for each disk coordinate, the set of its residue values
over all geometric closed points of $Y$ is finite,
then $Y$ is finite locally free over $\mathcal S$.
\end{lemma}
\begin{proof}
Let $A$ be the base algebra and put
\[
 C=A\langle Z_1,\ldots,Z_m\rangle/(F_1,\ldots,F_m).
\]
There is nothing to prove if $C=0$.
For each $i$, let $a_{i,1},\ldots,a_{i,r_i}\in k$
be the finitely many possible residue values of $Z_i$.
Choose lifts $\widetilde a_{i,j}\in\mathcal O_{K_0}$
of $a_{i,j}$ and put
\[
 g_i(T)=\prod_{j=1}^{r_i}(T-\widetilde a_{i,j})
 \in\mathcal O_{K_0}[T].
\]
Since
\[
 \overline{g_i(Z_i(y))}=0
\]
at every geometric closed point $y$ of $Y$, we have
$|g_i(Z_i(y))|<1$.
The affinoid maximum principle gives
$\|g_i(Z_i)\|_{\rm sp}<1$. Thus $g_i(Z_i)$ is
topologically nilpotent, also when $C$ is nonreduced.

Choose a Tate presentation
\[
 A=K_0\langle W_1,\ldots,W_\ell\rangle/I.
\]
Let $A_0$ be the image of
$\mathcal O_{K_0}\langle W_1,\ldots,W_\ell\rangle$ in $A$,
and let $C_0$ be the image of
\[
 \mathcal O_{K_0}
 \langle W_1,\ldots,W_\ell,Z_1,\ldots,Z_m\rangle
\]
in $C$.
Since $K_0$ is finite over $\Frac W(k)$, it is complete and
discretely valued. Let $\pi$ be a uniformizer. In each Tate
presentation the integral restricted power series form the
unit ball for the Gauss norm. The quotient map is open, and
the images of this ball and its multiples by $\pi^n$ form a
neighborhood basis of zero. Thus the induced topologies on
$A_0$ and $C_0$ are their $\pi$-adic topologies.
As open additive subgroups, they are also closed in the complete
Banach algebras $A$ and $C$, respectively. Hence both rings
are separated and complete for the $\pi$-adic topology.
Since $g_i(Z_i)$ is topologically nilpotent, there exists
an integer $n_i>0$ such that $g_i(Z_i)^{n_i}\in\pi C_0$.
Put $d_i=n_i\deg g_i$.
Then each $\bar Z_i$ satisfies the monic equation
\[
 \bar g_i(\bar Z_i)^{n_i}=0
\]
of degree $d_i$ in $C_0/\pi C_0$.
Since a restricted power series reduces modulo $\pi$
to a polynomial, the natural map
\[
 (A_0/\pi A_0)[Z_1,\ldots,Z_m]
 \longrightarrow C_0/\pi C_0
\]
is surjective.
Since each $\bar Z_i$ satisfies a monic equation
of degree $d_i$, the algebra $C_0/\pi C_0$ is generated
as an $A_0/\pi A_0$-module by the finitely many monomials
\[
 \prod_{i=1}^m\bar Z_i^{a_i},
 \qquad 0\le a_i<d_i.
\]
Let $b_1,\ldots,b_t\in C_0$ lift these monomials.
For $c\in C_0$, set $c_0=c$ and successively write
$c_n=\sum_i a_{i,n}b_i+\pi c_{n+1}$ with $a_{i,n}\in A_0$
and $c_{n+1}\in C_0$. The sums
$a_i=\sum_{n\ge0}\pi^n a_{i,n}$ converge in $A_0$.
Since $\pi^n c_n\to0$ in $C_0$, we have $c=\sum_i a_i b_i$.
Since $A=A_0[1/\pi]$ and $C=C_0[1/\pi]$, we obtain
\[
 C=\sum_{i=1}^t Ab_i.
\]
Thus $C$ is finite over $A$.

Put $d=\dim \mathcal S$.
Let $y$ be a closed point of $Y$ and let $b$ be its image
in $\mathcal S$.
Let $S$ be the local ring of $\mathcal S\times\mathbb D^m$ at $y$
and put $S_Y=S/(F_1,\ldots,F_m)$.
Since $\mathcal S$ is smooth and connected, $S$ is a regular
local ring of dimension $d+m$.
Since $Y$ is defined by $m$ equations and is finite
over $\mathcal S$, we have
\[
 d=\dim S-m\le\dim S_Y\le d.
\]
Since $\dim S_Y=\dim S-m$, the elements
$F_1,\ldots,F_m$ form a regular sequence in $S$.
Hence $S_Y$ is Cohen--Macaulay of dimension $d$.
Put $A_b=\mathcal O_{\mathcal S,b}$.
Since $A_b$ is regular of dimension $d$ and the fibers
of $Y\to \mathcal S$ are zero-dimensional, we have
\[
 \dim S_Y=\dim A_b+\dim(S_Y/\mathfrak m_{A_b} S_Y).
\]
By miracle flatness \cite[Tag~00R4]{Stacks},
$S_Y$ is flat over $A_b$.
Let $\mathfrak n\subset C$ and $\mathfrak m\subset A$ be the
maximal ideals of $y$ and $b$. At a rigid point the algebraic
and analytic local rings have canonically isomorphic completions.
In particular,
\[
 \widehat{A_{\mathfrak m}}\simeq\widehat{A_b},\qquad
 \widehat{C_{\mathfrak n}}\simeq\widehat{S_Y}.
\]
Since the local map $A_b\to S_Y$ is flat, the induced map on
completions is flat. Hence $\widehat{C_{\mathfrak n}}$ is flat
over $A_{\mathfrak m}$. Faithful flatness of
$C_{\mathfrak n}\to\widehat{C_{\mathfrak n}}$ gives flatness
of $C_{\mathfrak n}$ over $A_{\mathfrak m}$. This holds at
every maximal ideal of $C$, hence $C$ is finite flat, and
therefore locally free, over $A$.
\end{proof}
In particular, the lemma applies if all disk coordinates
have absolute value less than one.
\subsection{Ordinary targets}
Fix $0\le e<p$ and $\mathbf a\in\mathcal A^{d_e}$.
All coefficient equations use the reference product $G_*$ of
Proposition~\ref{equal}. Fix positive rational numbers $r_y,r_-,r_1,r_2,r_+$
such that
\[
 0<r_y<r_-<r_1<r_2<r_+<\rs/(4p).
\]
Let $s_0$ be a rational number with $r_-\le s_0\le\rs$.
Unless otherwise specified, we work on the closed
polydisk defined by
\begin{equation}\label{disk}
 v(x_i)\ge s_0,\qquad v(y_i)\ge ir_y.
\end{equation}
Let $\mathbf f=(f_q)_{q\in Q_e}$ be a tuple of integral elements
of $K_0$. We call $\mathbf f$ an \emph{ordinary target} if either
$e=0$ or $|f_{M_e}|=1$.
We impose the coefficient equations
$F_q=0$ for $q\in I_e$, where
\begin{equation}\label{normal}
 F_q=\begin{cases}
 \Phi_q & \text{if } p\mid q,\\
 \Phi_q-\lambda^p f_q & \text{if } q\in Q_e.
 \end{cases}
\end{equation}
For the affinoid algebra below, rescale the coordinates by
\[
 x_i\mapsto x_i/\pa_{s_0},\qquad y_i\mapsto y_i/\pa_{ir_y},
\]
and use the same notation for the rescaled variables and equations.
All valuation conditions on the variables $x_i$ and $y_i$
will continue to refer to the original, unscaled variables. We define the quotient algebra
\[
 B_e(\mathbf a)=
 \frac{K_0\langle x_1,\ldots,x_{d_e},y_1,\ldots,y_{N_e}\rangle}
 {(F_q\mid q\in I_e)}.
\]
The choice of target and of $s_0$ is suppressed in this notation.
By Lemma~\ref{indexcount}, there are $d_e+N_e$ equations in
$d_e+N_e$ unknowns.

\begin{proposition}\label{ordinary}
Fix $0\le e<p$ and $\mathbf a\in\mathcal A^{d_e}$.
For the ordinary targets in \eqref{normal}, the following hold.
\begin{enumerate}
\item[(i)] The algebra $B_e(\mathbf a)$ is finite-dimensional over
$K_0$, and its dimension is independent of $s_0$ and the target
coefficients.
\item[(ii)] If $e>0$, the same dimension is obtained when
$-\rs\le v(f_{M_e})\le0$ and the other coefficients are integral.
\item[(iii)] For every target in (i) or (ii), every solution satisfies $v(x_i)>\rs$ and $v(y_i)\ge i\rs$,
in the original coordinates.
\end{enumerate}
\end{proposition}

\begin{proof}
We first prove (iii), working at a geometric solution.
Put $\gamma=-v(f_{M_e})$ if $e>0$ and $\gamma=0$ otherwise.
For both types of targets, $0\le\gamma\le\rs$.
By Proposition~\ref{test}(i), we have
$\delta_\chi(s)=M_es+\gamma$ for sufficiently small $s>0$.
Since $v(x_i)\ge s_0>0$, Lemma~\ref{position} applies at
such a radius and gives $v(x_i)>\rs$.
Applying Lemma~\ref{aux}(1) at $\rs$, we obtain
$v(y_i)\ge i\rs>ir_y$.
This proves (iii). In particular, every solution lies
strictly inside the polydisk \eqref{disk}.

To prove (i) and (ii), we consider the coefficients
$f_q$ as variables and define the parameter space
$\mathcal T$ as follows.
If $e=0$, put
\[
 \mathcal T=\{(f_q)_{q\in Q_0}\mid v(f_q)\ge0
 \text{ for all }q\in Q_0\}.
\]
If $e>0$, put
\[
 \mathcal T=
 \left\{(f_q)_{q\in Q_e}\ \middle|\
 \begin{array}{l}
 -\rs\le v(f_{M_e})\le0,\\
 v(f_q)\ge0\quad(q\ne M_e)
 \end{array}
 \right\}.
\]
Since $\mathcal T$ is a closed polydisk if $e=0$
and a product of a closed polydisk with a closed
annulus if $e>0$, it is smooth and connected.
Over $\mathcal T$, consider the family defined by
$F_q=0$ for $q\in I_e$ in the polydisk \eqref{disk}.
By (iii), all rescaled disk coordinates at every geometric
closed point have absolute value less than one.
Hence Lemma~\ref{flat} shows that the projection of
this family to $\mathcal T$ is finite locally free.
Since $\mathcal T$ is connected, its rank is constant.
The fiber over a $K_0$-rational target has coordinate algebra
$B_e(\mathbf a)$. Hence $\dim_{K_0}B_e(\mathbf a)$ equals
this constant rank and is independent of the target coefficients.
Since every solution satisfies $v(x_i)>\rs$ by (iii),
changing $s_0$ within $r_-\le s_0\le\rs$ preserves
all solutions and their completed local rings.
Hence $\dim_{K_0}B_e(\mathbf a)$ is also independent
of $s_0$.
This proves (i) and (ii).
\end{proof}

Put
\begin{equation}\label{lengthdef}
 \ell_e(\mathbf a)=\dim_{K_0}B_e(\mathbf a),\qquad
 \nu_e(\mathbf a)=p^{-N_e}\ell_e(\mathbf a).
\end{equation}
Here $\ell_e(\mathbf a)$ counts solutions
with multiplicity, where the multiplicity of a solution
is the length of its local Artin ring after base change
to $\overline K_0$.

For the reference tuple, taking $G=G_*$ and $H=F$
gives a solution for the zero target.
Hence $\nu_0(\mathbf a)>0$ for some $\mathbf a$.

\begin{lemma}\label{target}
Let $\bar\chi,\bar\chi_*\in H^1(k((x)),\mathbb Z/p^n)$
be characters negated by $x\mapsto-x$.
Suppose that $p\bar\chi=p\bar\chi_*$ as marked quotient
characters and that their final upper jumps are $M_e$
and $pU$, respectively, where $U$ is the final upper
jump of their common quotient character and $0\le e<p$.
Then $\bar\chi-\bar\chi_*$ is an
Artin--Schreier character with standard representative
\[
 \sum_{q\in Q_e}b_qx^{-q},\qquad b_q\in k.
\]
If $e>0$, then $b_{M_e}\ne0$. Consequently, integral lifts of
the $b_q$ give an ordinary target.
The same conclusion holds over $k(x)$ if both characters are
unramified at every point of $\PP^1_k$ other than $x=0$ and their
marked quotient characters agree over $k(x)$.
\end{lemma}

\begin{proof}
The equality of quotient characters implies
$p(\bar\chi-\bar\chi_*)=0$.
By the uniqueness of standard Artin--Schreier--Witt representatives
in the fixed coordinate $x$, we can write them as
\[
 \mathbf f=(f_1,\ldots,f_{n-1},f_n),\qquad
 \mathbf f_*=(f_1,\ldots,f_{n-1},f_n^*).
\]
Since their first $n-1$ components are equal, their difference
in the Witt group is
\[
 \mathbf f-\mathbf f_*=(0,\ldots,0,f_n-f_n^*)
 =V^{n-1}(f_n-f_n^*).
\]
Thus $\bar\chi-\bar\chi_*$ is the Artin--Schreier character
represented by $f_n-f_n^*$.
Its unique standard representative is a polynomial in $x^{-1}$
without a constant term and with exponents prime to $p$.
Since the difference character is negated by $x\mapsto-x$,
uniqueness of its standard representative forces every nonzero
term to have odd degree.

Since both Witt vectors are in standard form and their first
$n-1$ components have final upper jump $U$, the
Artin--Schreier--Witt conductor formula
\cite[Theorem~1.1]{Garuti}, in the local form
\cite[Lemma~3.4]{OP}, gives the final upper jumps
$\max(pU,\deg f_n)$ and $\max(pU,\deg f_n^*)$, respectively,
with $\deg 0=-\infty$.
Thus, taking degrees in $x^{-1}$, we have
\[
 \deg f_n^*\le pU,\qquad \deg f_n\le M_e,
 \qquad \deg f_n=M_e\quad(e>0).
\]
Consequently $f_n-f_n^*=\sum_{q\in Q_e}b_qx^{-q}$, with
$b_{M_e}\ne0$ if $e>0$.

For the global assertion, subtract this polynomial character
from $\bar\chi-\bar\chi_*$. The resulting character is trivial
at $x=0$ and unramified everywhere on $\mathbb P^1_k$.
It is trivial because $\mathbb P^1_k$ has no nontrivial connected
finite \'etale covers. This proves the asserted global identity.
\end{proof}

\subsection{Coefficients at positive radius}
Fix $0\le j<p$ and
$\mathbf b\in\mathcal A^{d_j}$.
For rational numbers $r_1\le r\le r_2$ and
$0\le\gamma\le\rs$, put
\[
 \delta=M_jr+\gamma,\qquad \beta=\alpha-\delta>0.
\]
Let $\mathcal D_j$ be the parameter space with coordinates
$C_q$ for $q\in I_j$ defined by $|C_q|\le1$ for every $q$ and,
if $j>0$, by the additional condition $|C_{M_j}|=1$.
Thus $\mathcal D_j$ is a closed unit polydisk for $j=0$
and a product of a closed unit polydisk and a closed annulus
for $j>0$. In particular, it is smooth and connected.

\begin{proposition}\label{chart}
Let $j,\mathbf b,r,\gamma,\delta,\beta$ and $\mathcal D_j$
be as above. Let $\mathcal X_j(\mathbf b;r,\gamma)$ be the closed
subspace of the product of $\mathcal D_j$ and the polydisk
\eqref{disk} for $e=j$ and $s_0=\rs$, defined by
\begin{equation}\label{chartmap}
 \Phi_q=\pa_\beta\pa_r^q C_q\qquad(q\in I_j).
\end{equation}
Then the following hold.
\begin{enumerate}
\item[(i)] The projection to $\mathcal D_j$ is finite locally
free of rank $\ell_j(\mathbf b)$.
\item[(ii)] At every geometric closed point, we have
\begin{align}
 v(x_i)&>\rs,\quad v(y_i)>ir,\quad
 v_r(\Phi)\ge\beta,\label{strict}\\
 v(\Phi_q)&>\beta+qr\qquad(q>M_j,\ p\nmid q).
 \label{higher}
\end{align}
\item[(iii)] If $j>0$, then at every geometric closed point,
$\delta_\chi(r)=\delta$ and $\delta_\chi'(r+)=M_j$.
\end{enumerate}
\end{proposition}

\begin{proof}
Since $v(x_i)\ge\rs>r$, we have $\bar E_r=1$
and $\bar H_r=1$ by Lemma~\ref{aux}(1).
Proposition~\ref{test}(ii) gives $v_r(\Phi)\ge\beta$
and $\delta_\chi(r)\le\delta$.
By \eqref{coef}, the differential of $\chi-\chi_*$
at depth $\delta$ is $d\overline{\Phi_r/\pa_\beta}$.
By additivity, the differential of $\chi-\chi_*$ at depth
$\delta$ is the difference of the differentials of $\chi$ and
$\chi_*$ at this depth, taking a differential to be zero if
its character has smaller depth.
By Lemma~\ref{ram-slopes}(ii), the pole order at zero of each
of these differentials is at most $M_j+1$.
Consequently, for $q>M_j$ with $p\nmid q$, the coefficient of
$t^{-q-1}dt$ vanishes. This is precisely \eqref{higher}.

If $j>0$, then $\delta>pUr$ and $p\nmid M_j$.
Since $|C_{M_j}|=1$, the coefficient $-M_j\bar C_{M_j}$ of
$t^{-M_j-1}dt$ in $d\overline{\Phi_r/\pa_\beta}$
is nonzero.
Hence \eqref{coef} gives
$\delta_{\chi-\chi_*}(r)=\delta$.
Since $\delta_{\chi_*}(r)=pUr<\delta$, we obtain
\[
 \delta_\chi(r)=\delta,\qquad
 \omega_\chi(r)=d\overline{\Phi_r/\pa_\beta}.
\]
Since $-M_j\bar C_{M_j}\ne0$ and \eqref{higher} holds,
we have $\ord_0\omega_\chi(r)=-M_j-1$.
By Lemma~\ref{ram-slopes}(ii), we obtain
\[
 \delta_\chi'(r+)=-1-\ord_0\omega_\chi(r)=M_j.
\]
Lemma~\ref{position} gives $v(x_i)>\rs$ in both
cases, and $\bar H_r=1$ gives $v(y_i)>ir$.
This proves (ii) and (iii).

For (i), there are $d_j+N_j$ equations in $d_j+N_j$ disk
coordinates by Lemma~\ref{indexcount}.
By (ii), all rescaled disk coordinates have absolute value less
than one. Since $\mathcal D_j$ is smooth and connected,
Lemma~\ref{flat} gives finite local freeness with constant rank.
For $j=0$, take all $C_q=0$, giving the zero target.
For $j>0$, take $C_{M_j}=1$ and all other $C_q=0$.
Since $\beta+M_jr=\alpha-\gamma$, this gives
$\Phi_{M_j}=\lambda^p\pa_{-\gamma}$ and hence $f_{M_j}=\pa_{-\gamma}$.
The rank is $\ell_j(\mathbf b)$ by Proposition~\ref{ordinary}(i)
and (ii).
\end{proof}

\begin{theorem}\label{support}
Fix $0\le j<p$ and $\mathbf b\in\mathcal A^{d_j}$.
Fix rational numbers $r_1\le r\le r_2$ and $0\le\gamma\le\rs$
as in the preceding construction. The following conditions
are equivalent.
\begin{enumerate}
\item $\nu_j(\mathbf b)>0$.

\item There exists a character \eqref{chi} with tuple
$\mathbf b$ having good reduction and final jump $M_j$.

\item There exists a character \eqref{chi} with tuple
$\mathbf b$ such that $v(x_i)>r$ for every $i$ and
\[
 \begin{cases}
 \delta_\chi(r)\le M_jr+\gamma & (j=0),\\
 \delta_\chi(r)=M_jr+\gamma,\quad
 \delta_\chi'(r+)=M_j & (j>0).
 \end{cases}
\]
\end{enumerate}
If these conditions hold, every ordinary target
can be prescribed.
\end{theorem}

\begin{proof}
The implication $(1)\Rightarrow(2)$ and the final
assertion follow from Proposition~\ref{ordinary}(i)
and Corollary~\ref{gauss}(ii).
Proposition~\ref{chart}(i)--(iii) gives $(1)\Rightarrow(3)$.

Suppose that (3) holds.
By Lemma~\ref{position}, we have $v(x_i)>\rs$.
Since $v(x_i)>\rs$, the polynomial $E_{\rs}$ is integral
with $\bar E_{\rs}=1$.
By Lemma~\ref{aux}(2), after a finite extension we can choose
$H$ with $\Phi_{pi}=0$ for every $i$.
By Lemma~\ref{aux}(1), we have $v(y_i)\ge i\rs$, and hence
$\bar H_r=1$ since $r<\rs$.
Since $\delta_\chi(r)\le\delta$, it follows from
\eqref{iff} that
\[
 v(\Phi_q)\ge\beta+qr\qquad(q\in I_j).
\]
Hence the coordinates $C_q=\Phi_q/(\pa_\beta\pa_r^q)$
in \eqref{chartmap} are integral.
If $j>0$, then $\delta_\chi(r)>pUr=\delta_{\chi_*}(r)$.
Since $\delta_\chi'(r+)=M_j$,
Lemma~\ref{ram-slopes}(ii) gives
$\ord_0\omega_\chi(r)=-M_j-1$.
By additivity and \eqref{coef}, the coefficient of
$t^{-M_j-1}dt$ is $-M_j\bar C_{M_j}$.
Since this coefficient is nonzero and $p\nmid M_j$, we have
$|C_{M_j}|=1$.
Thus $\mathcal X_j(\mathbf b;r,\gamma)$ is nonempty,
and Proposition~\ref{chart}(i) gives (1).

Suppose that (2) holds.
By Lemma~\ref{radius}, we have
$v(x_i)>c_p/M_j>\rs$.
Since $\chi$ has good reduction, we have
$\delta_\chi(0)=0$ and, by Lemma~\ref{ram-good}(i),
$\delta_\chi'(0+)=M_j$.
Since $v(x_i)>r$ for every $i$, the right slope bound in
\eqref{slope} equals $M_j$ throughout $0<s\le r$.
The initial slope attains this bound, and
Lemma~\ref{ram-propagation}(ii) gives
\[
 \delta_\chi(s)=M_js\qquad(0<s\le r),
 \qquad \delta_\chi'(r+)=M_j.
\]
Thus (3) holds with $\gamma=0$, which implies (1).
The already proved implication $(1)\Rightarrow(3)$ then
gives (3) for the specified value of $\gamma$.
\end{proof}

\begin{corollary}\label{eqsupport}
For every $\mathbf b\in\mathcal A^{d_0}$, we have
\begin{equation}\label{initial}
 \nu_0(\mathbf b)=\operatorname{length}_k
 \mathcal M_{\mathbf b}.
\end{equation}
\end{corollary}

\begin{proof}
Take the zero target in Proposition~\ref{ordinary}(i).
By Lemmas~\ref{position} and~\ref{aux}(1), every
solution satisfies $v(x_i)=\rc$ and
$v(y_i)\ge i\rc$.
Restricting the zero-target equations to the domain of
Lemma~\ref{critical} preserves the completed local rings at all
solutions. Their total length is therefore unchanged.
By Lemma~\ref{critical}(i), we obtain
\[
 \ell_0(\mathbf b)=p^{N_0}\operatorname{length}_k\mathcal M_{\mathbf b},
 \qquad \nu_0(\mathbf b)=p^{-N_0}\ell_0(\mathbf b).
\]
\end{proof}

\subsection{A one-parameter family of coefficient equations}
\label{sec:family}

Let $1\le e<p$, $M=M_e$, $m=M-2$ and $d=d_e$, and fix a tuple
$\mathbf a\in\mathcal A^{d_e}$.
We use the comparison polynomial for this tuple and
the reference product of Proposition~\ref{equal}.
To compare the lengths at levels $e$ and $e-1$, we fix all
target coefficients in \eqref{normal} except the last one.
The resulting equations are
\begin{equation}\label{last}
 \begin{cases}
 \Phi_{pi}=0 & (1\le i\le N_e),\\
 \Phi_m=\lambda^p & (e>1),\\
 \Phi_M=\lambda^p z_0,\\
 \Phi_q=0 & (q\in Q_e\setminus\{m,M\}).
 \end{cases}
\end{equation}
Here $z_0=f_M$ is the parameter, and $x_1,\ldots,x_d$ and
$y_1,\ldots,y_{N_e}$ are the unknowns.
For $e=1$, we have $m=pU\notin Q_e$, and the second equation
is omitted. In either case, there are $d+N_e$ equations in
$d+N_e$ unknowns.
Assume $v(z_0)\ge0$ and put $r=v(z_0)/2$,
with $r=\infty$ if $z_0=0$.
Throughout this subsection, a solution means a geometric solution
of \eqref{last} satisfying $v(x_i)>0$ for every $i$.
By Corollary~\ref{gauss}(i), we have $\delta_\chi(0)=0$
for every such solution.

\begin{lemma}\label{profile}
Fix $z_0$ with $v(z_0)\ge0$ and let $(x_i,y_i)$ be a solution
of \eqref{last}. Let $0<s\le\rs$ be rational and suppose
that $v(x_i)\ge s$ for every $i$. Then the following hold.
\begin{enumerate}
\item[(i)]
\begin{equation}\label{envelope}
 \delta_\chi(s)=\Delta(s)=\max\{ms,Ms-v(z_0)\}.
\end{equation}
The left slope is $m$ for $s\le r$ and $M$ for $s>r$.
\item[(ii)] The coefficient of degree $M$ in $\omega_\chi(s)$
is nonzero if and only if $s\ge r$.
\end{enumerate}
\end{lemma}

\begin{proof}
Substituting the coefficient equations \eqref{last} into
\eqref{depthformula} gives
\[
 \delta_\chi(s)=\max\{ms,Ms-v(z_0)\},
\]
where the term $ms$ comes from the reference depth when $e=1$
and from $\Phi_m=\lambda^p$ when $e>1$.
If $z_0=0$, then $\Delta(s)=ms$ for all $s$ under consideration.
If $z_0\ne0$, then $Ms-v(z_0)-ms=2(s-r)$.
Thus the maximum is $ms$ for $s\le r$ and $Ms-v(z_0)$ for $s\ge r$.
The same formula holds at every smaller positive radius, giving
the asserted left slopes. This proves (i).

For (ii), put $\delta=\Delta(s)$ and $\beta=\alpha-\delta$.
Since $0<pUs\le\delta\le M\rs<\alpha$, formula \eqref{coef}
applies. Write $\omega_{\mathrm{diff}}$ for the differential of
$\chi-\chi_*$ at depth $\delta$, interpreted as zero if the
difference has smaller depth. Then
\[
 \bar H_s^p\omega_{\mathrm{diff}}
 =d\overline{\Phi_s/\pa_\beta}.
\]
Since the left slope is at least $m$ by part~(i),
Lemma~\ref{ram-slopes}(ii) shows that the expansion of
$\omega_\chi(s)$ at infinity has no terms of degree below $m$.
If the reference character contributes at depth $\delta$,
then $\delta=pUs$ and $pU=m$.
In this case its differential is a constant multiple
of $t^{-m-1}dt$.
By additivity, $\omega_{\mathrm{diff}}$ also has no terms of
degree below $m$, and its coefficient of degree $M$ agrees
with that of $\omega_\chi(s)$.
By Lemma~\ref{aux}(1), $H_s$ is integral with constant term $1$.
Since $\bar H_s^p\in1+Z^pk[Z^p]$ and $M-m=2<p$,
multiplication by $\bar H_s^p$ does not change the coefficient
of degree $M$. Thus the coefficient in question equals
\[
 -M\overline{\Phi_M/(\pa_\beta\pa_s^M)}.
\]
If $z_0=0$, this coefficient is zero and $r=\infty$.
If $z_0\ne0$, then $\Phi_M=\lambda^p z_0$ by \eqref{last}, and
\[
 v\left(\frac{\Phi_M}{\pa_\beta\pa_s^M}\right)
 =\Delta(s)-(Ms-v(z_0)).
\]
Since $p\nmid M$, the coefficient is nonzero precisely when
this valuation is zero, that is, when $s\ge r$.
\end{proof}

\begin{lemma}\label{polesplit}
Let $\chi$ be as in \eqref{chi} and put $m=M_e-2$.
Suppose $0<r\le\rs<\rc$ and $2\le l\le e<p$.
Assume that at radius $r$ we have $\delta_\chi(r)=mr$ and
that $\omega_\chi(r)$ is given by \eqref{primitive} (with $s=r$).
Suppose exactly $l$ marked pairs have valuation $r$, all
reducing to the pair $\{\xi,-\xi\}$, and all remaining pairs
have valuation greater than $r$.
Put $J=\{i:v(x_i)=r\}$ and define
\[
 G_{\outr}=\prod_{i\in J}\left(\frac{1-x_iX}{1+x_iX}\right)^{a_i},
 \qquad G_{\inr}=\prod_{i\notin J}\left(\frac{1-x_iX}{1+x_iX}\right)^{a_i}.
\]
Write $\chi=\chi_{\inr}+\chi_{\outr}$ with
$\chi_{\inr}=\kk_n(A)+\kk_1(G_{\inr})$ and
$\chi_{\outr}=\kk_1(G_{\outr})$.
Then both characters have depth $mr$.
Their differentials are the principal parts of
\eqref{primitive} at zero and at $\pm\xi$,
respectively.
\end{lemma}

\begin{proof}
By Lemma~\ref{ram-slopes}(ii), the differentials of
$\chi_{\inr}$ and $\chi_{\outr}$ at positive depth
can have poles only at zero and at $\pm\xi$,
respectively.
By Lemma~\ref{ram-slopes}(iii), both are regular at infinity. 
Since $H^0(\PP^1_k,\Omega^1)=0$ and the two pole sets
are disjoint, nonzero differentials with poles only
in their respective pole sets cannot cancel each other.
Since $\chi=\chi_{\inr}+\chi_{\outr}$ and their
differentials cannot cancel each other, we have
\[
 mr=\delta_\chi(r)
 =\max\{\delta_{\chi_{\inr}}(r),\delta_{\chi_{\outr}}(r)\}.
\]
Since $\omega_\chi(r)$ has poles both at zero and at $\pm\xi$,
neither of the two depths can be less than $mr$.
Thus both depths equal $mr$ and
$\omega_\chi(r)=\omega_{\chi_{\inr}}(r)+\omega_{\chi_{\outr}}(r)$.
Since $H^0(\PP^1_k,\Omega^1)=0$, these two differentials are
uniquely determined by their principal parts at their respective
pole sets.
\end{proof}

We now locate the coordinates of a solution of \eqref{last}.
For $r_1\le r\le r_2$, we also compute the valuation of
$\prod_i x_i$. This is the quantity used in the norm
calculation in Subsection~\ref{sec:norm}.

\begin{proposition}
\label{shell}
Let $(x_i,y_i)$ be a solution of \eqref{last} with
$v(x_i)\ge r_-$ for all $i$ and $v(z_0)>0$ (allowing $z_0=0$). Put
\[
 r=v(z_0)/2,\qquad s=\min_i v(x_i),\qquad l=\#\{i:v(x_i)=r\}.
\]
Then the following hold.
\begin{enumerate}
\item[(i)] If $s\le\rs$, then $s=r$, $2\le l\le e$, and
all $l$ pairs of valuation $r$ reduce to the same residue pair.
The differential $\omega_\chi(r)$ is given by \eqref{primitive}.
\item[(ii)] Suppose that $r_1\le r\le r_2$. Then either $s=r$
(as in (i)) or $s>\rs$ (in which case $l=0$).
In both cases, all $x_i$ with $v(x_i)\ne r$ have finite
valuation greater than $\rs$, and
\begin{equation}\label{sumv}
 2\sum_i v(x_i)=1+2w_l r,
 \qquad
 w_l=\begin{cases}
 1 & (0\le l<e),\\
 e & (l=e).
 \end{cases}
\end{equation}
\end{enumerate}
\end{proposition}

\begin{proof}
To prove (i), suppose that $s\le\rs$ and put
$h_s=\#\{i:v(x_i)=s\}$. We first show that $h_s\le e$.
By Lemma~\ref{profile}(i), we have
$\delta_\chi(s)=\Delta(s)\le Ms<\alpha$.
Since at most $d_e-h_s$ coordinates have valuation
greater than $s$, \eqref{slope} gives
\[
 \delta_\chi'(a+)\le M-2h_s
 \qquad(s\le a<\rc).
\]
Since $\delta_\chi(\rc)=\alpha$, we obtain
\[
 \alpha\le Ms+(M-2h_s)(\rc-s).
\]
If $h_s\ge e+1$, then $M-2h_s\le pU-2$.
Since $pU\rc=\alpha$, we obtain
\[
 \alpha
 \le Ms+(pU-2)(\rc-s)
 =\alpha+2(e+1)s-2\rc
 <\alpha,
\]
where the last inequality follows from
$(e+1)s\le(e+1)\rs<\rc$.
Hence $h_s\le e$.

We next show that $h_s\ne1$.
Suppose that $h_s=1$ and let $i$ be the unique index
such that $v(x_i)=s$.
Put $\xi=\overline{x_i/\pa_s}\in k^\times$.
Since $v(x_{i'})>s$ for $i'\ne i$ and
$v(\xi_j^*)=\rc>s$ for every $j$, reduction at radius $s$ gives
\[
 \overline{G/G_*}
 =\left(\frac{t-\xi}{t+\xi}\right)^{a_i}.
\]
Its order at $t=\xi$ is $a_i$.
Since $p\nmid a_i$, it is not a $p$th power in $k(t)$.
By Lemma~\ref{ram-degreep}(1), we obtain
$\delta_{\chi-\chi_*}(s)=\alpha$.
Since $\delta_{\chi_*}(s)=pUs<\alpha$,
additivity gives $\delta_\chi(s)=\alpha$,
a contradiction.
Hence $2\le h_s\le e$.

We now show that $s=r$.
Since $e\ge2$, we have $m>pU$ and hence
\[
 pUs<ms\le\delta_\chi(s)<\alpha.
\]
By Lemma~\ref{ram-cartier}(iii), the differential
$\omega_\chi(s)$ is exact.
If $s>r$, then Lemma~\ref{profile}(i) gives
$\delta_\chi'(s-)=M$, contradicting
Lemma~\ref{exact}(i).
Hence $s\le r$.
By Lemma~\ref{profile}(i), we have
\[
 \delta_\chi(s)=ms,\qquad \delta_\chi'(s-)=m.
\]
Since $m=M_{e-1}$, Lemma~\ref{exact}(ii) shows
that all $h_s$ pairs of valuation $s$ reduce to
the same pair and that $\omega_\chi(s)$ is given
by \eqref{primitive} with $l$ replaced by $h_s$.
The coefficient of $t^{-M}$ in the expansion
at infinity of the primitive is $C(h_s-1)b\ne0$.
Since $p\nmid M$, the coefficient of $t^{-M-1}dt$
in $\omega_\chi(s)$ is
\[
 -MC(h_s-1)b\ne0.
\]
Thus Lemma~\ref{profile}(ii) gives $s\ge r$.
Consequently, $s=r$ and $h_s=l$.
This proves (i).

We next prove (ii).
Suppose that $r_1\le r\le r_2$.
By (i), either $s=r$ or $s>\rs$.
In the latter case, we have $l=0$.
Put $J=\{i:v(x_i)=r\}$ and define
\[
 \chi_{\inr}=\kk_n(A)+\kk_1\left(
 \prod_{i\notin J}
 \left(\frac{1-x_iX}{1+x_iX}\right)^{a_i}\right).
\]
Then $v(x_i)>r$ for every $i\notin J$.
In particular, $\chi_{\inr}=\chi$ if $l=0$.
Put
\[
 j=e-l,\qquad \gamma=2(l-1)r.
\]
Since $d_e-l=d_j$, the character $\chi_{\inr}$
is of the form \eqref{chi} with $e$ replaced by $j$.
Since $r\le r_2<\rs/(4p)$ and $0\le l\le e<p$,
we have $|\gamma|<\rs$.

We determine the depth of $\chi_{\inr}$ at $r$ and,
when $j>0$, its right slope.
If $l=0$, then Lemma~\ref{profile}(i)--(ii) gives
$\delta_\chi(r)=mr$ and shows that the coefficient
of degree $M$ in $\omega_\chi(r)$ is nonzero.
Since all branch points have valuation greater than $r$,
the only possible pole of $\omega_\chi(r)$ is at zero,
and its order is at most $M+1$ by
Lemma~\ref{ram-slopes}(ii)--(iii).
Hence $\ord_0\omega_\chi(r)=-M-1$ and
$\delta_\chi'(r+)=M=M_j$.

If $l>0$, then (i) and Lemma~\ref{polesplit} give
$\delta_{\chi_{\inr}}(r)=mr$.
Since $\omega_{\chi_{\inr}}(r)$ and $\omega_\chi(r)$
have the same principal part at zero,
Lemma~\ref{exact}(ii) gives
$\delta_{\chi_{\inr}}'(r+)=M-2l=M_j$ when $j>0$.
Thus, in both cases, we have
\[
 \delta_{\chi_{\inr}}(r)=mr=M_jr+\gamma,
 \qquad
 \delta_{\chi_{\inr}}'(r+)=M_j\quad(j>0).
\]

Finally, we apply Lemma~\ref{position} to $\chi_{\inr}$.
If $j=0$, then $l=e$ and $\gamma=2(e-1)r\ge0$.
Thus the hypotheses of Lemma~\ref{position}
are satisfied in both cases.
It follows that every $x_i$ with $i\notin J$
has finite valuation greater than $\rs$ and that
\[
 2\sum_{i\notin J}v(x_i)=
 \begin{cases}
 1-2(l-1)r & (l<e),\\
 1 & (l=e).
 \end{cases}
\]
Since $v(x_i)=r$ for every $i\in J$ and $\#J=l$,
adding $2lr$ to both sides gives \eqref{sumv}.
This proves (ii).
\end{proof}

\section{Norm and boundary multiplicities}
\subsection{The norm for a fixed exponent tuple}
\label{sec:norm}
Keep the notation of Subsection~\ref{sec:family}.
Fix $1\le e<p$ and $\mathbf a\in\mathcal A^{d_e}$.
For $1\le i\le d_e$, let $\mathbf a^{\widehat i}$ be the tuple
obtained by deleting the $i$th entry of $\mathbf a$.
Our aim is to express $\ell_e(\mathbf a)$ in terms of the lengths
$\ell_{e-1}(\mathbf a^{\widehat i})$ and the multiplicities of
the boundary solutions defined below.

We consider \eqref{last} over the closed disk $v(z_0)\ge2r_1$
in the polydisk \eqref{disk} with $s_0=r_-$, that is,
\[
 v(x_i)\ge r_-,\qquad v(y_i)\ge ir_y.
\]
We use $z_0$ both for the coordinate on the base disk and for
its value at a geometric point.
We now define boundary solutions.
Fix $z_0$ in a finite extension of $K_0$ with
$v(z_0)=2r$ and $r_1\le r\le r_2$.
We call a solution $Q$ in the fiber at $z_0$ a
\emph{boundary solution} if
\[\min_i v(x_i(Q))=r.\]
For every solution $Q$ in this fiber, put
\[
 J(Q)=\{i:v(x_i(Q))=r\},\qquad l(Q)=\#J(Q).
\]
By Proposition~\ref{shell}(i), we have $2\le l(Q)\le e$ at
a boundary solution. By part~(ii) of the same proposition,
$l(Q)=0$ at every other solution.
In both cases, $v(x_i(Q))>\rs$ for all $i\notin J(Q)$.
As in \eqref{lengthdef}, we count each geometric solution $Q$
with multiplicity $n_Q$, the length of its local ring in the
geometric fiber. The finiteness of the fibers follows from
Lemma~\ref{norm-family} below.
For $2\le l\le e$, put
\[
 L_l^{\rm bd}(\mathbf a,z_0)=\sum_{Q:\,l(Q)=l}n_Q.
\]
Thus $L_l^{\rm bd}(\mathbf a,z_0)$ counts the boundary solutions with
exactly $l$ marked pairs of valuation $r$, with multiplicity.
For $e=1$ there are no boundary solutions, and the sum over
$2\le l\le e$ is empty.

\begin{lemma}\label{norm-family}
In the polydisk \eqref{disk} with $s_0=r_-$, the equations
\eqref{last} define a finite locally free algebra $\mathcal B_e$
over the closed disk $v(z_0)\ge2r_1$.
Let $\mathfrak d$ be its rank. Then
\[
 \mathfrak d=\ell_e(\mathbf a)+\sum_{l=2}^e L_l^{\rm bd}(\mathbf a,z_0)
\]
for every $z_0$ with $2r_1\le v(z_0)\le2r_2$.
\end{lemma}

\begin{proof}
We first prove finite local freeness over the whole disk.
Suppose that $\min_i v(x_i)=r_-$ at a solution.
Since $r_-<\rs$, Proposition~\ref{shell}(i) would give
$v(z_0)=2r_-<2r_1$, contrary to the definition of the base disk.
This also covers the case $z_0=0$, since $v(0)=+\infty$.
Thus $v(x_i)>r_-$ for all $i$.
Since $\Phi_{pi}=0$ for $1\le i\le N_e$,
Lemma~\ref{aux}(1) at $r_-$ gives $v(y_i)\ge ir_->ir_y$.
All rescaled coordinates therefore have absolute value less
than one. Since there are as many equations as unknowns by
Lemma~\ref{indexcount}, Lemma~\ref{flat} gives finite local
freeness. The base disk is connected, hence the rank $\mathfrak d$ is constant.

We next compute the total length of the solutions with $l(Q)=0$
on $2r_1\le v(z_0)\le2r_2$.
Since $r\le r_2<r_+<\rs$, Proposition~\ref{shell}(ii) gives
\[
 l(Q)=0\quad\Longleftrightarrow\quad
 v(x_i(Q))\ge r_+\ \text{for all }i.
\]
Thus we can count these solutions in the fixed smaller
polydisk \eqref{disk} with $s_0=r_+$.
Since every such solution satisfies
$v(x_i(Q))>\rs>r_+$ and $v(y_i(Q))>ir_y$,
it lies in the interior of the smaller polydisk.
Since the coefficient equations are unchanged in an
analytic neighborhood of each such solution,
restriction to the smaller polydisk preserves its
completed local ring and hence its multiplicity.

To compare with an ordinary target, we keep this smaller
polydisk and enlarge the base annulus to $0\le v(z_0)\le2r_2$.
If $v(z_0)=0$, the target is ordinary and
Proposition~\ref{ordinary}(iii) gives $v(x_i)>\rs$ for all $i$.
If $v(z_0)>0$, the equality $\min_i v(x_i)=r_+$ would imply
$r_+=v(z_0)/2\le r_2$ by Proposition~\ref{shell}(i).
Hence $v(x_i)>r_+$ throughout this family.
Lemma~\ref{aux}(1) at $r_+$ gives $v(y_i)\ge ir_+>ir_y$.
By Lemma~\ref{flat}, this family has constant rank over the
connected annulus. At a unit $z_0$ the rank is
$\ell_e(\mathbf a)$ by Proposition~\ref{ordinary}(i).
Returning to $2r_1\le v(z_0)\le2r_2$, we obtain
\[
 \mathfrak d=\sum_Q n_Q
  =\sum_{Q:\,l(Q)=0}n_Q+\sum_{l=2}^e L_l^{\rm bd}(\mathbf a,z_0)
  =\ell_e(\mathbf a)+\sum_{l=2}^e L_l^{\rm bd}(\mathbf a,z_0).
 \qedhere
\]
\end{proof}

The rank counts all solutions with their local lengths.
To distinguish their contributions to the norm, we use the
weights $w_l$ in \eqref{sumv}.

\begin{lemma}\label{norm-valuation}
Let
$A_{\rm disk}=K_0\langle z_0/\pa_{2r_1}\rangle$
be the affinoid algebra of the closed disk $v(z_0)\ge2r_1$,
and let $\mathcal B_e$ be the finite locally free $A_{\rm disk}$-algebra
of Lemma~\ref{norm-family}.
Write $\widetilde x_i=x_i/\pa_{r_-}$ for the rescaled
coordinates on the unit polydisk. Put
\[
 g=\prod_{i=1}^{d_e}x_i
   =\pa_{r_-}^{d_e}\prod_{i=1}^{d_e}\widetilde x_i,
 \qquad
 \mathcal N=\operatorname{Norm}_{\mathcal B_e/A_{\rm disk}}(g).
\]
Then $\mathcal N$ is nonzero, and every zero of $\mathcal N$
in the disk $v(z_0)\ge2r_1$ satisfies $v(z_0)>2r_2$.
Let $n_{\mathcal N}$ be the number of geometric zeros of
$\mathcal N$ in this disk, counted with multiplicity.
For every $z_0$ with $2r_1\le v(z_0)\le2r_2$, we have
\[
 \ell_e(\mathbf a)+\sum_{l=2}^e w_l L_l^{\rm bd}(\mathbf a,z_0)
 =2n_{\mathcal N}.
\]
\end{lemma}

\begin{proof}
We first compute the norm in each geometric fiber.
Let $\mathfrak d$ be the rank of $\mathcal B_e$ over $A_{\rm disk}$.
If $\mathfrak d=0$, the norm is $1$ by convention and the result
follows from Lemma~\ref{norm-family}.
Suppose that $\mathfrak d>0$.
By the definition of the norm, we have
\[
 \mathcal N=\det_{A_{\rm disk}}(m_g),
 \qquad
 m_g\colon\mathcal B_e\longrightarrow\mathcal B_e,\quad
 b\longmapsto gb.
\]
For a geometric point of the base disk with coordinate
value $z_0$, let $\operatorname{ev}_{z_0}\colon
A_{\rm disk}\to\overline K_0$ be the evaluation map.
The coordinate algebra of the geometric fiber is
\[
 \mathcal B_e\otimes_{A_{\rm disk},\operatorname{ev}_{z_0}}
 \overline K_0\simeq\prod_Q B_Q,
\]
where $B_Q$ is the local Artin algebra at a solution $Q$.
Since the determinant commutes with base change,
$\mathcal N(z_0)$ is the determinant of multiplication
by $g$ on this fiber algebra.
On each $B_Q$, multiplication by $g$ is the sum of
$g(Q)\operatorname{id}$ and a nilpotent endomorphism.
Since $B_Q$ has length $n_Q$, we obtain
\[
 \mathcal N(z_0)=\prod_Q g(Q)^{n_Q}.
\]

Now suppose that $2r_1\le v(z_0)=2r\le2r_2$.
By Proposition~\ref{shell}(ii), every $x_i(Q)$ is nonzero.
Hence $\mathcal N$ has no zeros on this annulus, and every
zero in the base disk satisfies $v(z_0)>2r_2$.
By \eqref{sumv}, each solution contributes
\[
 v(g(Q))=\sum_i v(x_i(Q))=\frac12+w_{l(Q)}r.
\]
Since $w_0=1$ and the solutions with $l(Q)=0$ have total
length $\ell_e(\mathbf a)$ by the proof of
Lemma~\ref{norm-family}, we obtain
\begin{equation}\label{normaff}
 v(\mathcal N(z_0))
 =\sum_Q n_Q v(g(Q))
 =\frac{\mathfrak d}{2}+r\left(\ell_e(\mathbf a)
       +\sum_{l=2}^e w_l L_l^{\rm bd}(\mathbf a,z_0)\right).
\end{equation}

We next compute the same valuation from the zeros of $\mathcal N$.
By Weierstrass preparation, after a finite extension we can write
$\mathcal N(z_0)=u(z_0)\prod_z(z_0-z)$, 
where $u$ is a unit on
the base disk and the zeros $z$ are repeated according to
multiplicity. 
Since $u$ is a unit in the Tate algebra of the base disk,
its constant coefficient strictly dominates all its other coefficients in the normalized disk coordinate.
Hence $v(u(z_0))$ is constant on the disk.
Since $v(z)>2r_2\ge v(z_0)$ on the annulus, each factor
$z_0-z$ has valuation $2r$. Thus
\[
 v(\mathcal N(z_0))=c+2r n_{\mathcal N}
 \qquad(r_1\le r\le r_2)
\]
for a constant $c$.
Comparing this expression with \eqref{normaff} gives
\[
 \ell_e(\mathbf a)+\sum_{l=2}^e w_l L_l^{\rm bd}(\mathbf a,z_0)
 =2n_{\mathcal N}+\frac{c-\mathfrak d/2}{r}.
\]
By Lemma~\ref{norm-family}, each $L_l^{\rm bd}(\mathbf a,z_0)$ is an
integer between $0$ and $\mathfrak d$. Hence the left side takes only
finitely many values.
Since every rational $r\in[r_1,r_2]$ occurs as $v(z_0)/2$
over a finite extension of $K_0$, the right side would take
infinitely many values if $c\ne \mathfrak d/2$.
Thus $c=\mathfrak d/2$, as required.
\end{proof}

We now count the zeros of the norm by imposing $x_i=0$
for each $i$. This removes one factor from $F$ in
\eqref{polynomial} and leads to the tuple $\mathbf a^{\widehat i}$
at level $e-1$.

\begin{lemma}\label{norm-intersection}
Let $\mathcal B_e$ and $\mathcal N$ be as in
Lemma~\ref{norm-valuation}.
After a finite extension of the constant field over which the
zeros of $\mathcal N$ and all geometric points of the family
above them are rational, let $D_z$ be the completed local ring
of the base at a zero $z$ of $\mathcal N$, and let $B_z$ be the
finite free $D_z$-algebra obtained from $\mathcal B_e$ by base
change to $D_z$.
Then for every $1\le i\le d_e$, we have
\[
 \sum_z\operatorname{length}_{D_z}(B_z/x_iB_z)
 =p\ell_{e-1}(\mathbf a^{\widehat i}),
\]
where the sum runs over all zeros of $\mathcal N$.
\end{lemma}

\begin{proof}
Since $g=\prod_{i=1}^{d_e}x_i$, we study the zeros
of the norm by imposing $x_i=0$ for each $i$.
Fix $i$ and add the equation $x_i=0$ to \eqref{last}
on the domain of Lemma~\ref{norm-family}.
The factor of $F$ in \eqref{polynomial} indexed by $i$
becomes $1$.
Hence $E$ is the comparison polynomial for the deleted
tuple $\mathbf a^{\widehat i}$.
Put $y=y_{N_e}$.
Since $\deg E\le pN_0<pN_e$, the equation of degree
$pN_e$ is $y^p=0$.
We first compute the length after replacing $y^p=0$
by $y=0$.
Since $N_e-1=N_{e-1}$, the auxiliary polynomial becomes
\[
 H(X)=1+\sum_{k=1}^{N_{e-1}}y_kX^k.
\]
By Lemma~\ref{indexcount}, we have
\[
 I_e=I_{e-1}\sqcup\{M,pN_e\}.
\]
The equations indexed by $I_{e-1}$ are precisely
the coefficient equations \eqref{normal} at level $e-1$
with the following target coefficients:
\[
 \begin{cases}
 f_q=0\quad(q\in Q_0) & (e=1),\\
 f_m=1,\quad f_q=0\quad(q\in Q_{e-1}\setminus\{m\})
 & (e>1).
 \end{cases}
\]
Since $m=M_{e-1}$, these are ordinary targets
at level $e-1$.
The only remaining equation is
\[
 \Phi_M=\lambda^p z_0,
\]
which determines $z_0$ uniquely.

We show that every solution of the ordinary target
specified above at level $e-1$ gives a value of $z_0$
in the base disk.
By Proposition~\ref{ordinary}(iii), the remaining coordinates
satisfy $v(x_{i'})>\rs$ for $i'\ne i$ and
$v(y_k)\ge k\rs$ for $1\le k\le N_{e-1}$.
Thus we can apply Proposition~\ref{chart} with $j=e-1$,
$r=r_2$ and $\gamma=0$.
In \eqref{chartmap}, we have
\[
 C_q=
 \begin{cases}
 1 & (e>1,\ q=M_{e-1}),\\
 0 & \text{otherwise}.
 \end{cases}
\]
Since $M_{e-1}=M-2$ and $p\nmid M$, \eqref{higher} gives
\[
 v(\Phi_M)>\alpha-(M-2)r_2+Mr_2=\alpha+2r_2.
\]
Since $\Phi_M=\lambda^p z_0$, we obtain
\[
 v(z_0)=v(\Phi_M)-\alpha>2r_2.
\]
Thus every solution of this target extends uniquely
to a solution of \eqref{last} with $x_i=y=0$.
Conversely, every solution of \eqref{last} with $x_i=y=0$
gives a solution of this target.
Since the equation 
$\Phi_M=\lambda^p z_0$
is linear in
$z_0$ with nonzero coefficient, eliminating $z_0$
preserves the local rings.
Hence the total length with $x_i=y=0$ is
$\ell_{e-1}(\mathbf a^{\widehat i})$.

We next show that replacing $y=0$ by $y^p=0$
multiplies this length by $p$.
At each of the resulting points, let $S$ be the
regular local ring of the ambient polydisk after
imposing $x_i=0$, with $z_0$ retained as a coordinate.
Let $G_1,\ldots,G_t$ be the remaining coefficient
equations other than $y^p=0$, including the linear
equation for $z_0$.
Since $t+1=\dim S$ and $S/(G_1,\ldots,G_t,y)$ has finite length by the
preceding paragraph, $G_1,\ldots,G_t,y$ form a system
of parameters in $S$.
Since $S$ is regular, they form a regular sequence.
Hence
\[
 D'=S/(G_1,\ldots,G_t)
\]
is a Cohen--Macaulay local ring of dimension one,
and $y$ is a nonzerodivisor in $D'$.
For $0\le a<p$, multiplication by $y^a$ gives
\[
 D'/yD'\simeq y^aD'/y^{a+1}D'.
\]
By additivity of length, we obtain
\[
 \operatorname{length}_{D'}(D'/y^pD')
 =\sum_{a=0}^{p-1}
 \operatorname{length}_{D'}(y^aD'/y^{a+1}D')
 =p\operatorname{length}_{D'}(D'/yD').
\]
Thus replacing $y=0$ by $y^p=0$ multiplies
the local length by $p$.

Finally, we compute the total length over the zeros
of $\mathcal N$.
Since $g=\prod_i x_i$, every point at which $x_i=0$
lies over a zero of $\mathcal N$.
Since the residue fields of these points agree with
those of the corresponding base points, the length
of $B_z/x_iB_z$ over $D_z$ equals the sum of the local
lengths at the points over $z$ satisfying $x_i=0$.
Hence
\[
 \sum_z\operatorname{length}_{D_z}(B_z/x_iB_z)
 =p\ell_{e-1}(\mathbf a^{\widehat i}).
\]
\end{proof}

\begin{proposition}\label{norm}
Let $1\le e<p$ and $\mathbf a\in\mathcal A^{d_e}$. For every
$z_0$ with $2r_1\le v(z_0)\le2r_2$, we have
\begin{equation}\label{normid}
 \ell_e(\mathbf a)
 +\sum_{l=2}^{e}w_l L_l^{\rm bd}(\mathbf a,z_0)
 =2p\sum_{i=1}^{d_e}\ell_{e-1}(\mathbf a^{\widehat i}),
 \qquad
 w_l=\begin{cases}
 1 & (l<e),\\
 e & (l=e).
 \end{cases}
\end{equation}
\end{proposition}

\begin{proof}
Let $\mathcal B_e$, $\mathcal N$ and $n_{\mathcal N}$ be as in
Lemmas~\ref{norm-family} and~\ref{norm-valuation}.
By Lemma~\ref{norm-valuation}, we have
\[
 \ell_e(\mathbf a)+\sum_{l=2}^e w_l L_l^{\rm bd}(\mathbf a,z_0)
 =2n_{\mathcal N}.
\]
After a finite extension of the constant field, let $D_z$ and
$B_z$ be as in Lemma~\ref{norm-intersection}.
For $b\in B_z$, write $m_b$ for multiplication by $b$ on $B_z$.
Since $\mathcal N$ is nonzero and $m_g=\prod_i m_{x_i}$,
the determinant of multiplication by each $x_i$ on $B_z$
is nonzero, and
\[
 \ord_{D_z}\mathcal N
 =\sum_{i=1}^{d_e}\ord_{D_z}\det(m_{x_i}).
\]
Since $D_z$ is a discrete valuation ring and $B_z$ is finite
free over $D_z$, Smith normal form gives
\[
 \ord_{D_z}\det(m_{x_i})
 =\operatorname{length}_{D_z}(B_z/x_iB_z).
\]
By Lemma~\ref{norm-intersection}, we obtain
\[
\begin{aligned}
 n_{\mathcal N}
 &=\sum_{i=1}^{d_e}\sum_z
 \operatorname{length}_{D_z}(B_z/x_iB_z)\\
 &=p\sum_{i=1}^{d_e}\ell_{e-1}(\mathbf a^{\widehat i}).
\end{aligned}
\]
Since the orders of the determinants add, this calculation
also counts the contributions of several coordinates vanishing
at the same point. Substitution into the first identity
gives \eqref{normid}.
\end{proof}

\begin{corollary}\label{max}
For a tuple $\mathbf a\in\mathcal A^{d_e}$ at any level
$0\le e<p$, put $c(\mathbf a)=\#\{i:a_i=1\}$ and set
\[
 h=\max\{c(\mathbf b)\mid
 \mathbf b\in\mathcal A^{d_0},\ \ell_0(\mathbf b)>0\}.
\]
For $0\le e<p$ and $\mathbf a\in\mathcal A^{d_e}$,
we have
\begin{equation}\label{Hbound}
 \ell_e(\mathbf a)>0
 \quad\Longrightarrow\quad c(\mathbf a)\le h+e.
\end{equation}
\end{corollary}

\begin{proof}
The maximum exists by Lemma~\ref{moments}(ii) and
Corollary~\ref{eqsupport}.
The case $e=0$ follows from the definition of $h$.
Suppose that $e>0$ and $\ell_e(\mathbf a)>0$.
Since every boundary term in \eqref{normid} is nonnegative,
we have $\ell_{e-1}(\mathbf a^{\widehat i})>0$ for some $i$.
Since $c(\mathbf a)\le c(\mathbf a^{\widehat i})+1$,
the assertion follows by induction on $e$.
\end{proof}

\subsection{Restrictions on boundary collisions}\label{sec:delete}
Fix $1\le e<p$, a tuple $\mathbf a\in\mathcal A^{d_e}$ and
a parameter $z_0$ with $v(z_0)=2r$ and $r_1\le r\le r_2$.
Let $c(\mathbf a)$ and $h$ be as in Corollary~\ref{max}.
We show that if $c(\mathbf a)=h+e$, then every boundary
solution has exactly two pairs of valuation $r$.
In particular, only the term with $l=2$ can contribute
to the boundary sum in \eqref{normid} when $e\ge2$.
For $e=1$, there are no boundary solutions by
Proposition~\ref{shell}(i).

Fix a boundary solution $Q$.
For simplicity, write $x_i$ for $x_i(Q)$ and put
\[
 J=J(Q)=\{i:v(x_i)=r\},\qquad l=l(Q)=\#J.
\]
We call the pairs indexed by $J$ the \emph{outer pairs}
and the remaining pairs the \emph{inner pairs}.
By Proposition~\ref{shell}(i)--(ii), we have $2\le l\le e$,
all outer pairs reduce to the same pair $\{\xi,-\xi\}$
with $\xi\in k^\times$, and $v(x_i)>\rs$ for $i\notin J$.
Let $\mathbf b$ be the tuple obtained by deleting the entries
of $\mathbf a$ indexed by $J$.
Since $d_e-l=d_{e-l}$, we have
$\mathbf b\in\mathcal A^{d_{e-l}}$.

\begin{proposition}\label{delete}
At every boundary solution, the tuple $\mathbf b$ of inner
exponents satisfies $\ell_{e-l}(\mathbf b)>0$.
\end{proposition}

\begin{proof}
Put $j=e-l$ and $\gamma=2(l-1)r$. Then $M_j=M-2l$.
Since $2\le l\le e<p$ and $r<\rs/(4p)$, we have
$0<\gamma<\rs$.
Since $\min_i v(x_i)=r$, Lemma~\ref{profile}(i) gives
$\delta_\chi(r)=mr$.
By Proposition~\ref{shell}(i) and Lemma~\ref{polesplit},
the character $\chi_{\inr}$ associated with $\mathbf b$
satisfies
\[
 \delta_{\chi_{\inr}}(r)=mr=M_jr+\gamma.
\]
If $j>0$, then $l<e$ and Lemma~\ref{exact}(ii) gives
$\delta_\chi'(r+)=M-2l=M_j$.
Since $\omega_{\chi_{\inr}}(r)$ and $\omega_\chi(r)$ have
the same principal part at zero, Lemma~\ref{ram-slopes}(ii)
gives $\delta_{\chi_{\inr}}'(r+)=M_j$ in this case.
For $j=0$, Theorem~\ref{support}(3) requires no slope condition.
Since $v(x_i)>\rs>r$ for $i\notin J$, condition~{\rm(3)}
of Theorem~\ref{support} holds in both cases.
Hence $\nu_j(\mathbf b)>0$ and thus $\ell_j(\mathbf b)>0$.
\end{proof}

\begin{corollary}\label{onlyone}
Suppose that $c(\mathbf a)=h+e$, where $h$ is the maximum in
Corollary~\ref{max}. At every boundary solution for $\mathbf a$,
we have $a_i=1$ for all $i\in J$.
\end{corollary}

\begin{proof}
By Proposition~\ref{delete} and Corollary~\ref{max},
we have $c(\mathbf b)\le h+e-l$.
Since $c(\mathbf a)=h+e$, we obtain
\[
 l\le c(\mathbf a)-c(\mathbf b)
   =\#\{i\in J:a_i=1\}\le\#J=l.
\]
Thus all $l$ deleted entries equal $1$.
\end{proof}

\begin{lemma}\label{paironly}
Let $c(\mathbf a)$ be the number of entries of $\mathbf a$
equal to $1$, and let $h$ be the maximum in
Corollary~\ref{max}.
Suppose that $c(\mathbf a)=h+e$.
Then every boundary solution for $\mathbf a$ has exactly two
marked pairs of valuation $r$.
Writing the two corresponding coordinates as $x,x'$ and
putting $\beta=\alpha-mr$, we have
\begin{equation}\label{xyval}
 v(x)=v(x')=r,\qquad v(x+x')=r+\beta.
\end{equation}
\end{lemma}
\begin{proof}
We first express $G_{\outr}$ in terms of two monic
polynomials of the same degree.
Put $S=T/\pa_r$ and write $z_i=x_i/\pa_r$ for $i\in J$.
Since $\bar z_i\in\{\xi,-\xi\}$ for every $i\in J$, put
\[
 j_+=\#\{i\in J:\bar z_i=\xi\},\qquad
 j_-=\#\{i\in J:\bar z_i=-\xi\}.
\]
Since $a_i=1$ for all $i\in J$ by Corollary~\ref{onlyone},
we have
\[
 \bar G_{\outr}
 =\left(\frac{t-\xi}{t+\xi}\right)^{j_+-j_-}.
\]
Since $\delta_{\chi_{\outr}}(r)=mr<\alpha$ by
Lemma~\ref{polesplit}, Lemma~\ref{ram-degreep}(1) gives
$\bar G_{\outr}\in k(t)^p$.
Taking orders at $t=\xi$ gives $p\mid(j_+-j_-)$.
Since $|j_+-j_-|\le l<p$, we have $j_+=j_-=a$ and $l=2a$.
Define two monic polynomials of degree $a$ by
\[
 P_+(S)=\prod_{\substack{i\in J\\ \bar z_i=\xi}}(S-z_i),
 \qquad
 P_-(S)=\prod_{\substack{i\in J\\ \bar z_i=-\xi}}(S+z_i).
\]
By construction, we have
\[\overline{P_+}(t)=\overline{P_-}(t)=(t-\xi)^a.\]
Putting $F_{\xi}(S)=P_+(S)/P_-(S)$ gives
\[
 G_{\outr}=\frac{F_{\xi}(S)}{F_{\xi}(-S)}.
\]

We next bound the pole order of $\omega_{\chi_{\outr}}(r)$
at $\xi$ in terms of $a$.
Since $\delta_{\chi_{\outr}}(r)>0$, we have $P_+\ne P_-$.
Let $\mu>0$ be the minimum coefficient valuation of
$P_+-P_-$ and put
\[
 D_\mu=\frac{P_+-P_-}{\pa_\mu}.
\]
Since both polynomials are monic of degree $a$, we have
$\deg D_\mu<a$ and $\bar D_\mu\ne0$.
Since $F_{\xi}(S)=P_+(S)/P_-(S)$, we obtain
\[
 \overline{\frac{F_{\xi}(S)-1}{\pa_\mu}}
 =\frac{\bar D_\mu(t)}{(t-\xi)^a}.
\]
Its pole order at $\xi$ is
\[
 b_\xi=a-\ord_\xi\bar D_\mu,\qquad 1\le b_\xi\le a.
\]
Since $G_{\outr}=F_{\xi}(S)/F_{\xi}(-S)$, we obtain
\[
 \overline{\frac{G_{\outr}-1}{\pa_\mu}}
 =\frac{\bar D_\mu(t)}{(t-\xi)^a}
 -\frac{\bar D_\mu(-t)}{(-t-\xi)^a}.
\]
Since $\xi\ne0$ and $p$ is odd, the second term is regular
at $\xi$. Hence the pole order is still $b_\xi$.
Since $\delta_{\chi_{\outr}}(r)>0$,
Lemma~\ref{ram-degreep}(3) gives $\mu<\alpha$.
Since $1\le b_\xi\le a<p$, the differential
\[
 d\overline{\frac{G_{\outr}-1}{\pa_\mu}}
\]
has a pole of order $b_\xi+1$ at $\xi$.
In particular, this differential is nonzero.
By Lemma~\ref{ram-degreep}(2), we obtain
\[
 \delta_{\chi_{\outr}}(r)=\alpha-\mu,\qquad
 \ord_\xi\omega_{\chi_{\outr}}(r)=-(b_\xi+1).
\]
Since $\delta_{\chi_{\outr}}(r)=mr$ by
Lemma~\ref{polesplit}, we have
$\mu=\alpha-mr=\beta$.

Finally, we show that $l=2$ and prove \eqref{xyval}.
Since $t^2-\xi^2$ has a simple zero at $\xi$,
the primitive in \eqref{primitive} has a pole of
order $l-1$ at $\xi$.
Since $1\le l-1<p$, differentiation raises this
pole order to $l$.
Since $\omega_{\chi_{\outr}}(r)$ and $\omega_\chi(r)$
have the same principal part at $\xi$ by
Lemma~\ref{polesplit}, we obtain
\[
 2a=l=b_\xi+1\le a+1.
\]
Since $a\ge1$, we have $a=1$ and $l=2$.
Label the two coordinates $x,x'$ such that
$x/\pa_r$ reduces to $\xi$ and $x'/\pa_r$ reduces
to $-\xi$.
Then
\[
 P_+(S)=S-x/\pa_r,\qquad
 P_-(S)=S+x'/\pa_r.
\]
Hence
\[
 P_+-P_-=-\frac{x+x'}{\pa_r}.
\]
By the definition of $\mu$, we obtain
\[
 v(x+x')-r=\mu=\beta,
\]
which proves \eqref{xyval}.
\end{proof}

\subsection{Multiplicity of the two outer pairs}\label{sec:pair}
Fix $2\le e<p$, a tuple $\mathbf a\in\mathcal A^{d_e}$
with $c(\mathbf a)=h+e$, and a parameter $z_0$ with
$v(z_0)=2r$ and $r_1\le r\le r_2$.
By Corollary~\ref{onlyone} and Lemma~\ref{paironly},
each boundary solution determines a unique two-element set
$J=\{i_1,i_2\}$ of outer indices, with $a_{i_1}=a_{i_2}=1$.
We compute the contribution of each such set to
$L_2^{\rm bd}(\mathbf a,z_0)$.
Fix $i_1<i_2$ with $a_{i_1}=a_{i_2}=1$ and consider only boundary solutions with $J=\{i_1,i_2\}$.
Write $x=x_{i_1}$ and $x'=x_{i_2}$, and let $\mathbf b$ be the tuple obtained by deleting these two entries.
Since $d_e-2=d_{e-2}$, we have $\mathbf b\in\mathcal A^{d_{e-2}}$.
Put
\[
 j=e-2,\quad M_j=m-2,\quad \gamma=2r,\quad
 \delta=mr,\quad \beta=\alpha-mr,\quad
 \zeta=z_0/\pa_{2r}.
\]
Then $\delta=M_jr+\gamma$, $|\zeta|=1$ and $N_e=N_j+2$.
We express the equations in terms of the sum and product
of $x$ and $x'$. We recover the ordered pair $(x,x')$ in
Proposition~\ref{pairlength}.
Put $Z=\pa_r X$ and
\[
 B_J=\frac{x+x'}{\pa_\beta\pa_r},\qquad
 P_J=-\frac{xx'}{\pa_{2r}}.
\]
By Lemma~\ref{paironly}, we have $v(B_J)=v(P_J)=0$.
Put $W=1-P_JZ^2$.
Since $\pa_{2r}=\pa_r^2$, we have
\[
\begin{aligned}
 (1-xX)(1-x'X)&=W-\pa_\beta B_JZ,\\
 (1+xX)(1+x'X)&=W+\pa_\beta B_JZ.
\end{aligned}
\]
Let $E_{\inr}$ be the polynomial \eqref{polynomial}
for the remaining tuple $\mathbf b$, expressed in the
variable $Z$.
Since both outer exponents are $1$, we obtain
\begin{equation}\label{factor}
 E_r=E_{\inr}(W-\pa_\beta B_JZ)(W+\pa_\beta B_JZ)^{p-1}.
\end{equation}

\begin{lemma}\label{pairdivision}
Let $(x_i,y_i)$ be a boundary solution of \eqref{last}
with $J=\{i_1,i_2\}$.
Then the polynomial $H_r$ of \eqref{map} has a unique
decomposition
\begin{equation}\label{division}
 H_r=WH_{\inr}+R_J,
\end{equation}
where $H_{\inr}(0)=1$, $\deg H_{\inr}\le N_j$ and
$R_J\in Z\mathcal O+Z^2\mathcal O$. Moreover,
\begin{equation}\label{smallrem}
 v(R_J)\ge\beta/p,\qquad v(E_{\inr}-H_{\inr}^p)\ge\beta,
\end{equation}
where $v$ denotes the minimum coefficient valuation.
\end{lemma}

\begin{proof}
By Lemma~\ref{aux}(1), $H_r\in\mathcal O[Z]$.
Since $H_r(0)=W(0)=1$, $(H_r-W)/Z$ belongs to $\mathcal O[Z]$.
Since the leading coefficient of $W$ is a unit, polynomial
division gives unique $Q,L_0\in\mathcal O[Z]$ with
\[
 (H_r-W)/Z=WQ+L_0,\qquad \deg L_0<2.
\]
Putting $H_{\inr}=1+ZQ$ and $R_J=ZL_0$ gives \eqref{division},
with $\deg H_{\inr}\le N_e-2=N_j$.
By Lemma~\ref{profile}(i) and \eqref{iff}, we have
$v(\Phi_r)\ge\beta$. Formula \eqref{factor} gives
$v(E_r-W^pE_{\inr})\ge\beta$.
Suppose that $b_0=v(R_J)<\beta/p$.
Since $pb_0<1+b_0$, only $R_J^p$ contributes at
valuation $pb_0$ on the right of the identity
\[
 W^p(E_{\inr}-H_{\inr}^p)=\Phi_r-(E_r-W^pE_{\inr})+H_r^p-(WH_{\inr})^p.
\]
By multiplicativity of the Gauss valuation, reduction
after normalization gives
$\bar W^p\mid(\overline{R_J/\pa_{b_0}})^p$.
Hence $\bar W\mid\overline{R_J/\pa_{b_0}}$.
This is impossible since the latter is nonzero of degree
at most two with zero constant term, whereas
$\deg\bar W=2$ and $\bar W(0)=1$.
Hence $v(R_J)\ge\beta/p$.
Since $pv(R_J)\ge\beta$ and $1+\beta/p>\beta$,
the binomial expansion gives
\[
 v\bigl(H_r^p-(WH_{\inr})^p\bigr)\ge\beta.
\]
Since $v(W)=0$, the same identity gives
$v(E_{\inr}-H_{\inr}^p)\ge\beta$.
\end{proof}

Write
\[
 R_J=\pa_{\beta/p}(aZ+bZ^2),\qquad
 S=\frac{E_{\inr}-H_{\inr}^p}{\pa_\beta},\qquad
 C_q=[Z^q]S\quad(q\in I_j).
\]
We show that the inner coordinates and the $C_q$ give a point
of $\mathcal X_j(\mathbf b;r,2r)$.
By Lemma~\ref{pairdivision}, $a,b$ and all $C_q$ are integral.
By Proposition~\ref{shell}(ii), all inner coordinates $x_i$
have valuation greater than $\rs$.
Since $H_{\inr}$ is integral in $Z=\pa_r X$, its coefficient
of degree $i$ in $X$ has valuation at least $ir>ir_y$ for $i>0$.
Since $r<\rs<\rc$, we have $\bar E_{\inr}=1$.
By \eqref{smallrem}, $\bar H_{\inr}^{\,p}=\bar E_{\inr}=1$,
hence $\bar H_{\inr}=1$.
If $j>0$, Lemma~\ref{polesplit} and \eqref{primitive}
give inner depth $mr>pUr$ and pole order $M_j+1$ at zero.
Hence $C_{M_j}$ is a unit by \eqref{coef}.
Thus every boundary solution with $J=\{i_1,i_2\}$ determines,
through the symmetric expressions $B_J,P_J$, a point of
\begin{equation}\label{ambient}
 \mathcal U=\mathcal X_j(\mathbf b;r,2r)\times
 \{\,|B_J|=|P_J|=1,\ |a|,|b|\le1\,\}.
\end{equation}

We now work on all of $\mathcal U$. In its first factor,
$E_{\inr}$ and $H_{\inr}$ are the comparison and auxiliary
polynomials for the inner tuple, written in $Z=\pa_r X$.
Define $R_J=\pa_{\beta/p}(aZ+bZ^2)$ and then $E_r,H_r$ by
\eqref{factor} and \eqref{division}.
Put $L=\Phi_r/\pa_\beta$. Since $\beta+mr=\alpha$ and $M=m+2$,
we have
\[
 \frac{\lambda^p}{\pa_\beta\pa_r^m}=1,\qquad
 \frac{\lambda^p z_0}{\pa_\beta\pa_r^M}
 =\frac{z_0}{\pa_{2r}}=\zeta.
\]
Thus the equations \eqref{last} for the original tuple become
\begin{equation}\label{pairtarget}
 [Z^q](L-Z^m-\zeta Z^M)=0\qquad(q\in I_e).
\end{equation}
We impose no vanishing outside $I_e$.

\begin{lemma}\label{pairreduction}
Let $\mathcal U$ and $L$ be as defined above.
Then the following hold.
\begin{enumerate}
\item[(i)] The polynomial $L$ is integral on $\mathcal U$, and its
reduction at each geometric closed point is
\begin{equation}\label{pairred}
 \bar L=(1-\bar P_J^pZ^{2p})\bar S
 -2\bar B_JZ(1-\bar P_JZ^2)^{p-1}-\bar a^pZ^p-\bar b^pZ^{2p}.
\end{equation}
\item[(ii)] After an invertible triangular transformation of the
equations in \eqref{pairtarget} indexed by $Q_e$, their left sides
agree, up to terms of absolute value less than one, with
\begin{equation}\label{primeqs}
 C_q-2B_JP_J^{k_q}\quad(q\in Q_j),\qquad
 -2B_JP_J^{k_m}-1,\qquad-2B_JP_J^{k_M}-\zeta,
\end{equation}
where $k_q=(q-1)/2$.
\item[(iii)] Put $U_0(V)=\sum_{i=1}^{N_j}C_{pi}V^i$.
The left sides of the equations in \eqref{pairtarget}
indexed by $pi$ for $1\le i\le N_e$ agree, up to terms
of absolute value less than one, with the coefficients
of $V^i$ for $1\le i\le N_j+2$ in
\begin{equation}\label{pqs}
 (1-P_J^pV^2)U_0(V)-(a^p+2B_JP_J^{(p-1)/2})V-b^pV^2.
\end{equation}
\end{enumerate}
\end{lemma}

\begin{proof}
We first prove (i).
By Proposition~\ref{chart}(ii), $S$ is integral and
$[Z^q]\bar S=0$ for $q>M_j$ prime to $p$.
Since $v(\pa_\beta)=\beta>0$, expanding \eqref{factor}
gives
\[
 E_r=E_{\inr}
 \left(W^p+(p-2)\pa_\beta B_JZW^{p-1}\right)
 \pmod{\pa_\beta\mathfrak m[Z]},
\]
where $\mathfrak m$ is the maximal ideal of $\mathcal O$.
Since $R_J=\pa_{\beta/p}(aZ+bZ^2)$ and
$1+\beta/p>\beta$, the binomial expansion of
\eqref{division} gives
\[
 H_r^p=(WH_{\inr})^p+R_J^p
 \pmod{\pa_\beta\mathfrak m[Z]}.
\]
Since $E_{\inr}-H_{\inr}^p=\pa_\beta S$, we obtain
\[
 L=W^pS+(p-2)E_{\inr}B_JZW^{p-1}
 -(aZ+bZ^2)^p
 \pmod{\mathfrak m[Z]}.
\]
In particular, $L$ is integral.
Since $\bar E_{\inr}=1$ and $\bar W=1-\bar P_JZ^2$,
reduction gives
\[
 \bar L=(1-\bar P_J^pZ^{2p})\bar S
 -2\bar B_JZ(1-\bar P_JZ^2)^{p-1}
 -\bar a^pZ^p-\bar b^pZ^{2p}.
\]
This proves (i).

We next prove (ii).
For $q\in Q_e$, put
\[
 A_q=[Z^q](L-Z^m-\zeta Z^M).
\]
Since
$(1-P_J^pZ^{2p})^{-1}
 =\sum_{i\ge0}P_J^{pi}Z^{2pi}$,
the coefficient of degree $q$ in
$(1-P_J^pZ^{2p})^{-1}(L-Z^m-\zeta Z^M)$ is
\[
 A'_q=A_q+
 \sum_{\substack{i\ge1\\q-2pi>0}}
 P_J^{pi}A_{q-2pi}.
\]
Since $q-2pi\in Q_e$ whenever $q-2pi>0$,
the passage from $(A_q)_{q\in Q_e}$ to
$(A'_q)_{q\in Q_e}$ is an invertible triangular
transformation with diagonal entries equal to one.
By \eqref{pairred}, we have
\[
 \frac{\bar L}{1-\bar P_J^pZ^{2p}}
 =\bar S-\frac{2\bar B_JZ}{1-\bar P_JZ^2}-\frac{\bar a^pZ^p+\bar b^pZ^{2p}}
 {1-\bar P_J^pZ^{2p}}.
\]
Since
$-2\bar B_JZ/(1-\bar P_JZ^2)
 =-2\bar B_J\sum_{k\ge0}\bar P_J^kZ^{2k+1}$,
its coefficient of degree $q\in Q_e$ is
\[-2\bar B_J\bar P_J^{k_q},\] where $k_q=(q-1)/2$.
The last term contributes only in degrees divisible by $p$.
Since $M-m=2<2p$, multiplication by
$(1-\bar P_J^pZ^{2p})^{-1}$ does not change the
coefficients of the target polynomial
$Z^m+\bar\zeta Z^M$ in degrees at most $M$.
Since $Q_e=Q_j\sqcup\{m,M\}$ and
$[Z^q]\bar S=0$ for $q>M_j$ prime to $p$, we obtain
\[
 \bar A'_q=
 \begin{cases}
 \bar C_q-2\bar B_J\bar P_J^{k_q} & (q\in Q_j),\\
 -2\bar B_J\bar P_J^{k_m}-1 & (q=m),\\
 -2\bar B_J\bar P_J^{k_M}-\bar\zeta & (q=M).
 \end{cases}
\]
This proves (ii).

Finally, we prove (iii).
We leave the equations of degrees divisible by $p$
unchanged.
In the residue polynomial ring of characteristic $p$,
we have
\[
 Z(1-\bar P_JZ^2)^{p-1}
 =\sum_{i=0}^{p-1}\bar P_J^iZ^{2i+1}.
\]
The only term whose degree is divisible by $p$
occurs at $i=(p-1)/2$.
Since $1-\bar P_J^pZ^{2p}$ contains only terms of
degrees divisible by $p$, the coefficients of
degrees divisible by $p$ in \eqref{pairred}
are obtained from
\[
 (1-\bar P_J^pV^2)\bar U_0(V)
 -(\bar a^p+2\bar B_J\bar P_J^{(p-1)/2})V
 -\bar b^pV^2,
\]
where $V=Z^p$.
Taking the coefficients of $V^i$ for
$1\le i\le N_j+2$ gives \eqref{pqs}.
\end{proof}

\begin{lemma}\label{pairdeformation}
Fix $i_1<i_2$ with $a_{i_1}=a_{i_2}=1$ and a parameter
$z_0$ with $v(z_0)=2r$ and $r_1\le r\le r_2$.
Let $\mathcal Y$ be the closed subspace of $\mathcal U$
in \eqref{ambient} defined by the coefficient equations
\eqref{pairtarget}.
Then $\mathcal Y$ is finite over $K_0$ and has length
$p^2\ell_j(\mathbf b)$.
\end{lemma}

\begin{proof}
We first construct a deformation of the coefficient equations.
Let $F_1=(F_{1,q})_{q\in I_e}$ be the tuple of left sides
obtained by the invertible triangular transformation in
Lemma~\ref{pairreduction}(ii), and let
$F_0=(F_{0,q})_{q\in I_e}$ be the corresponding tuple
of left sides in \eqref{primeqs} and \eqref{pqs}.
Since the transformation is invertible, $F_1=0$ defines
the same closed subspace $\mathcal Y$ as \eqref{pairtarget}.
Over the closed unit disk with coordinate $\theta$,
consider the equations
\[
 F_0+\theta(F_1-F_0)=0
\]
together with the inner coefficient equations
\eqref{chartmap}.
Let $\mathcal Y_\theta$ denote the fiber at $\theta$.
In particular, $\mathcal Y_1=\mathcal Y$.

We next show that the residues of all coordinates other
than $\theta$ are fixed throughout the deformation.
By Lemma~\ref{pairreduction}(ii)--(iii), the entries of
$F_1-F_0$ have absolute value less than one at every
geometric closed point of $\mathcal U$.
Since $|\theta|\le1$, every solution satisfies the
residue equations of $F_0$.
The last two equations of \eqref{primeqs} give
\[
 \bar P_J=\bar\zeta,\qquad
 \bar B_J=-\frac{1}{2\bar\zeta^{k_m}},
\]
and the other equations give
$\bar C_q=2\bar B_J\bar P_J^{k_q}$ for $q\in Q_j$.
By \eqref{pqs}, we have
\[
 (1-\bar P_J^pV^2)\bar U_0(V)
 =(\bar a^p+2\bar B_J\bar P_J^{(p-1)/2})V+\bar b^pV^2.
\]
Since $\bar P_J\ne0$ and $\bar U_0(0)=0$,
the left side has degree at least three unless
$\bar U_0=0$.
Since the right side has degree at most two,
we obtain $\bar U_0=0$.
Consequently, $\bar C_{pi}=0$ for every $i$, and
\[
 \bar a^p=-2\bar B_J\bar P_J^{(p-1)/2},
 \qquad \bar b^p=0.
\]
Since Frobenius is injective on $k$,
the residues of $a$ and $b$ are uniquely determined.
Write $x_i^{\rm in}$ for the inner coordinates and
$y_i^{\rm in}$ for the coefficients of $H_{\inr}$
in the variable $X$.
The corresponding coordinates on the closed unit
polydisk are
\[
 \widetilde x_i=x_i^{\rm in}/\pa_{\rs},\qquad
 \widetilde y_i=y_i^{\rm in}/\pa_{ir_y}.
\]
Since \eqref{strict} gives
$v(x_i^{\rm in})>\rs$ and $v(y_i^{\rm in})>ir$,
and since $r>r_y$, we have
$v(\widetilde x_i)>0$ and $v(\widetilde y_i)>0$.
Thus all these coordinates have residue zero.

We now apply Lemma~\ref{flat} to show that the
deformation is finite locally free over the $\theta$-disk.
Put $s_j=d_j+N_j=\#I_j$.
Apart from $\theta$, the variables are
\[
 \widetilde x_1,\ldots,\widetilde x_{d_j},\quad
 \widetilde y_1,\ldots,\widetilde y_{N_j},\quad
 (C_q)_{q\in I_j},\quad B_J,P_J,a,b.
\]
The defining equations are
\[
 \begin{cases}
 [Z^q](E_{\inr}-H_{\inr}^p)-\pa_\beta C_q=0
       &(q\in I_j),\\
 F_{0,q}+\theta(F_{1,q}-F_{0,q})=0
       &(q\in I_e).
 \end{cases}
\]
Since $\#I_e=s_j+4$ by Lemma~\ref{indexcount},
the numbers of variables and equations are both
$2s_j+4$.
To impose the conditions $|B_J|=|P_J|=1$,
we adjoin two variables $B_J',P_J'$ and two equations
\[
 B_JB_J'=1,\qquad P_JP_J'=1.
\]
If $j>0$, we also adjoin a variable $C_{M_j}'$ and
the equation $C_{M_j}C_{M_j}'=1$.
The deformation is thus defined in a closed unit
polydisk over the smooth connected $\theta$-disk
by as many equations as disk coordinates.
Since $B_J,P_J$ and, for $j>0$, $C_{M_j}$ have fixed nonzero
residues, their inverses also have fixed residues.
Since every disk coordinate has a fixed residue value,
Lemma~\ref{flat} gives finite local freeness over
the $\theta$-disk.
In particular, $\mathcal Y_0$ and $\mathcal Y_1$
have the same length.

Finally, we compute the length of $\mathcal Y_0$.
At $\theta=0$, the equations \eqref{primeqs} give
\[
 P_J=\zeta,\qquad B_J=-\frac{1}{2\zeta^{k_m}},\qquad
 C_q=2B_J\zeta^{k_q}\quad(q\in Q_j).
\]
If $j>0$, then $M_j\in Q_j$.
Since $M_j=m-2$, we have $k_{M_j}=k_m-1$ and hence
$C_{M_j}=-\zeta^{-1}$.
Since $|\zeta|=1$, the coefficient $C_{M_j}$ is a unit.
Since $P_J$ is a unit, the coefficient of $V^{N_j+2}$
in \eqref{pqs} gives $-P_J^pC_{pN_j}=0$, and hence
$C_{pN_j}=0$.
Repeating this argument in descending order of degree,
we obtain $C_{pi}=0$ for every $1\le i\le N_j$.
Thus $U_0=0$.
The remaining two equations are
\[
 a^p=-2B_J\zeta^{(p-1)/2},\qquad b^p=0.
\]
Let $A_{\inr}$ be the coordinate algebra of the inner fiber
with the prescribed $C_q$.
The coordinate algebra of $\mathcal Y_0$ is
\[
 A_{\inr}[a,b]/(a^p+2B_J\zeta^{(p-1)/2},b^p).
\]
It is free of rank $p^2$ over $A_{\inr}$ with basis
$a^ub^v$ for $0\le u,v<p$.
Since Proposition~\ref{chart}(i) gives
$\dim_{K_0}A_{\inr}=\ell_j(\mathbf b)$, we obtain
\[
\begin{aligned}
 \operatorname{length}(\mathcal Y)
 &=\operatorname{length}(\mathcal Y_1)\\
 &=\operatorname{length}(\mathcal Y_0)\\
 &=p^2\ell_j(\mathbf b).
\end{aligned}
\]
\end{proof}

\begin{proposition}\label{pairlength}
Fix $i_1<i_2$ with $a_{i_1}=a_{i_2}=1$.
Let $\mathbf b$ be the tuple obtained by deleting these two
entries from $\mathbf a$, and put $j=e-2$.
The total length of the boundary solutions $Q$ of
\eqref{last} with $J(Q)=\{i_1,i_2\}$ is
\[
 \sum_{Q:\,J(Q)=\{i_1,i_2\}} n_Q=2p^2\ell_j(\mathbf b).
\]
In particular, their normalized contribution to
$p^{-N_e}L_2^{\rm bd}(\mathbf a,z_0)$ is
\[
 p^{-N_e}\sum_{Q:\,J(Q)=\{i_1,i_2\}}n_Q
 =2\nu_j(\mathbf b).
\]
\end{proposition}

\begin{proof}
Put $J=\{i_1,i_2\}$. Enlarge $K_0$ to contain $z_0$ and the
scaling constants in use. This does not change geometric lengths.
In the fiber of \eqref{last} with $s_0=r_-$, let $\mathcal V_J$
be the affinoid domain given by
\[
 |x/\pa_r|=|x'/\pa_r|=|B_J|=|P_J|=1,\qquad
 v(x_i)\ge\rs\ (i\notin J),\quad v(y_i)\ge ir.
\]
Here $B_J$ and $P_J$ are the functions of $x,x'$ defined at the
start of this subsection. By Proposition~\ref{shell}(ii),
Lemma~\ref{paironly} and Lemma~\ref{aux}(1), the geometric points
of $\mathcal V_J$ are exactly the boundary solutions with outer
set $J$. The fiber is finite by Lemma~\ref{norm-family}.
After a finite splitting extension its algebra is a product of
local Artin algebras, and restriction to $\mathcal V_J$ retains
precisely the factors indexed by these solutions. In particular,
\[
 \dim_{K_0}\mathcal O(\mathcal V_J)=\sum_{Q:\,J(Q)=J}n_Q.
\]

Let $C=\mathcal O(\mathcal Y)$, where $\mathcal Y$ is the
finite space of Lemma~\ref{pairdeformation}. The sum and product
of $x/\pa_r$ and $x'/\pa_r$ are $\pa_\beta B_J$ and $-P_J$.
To record the ordering of these two roots, form the algebra
\begin{equation}\label{quadratic}
 \widetilde C=C[w]/(w^2-\pa_\beta B_Jw-P_J).
\end{equation}
It is free of rank two over $C$. Its discriminant reduces to
$4\bar P_J\ne0$ at every geometric point, since $p$ is odd and
$\beta>0$. Hence $\widetilde C$ is also \'etale over $C$.

We give inverse homomorphisms between $\mathcal O(\mathcal V_J)$
and $\widetilde C$. In these finite algebras we can check the
bounds on disk coordinates at geometric points. To see this,
pass to a finite splitting field. In each local factor an
element with absolute value at most one at the closed point
is the sum of an integral scalar and a nilpotent. Its powers
are bounded by the binomial formula. The same argument applies
to its inverse when its value at the point has absolute value one.
Thus the formulas below give bounded maps from the corresponding
Tate algebras, including the inverse coordinates of the annuli.

First define $\mathcal O(\mathcal V_J)\to\widetilde C$ by
keeping the inner $x_i$ in their original order and setting
\[
 x=\pa_r w,\qquad x'=\pa_r(\pa_\beta B_J-w),\qquad
 y_i=\pa_r^i[Z^i]\bigl(WH_{\inr}+\pa_{\beta/p}(aZ+bZ^2)\bigr).
\]
At each geometric point, $\bar w^2=\bar P_J\ne0$, and the second
root reduces to $-\bar w$. The inner coordinates satisfy
\eqref{strict}, and the polynomial in parentheses is integral.
This gives all the bounds defining $\mathcal V_J$.
The quadratic relation gives the prescribed sum and product
in $\widetilde C$ itself. Thus \eqref{factor} and \eqref{division}
hold in $\widetilde C[Z]$. Since $Z=\pa_r X$, we have
\[
 \pa_\beta\pa_r^q[Z^q](L-Z^m-\zeta Z^M)
 =\Phi_q-\lambda^p\bigl(\mathbf1_{q=m}+z_0\mathbf1_{q=M}\bigr)
 \qquad(q\in I_e).
\]
Thus \eqref{pairtarget} implies \eqref{last} in $\widetilde C$.

For the reverse map $\widetilde C\to\mathcal O(\mathcal V_J)$,
send $w$ to $x/\pa_r$ and use the defining formulas for $B_J,P_J$.
Then $w$ satisfies the relation in \eqref{quadratic}.
In $\mathcal O(\mathcal V_J)[Z]$
divide $(H_r-W)/Z$ by $W=1-P_JZ^2$, writing
\[
 (H_r-W)/Z=WQ+L_0,\qquad \deg L_0<2.
\]
Since $-P_J$ is a unit, the quotient and remainder are unique
even over this possibly nonreduced ring. Set
\[
 H_{\inr}=1+ZQ,\qquad a+bZ=L_0/\pa_{\beta/p},\qquad
 C_q=\pa_\beta^{-1}[Z^q](E_{\inr}-H_{\inr}^p)\quad(q\in I_j).
\]
Keep the inner $x_i$ and take $y_i^{\rm in}=\pa_r^i[Z^i]H_{\inr}$.
The bounds in \eqref{smallrem} and the argument preceding
\eqref{ambient} give all the required inequalities, including
$|C_{M_j}|=1$ when $j>0$. The formulas for $C_q$ give
\eqref{chartmap}. Since each $\pa_\beta\pa_r^q$ is invertible,
the displayed coefficient identity gives \eqref{pairtarget}
in $\mathcal O(\mathcal V_J)$.

The sum and product recover $B_J,P_J$, and the first root
recovers the ordered pair. Uniqueness of division recovers
$H_{\inr},a,b$, while \eqref{chartmap} recovers every $C_q$.
Conversely, recombining the quotient and remainder recovers
$H_r$ and hence every $y_i$. Thus both composites fix all
coordinate functions, including the inverse coordinates.
This proves the isomorphism of affinoid spaces
$\mathcal V_J\simeq\operatorname{Sp}(\widetilde C)$.
By Lemma~\ref{pairdeformation},
\[
 \sum_{Q:\,J(Q)=J} n_Q
 =\dim_{K_0}\widetilde C=2\dim_{K_0}C=2p^2\ell_j(\mathbf b).
\]
Since $N_e=N_j+2$, the normalized contribution is
\[
 p^{-N_e}2p^2\ell_j(\mathbf b)=2\nu_j(\mathbf b).
\]
\end{proof}

\section{Positivity and lifting}\label{sec:end}

In this section, we complete the proof of
Theorem~\ref{main}.
We first prove the positivity of the normalized lengths
and then use it to construct the required lifts.
For the induction step with $n\ge2$, let
$\psi=\kk_{n-1}(A)$ be the fixed quotient character
satisfying the induction hypothesis, and let
$U=u_{n-1}$ be the final upper jump of its reduction.
After a finite extension of $K_0$, fix a reference
character
\[
 \chi_*=\kk_n(A)+\kk_1(G_*)
\]
with good reduction of final upper jump $pU$,
as in Proposition~\ref{equal}.

Recall that, for each integer $0\le e<p$, we put
\[
 M_e=pU+2e,\qquad
 d_e=\frac{M_e-U}{2},\qquad
 N_e=N_0+e,
\]
and consider tuples
$\mathbf a=(a_1,\ldots,a_{d_e})\in\mathcal A^{d_e}$,
where $\mathcal A=\{1,\ldots,(p-1)/2\}$.

For each such tuple, let $B_e(\mathbf a)$ be the
affinoid algebra defined by the coefficient equations
\eqref{normal} for an ordinary target.
Recall from \eqref{lengthdef} that
\[
 \ell_e(\mathbf a)=\dim_{K_0}B_e(\mathbf a),
 \qquad
 \nu_e(\mathbf a)=p^{-N_e}\ell_e(\mathbf a).
\]
By Proposition~\ref{ordinary}(i), these lengths are
independent of the choice of ordinary target.
Since a nonzero finite-dimensional $K_0$-algebra
has a closed point over a finite extension of $K_0$,
it suffices to find, for each $0\le e<p$, a tuple
$\mathbf a\in\mathcal A^{d_e}$ with
$\nu_e(\mathbf a)>0$.
For such a tuple, the coefficient equations admit
a solution for every ordinary target after a finite
extension of $K_0$.

\subsection{The recurrence and its solution}

For $\mathbf a\in\mathcal A^{d_e}$, put
$c(\mathbf a)=\#\{i:a_i=1\}$.
Recall from Corollary~\ref{max} that
\[
 h=\max\{c(\mathbf b)\mid
 \mathbf b\in\mathcal A^{d_0},\
 \ell_0(\mathbf b)>0\}.
\]
Since the reference tuple has positive length,
this maximum is well defined.

\begin{theorem}\label{positive}
For each $0\le e<p$ and $\mathbf a\in\mathcal A^{d_e}$,
put
\[
 c(\mathbf a)=\#\{i:a_i=1\},\qquad
 \nu_e(\mathbf a)=p^{-N_e}\ell_e(\mathbf a),
\]
where $\ell_e(\mathbf a)$ is the length defined in
\eqref{lengthdef}.
Let
\[
 h=\max\{c(\mathbf b)\mid
 \mathbf b\in\mathcal A^{d_0},\
 \ell_0(\mathbf b)>0\}.
\]
Choose $\mathbf a^0\in\mathcal A^{d_0}$ such that
$\ell_0(\mathbf a^0)>0$ and $c(\mathbf a^0)=h$.
For each integer $0\le e<p$, let
\[
 \mathbf a^e=(\mathbf a^0,\underbrace{1,\ldots,1}_{e})
 \in\mathcal A^{d_e}.
\]
Then
\begin{equation}\label{maincount}
 \nu_e(\mathbf a^e)
 =2\,\frac{(h+e)!}{h!}\,\nu_0(\mathbf a^0)>0
 \qquad(1\le e<p).
\end{equation}
Moreover, the initial value is given by
\[
 \nu_0(\mathbf a^0)
 =\operatorname{length}_k\mathcal M_{\mathbf a^0},
\]
where $\mathcal M_{\mathbf a^0}$ is the scheme defined
by the moment equations \eqref{moment}.
\end{theorem}

\begin{proof}
Put $T_e=\nu_e(\mathbf a^e)$ for $0\le e<p$.
Fix $z_0$ with $2r_1\le v(z_0)\le2r_2$.
For $1\le e<p$, divide \eqref{normid} for $\mathbf a^e$
by $p^{N_e}$. Since $N_e=N_{e-1}+1$, we obtain
\[
 T_e+p^{-N_e}\sum_{l=2}^e w_l L_l^{\rm bd}(\mathbf a^e,z_0)
 =2\sum_{i=1}^{d_e}\nu_{e-1}\bigl((\mathbf a^e)^{\widehat i}\bigr).
\]

We first compute the sum on the right.
Since $c(\mathbf a^e)=h+e$, deleting an entry other than $1$
leaves $h+e$ entries equal to $1$.
By Corollary~\ref{max}, the resulting tuple has length zero
at level $e-1$.
Deleting any of the $h+e$ entries equal to $1$ gives
$\mathbf a^{e-1}$ up to permutation.
Permuting the exponents merely relabels the corresponding
coordinates in the coefficient equations and preserves lengths.
Thus the right side equals $2(h+e)T_{e-1}$.

We next compute the boundary contribution on the left.
For $e=1$ the sum is empty.
For $e\ge2$, Corollary~\ref{onlyone} and Lemma~\ref{paironly}
show that each boundary solution has a unique set $J$ of two
outer indices, both with exponent $1$.
There are $\binom{h+e}{2}$ choices for this unordered set.
Deleting the two entries gives $\mathbf a^{e-2}$ up to
permutation. By Proposition~\ref{pairlength}, each set
contributes $2T_{e-2}$ to the normalized length, including
both orders of the two coordinates. Hence
\[
 p^{-N_e}L_2^{\rm bd}(\mathbf a^e,z_0)
 =\binom{h+e}{2}\,2T_{e-2}
 =(h+e)(h+e-1)T_{e-2}.
\]

It remains to include the weight $w_2$ in \eqref{normid}.
By \eqref{sumv}, $w_2=2$ when $e=2$ and $w_2=1$ when $e>2$.
Substituting the two contributions into the normalized
identity gives
\begin{equation}\label{rec}
\begin{aligned}
 T_1&=2(h+1)T_0,\\
 T_2+2(h+2)(h+1)T_0&=2(h+2)T_1,\\
 T_e+(h+e)(h+e-1)T_{e-2}
 &=2(h+e)T_{e-1}\qquad(3\le e<p).
\end{aligned}
\end{equation}
Put $t_e=h!T_e/(h+e)!$ in $\mathbb Q$.
Dividing the equations in \eqref{rec} by $(h+e)!/h!$ gives
\[
 t_1=t_2=2t_0,\qquad
 t_e-t_{e-1}=t_{e-1}-t_{e-2}
 \quad(3\le e<p).
\]
Hence $t_e=2t_0>0$ for $1\le e<p$,
proving \eqref{maincount}.
The last assertion follows from Corollary~\ref{eqsupport}.
\end{proof}

Since the scheme $\mathcal M_{\mathbf a^0}$ defined
in \eqref{moment} depends only on $p$, $U$ and
$\mathbf a^0$ over the fixed field $k$,
the normalized lengths in \eqref{maincount}
are integers independent of the choice of the
quotient lift.

\subsection{Lifting the prescribed action}

\begin{proof}[Proof of Theorem~\ref{main}]
Let $k$ be an algebraically closed field of characteristic
$p>2$, and let $n\ge1$.
We prove the induction statement of \S\ref{sec:setting}
over every such field $k$.
By \cite[Proposition~1.11]{O}, it suffices to consider
actions without essential ramification.
Fix a faithful action
\[
 D_{p^n}=C_{p^n}\rtimes C_2
 \hookrightarrow\operatorname{Aut}_k(k[[z]])
\]
without essential ramification, and fix a generator
$\sigma_0$ of $C_{p^n}$ and an involution $\iota$
such that
\[
 \iota\sigma_0\iota^{-1}=\sigma_0^{-1}.
\]
Choose the common coordinate $x$ as in
\S\ref{sec:depth}, with
\[
 k[[z]]^{C_{p^n}}=k[[x]],\qquad
 \iota(x)=-x.
\]
For $1\le i\le n$, let
$\bar Y_i\to\mathbb P^1_k$ be the marked cyclic
quotient cover of degree $p^i$ of the associated
Harbater--Katz--Gabber cover, with character
\[
 \bar\chi_i\in H^1(k(x),\mathbb Z/p^i).
\]
We also write $\iota$ for the induced involution on
each $\bar Y_i$.
These characters are unramified away from $x=0$
and satisfy
\[
 p\bar\chi_i=\bar\chi_{i-1}
 \qquad(2\le i\le n).
\]
Write $u_1,\ldots,u_n$ for the upper jumps of
$\bar\chi_n$.
Since the action has no essential ramification and
all the upper jumps are odd, we have
\[
 u_i=pu_{i-1}+2e_i,\qquad 0\le e_i<p
 \qquad(2\le i\le n).
\]
We construct lifts of the characters $\bar\chi_i$
successively, preserving the cyclic marking and
the involution.
At each step, we require good reduction and the bound
$v(T(P))>c_p/u_i$ at every branch point $P$ of
the degree-$p^i$ cyclic cover.
We also choose the identifications of the special
fibers with the prescribed covers $\bar Y_i$
compatibly with the quotient maps.

We first prove the induction statement for $n=1$.
Consider the degree-$p$ cyclic cover defined by
$\bar\chi_1$ and the associated $D_p$-action.
Since the KGB obstruction vanishes for $D_p$ by
\cite[Theorem~1.2]{CGHKGB},
\cite[Claim~4.1 and Lemma~4.2]{O} gives a lift
of this marked cover with good reduction and
a compatible involution.
Here we use the change of parameter already made
in \S\ref{sec:depth} for the entire tower.
After a finite extension of $K_0$, the lifted
cyclic cover is defined by a character
\[
 \chi_1\in H^1(K_0(T),\mathbb Z/p)
\]
with reduction $\bar\chi_1$.
The involution $T\mapsto-T$ sends $\chi_1$ to
$-\chi_1$, and every branch point $P$ of $\chi_1$
satisfies
\[
 v(T(P))>\frac{c_p}{u_1}.
\]
We fix a $D_p$-equivariant identification of the
special fiber with $\bar Y_1$.
This proves the assertion for $n=1$.

Suppose that $n\ge2$ and that the induction statement
holds for $n-1$.
Put $U=u_{n-1}$.
By the induction hypothesis, after a finite extension
of $K_0$, there exists a marked cyclic cover of
degree $p^{n-1}$ with good reduction $\bar\chi_{n-1}$
and a compatible involution.
Let
\[
 \psi=\kk_{n-1}(A)
 \in H^1(K_0(T),\mathbb Z/p^{n-1})
\]
be its character, written in the Kummer form of
Lemma~\ref{fixedkummer}.
Every branch point $P$ of $\psi$ satisfies
\[
 v(T(P))>\frac{c_p}{U}=\rc.
\]
By Proposition~\ref{equal}, after a further finite
extension of $K_0$, there exists a reference character
\[
 \chi_*=\kk_n(A)+\kk_1(G_*)
\]
with good reduction, satisfying $p\chi_*=\psi$,
whose reduction $\bar\chi_*$ has final upper jump $pU$.

We now determine the target coefficients needed to
obtain the prescribed reduction $\bar\chi_n$.
Write
\[
 u_n=M_e=pU+2e,\qquad 0\le e<p.
\]
Since the chosen cyclic markings are compatible,
we have
\[
 p\bar\chi_n=p\bar\chi_*=\bar\chi_{n-1}.
\]
Since both $\bar\chi_n$ and $\bar\chi_*$ are
unramified away from $x=0$ and are negated by
$x\mapsto-x$, Lemma~\ref{target} shows that
$\bar\chi_n-\bar\chi_*$ is the Artin--Schreier
character represented by
\[
 \sum_{q\in Q_e}b_qx^{-q},\qquad b_q\in k,
\]
where $b_{M_e}\ne0$ if $e>0$.
Choose integral lifts $f_q$ of the coefficients $b_q$.
By Lemma~\ref{target}, the tuple $(f_q)_{q\in Q_e}$
is an ordinary target for \eqref{normal}.

We next show that the coefficient equations
\eqref{normal} admit a solution for this target.
If $e=0$, the reference tuple has positive length.
If $e>0$, Theorem~\ref{positive} gives a tuple
$\mathbf a\in\mathcal A^{d_e}$ with
$\nu_e(\mathbf a)>0$.
Since $\ell_e(\mathbf a)=p^{N_e}\nu_e(\mathbf a)$,
Proposition~\ref{ordinary}(i) gives, in either case,
\[
 0<\dim_{K_0}B_e(\mathbf a)<\infty
\]
for the prescribed target.
Choose a maximal ideal $\mathfrak m$ of
$B_e(\mathbf a)$ and put
\[
 K'=B_e(\mathbf a)/\mathfrak m.
\]
Since $B_e(\mathbf a)$ is finite-dimensional over
$K_0$, the extension $K'/K_0$ is finite.
The images of the coordinate variables, after
undoing the rescaling in \eqref{disk}, give a solution
\[
 (x_1,\ldots,x_{d_e},y_1,\ldots,y_{N_e})
\]
of \eqref{normal} over $K'$.

Let
\[
 \chi=\kk_n(A)+\kk_1(G)
\]
be the character determined by this solution.
Since $p\kk_1(G)=0$, we have
\[
 p\chi=\kk_{n-1}(A)=\psi.
\]
By Corollary~\ref{gauss}(i) and our choice of the
target coefficients, we have
\[
 \overline{\chi-\chi_*}
 =\bar\chi_n-\bar\chi_*.
\]
Hence $\bar\chi=\bar\chi_n$ as marked characters.
By Corollary~\ref{gauss}(ii), the cyclic cover
defined by $\chi$ has good reduction with final
upper jump $M_e=u_n$.
Moreover, by Lemma~\ref{radius}, every branch
point $P$ of $\chi$ satisfies
\[
 v(T(P))>\frac{c_p}{M_e}=\frac{c_p}{u_n}.
\]

We next show that the lifted cyclic cover is compatible
with the involution and the fixed quotient cover.
The Kummer equation of the lifted cover is
\[
 Y_0^{p^n}=A(T)G(X)^{p^{n-1}},
 \qquad X=T^{-1}.
\]
Since $A(-T)=A(T)^{-1}$ and $G(-X)=G(X)^{-1}$,
this equation admits the involution
\[
 \tau\colon(T,Y_0)\longmapsto(-T,Y_0^{-1}).
\]
Let $\widetilde\sigma$ be the chosen cyclic generator acting by
$\widetilde\sigma(Y_0)=\zeta_{p^n}Y_0$.
Then $\tau\widetilde\sigma\tau^{-1}=\widetilde\sigma^{-1}$.
Put
\[
 Y=\frac{Y_0^p}{G(X)}.
\]
Since
\[
 Y^{p^{n-1}}
 =\frac{Y_0^{p^n}}{G(X)^{p^{n-1}}}
 =A(T),
\]
we recover the Kummer equation of the fixed
quotient cover.
Since the roots of unity are compatible, we have
\[
 \widetilde\sigma(Y)=\zeta_{p^n}^pY
 =\zeta_{p^{n-1}}Y.
\]
Thus $Y$ is fixed by the unique subgroup
$H=\langle\widetilde\sigma^{p^{n-1}}\rangle$ of order $p$
and generates its fixed field over $K'(T)$.
Moreover,
\[
 \tau(Y)=\frac{Y_0^{-p}}{G(-X)}
 =\frac{G(X)}{Y_0^p}=Y^{-1}.
\]
Hence the quotient map $(T,Y_0)\mapsto(T,Y)$
preserves both the cyclic marking and the involution.

We now compare the action on the special fiber
with the prescribed dihedral action, keeping the
identification at level $n-1$ fixed.
Let $R$ be the valuation ring of $K'$, and let
$\mathcal Y$ and $\mathcal Y_{n-1}$ be the smooth
integral models of the lifted cover and the fixed
quotient cover over $R$, respectively.
Since these models are the normalizations of
$\mathbb P^1_R$ in their respective function fields,
the group actions and the quotient map extend to
the integral models.
On the special fibers, the induced map has degree
$p$, since the two covers have degrees $p^n$ and
$p^{n-1}$ over $\mathbb P^1_k$.
Since it is invariant under the reduction of $H$,
it identifies $\mathcal Y_{n-1,k}$ with the quotient
of $\mathcal Y_k$ by this subgroup.
Let
\[
 f_{n-1}\colon\mathcal Y_{n-1,k}
 \xrightarrow{\sim}\bar Y_{n-1}
\]
be the $D_{p^{n-1}}$-equivariant identification
fixed at the preceding step.
Since $\bar\chi=\bar\chi_n$ as marked characters,
there exists a $C_{p^n}$-equivariant isomorphism
\[
 f\colon\mathcal Y_k\xrightarrow{\sim}\bar Y_n
\]
over $\mathbb P^1_k$.
This isomorphism induces a
$C_{p^{n-1}}$-equivariant isomorphism
\[
 g\colon\mathcal Y_{n-1,k}
 \xrightarrow{\sim}\bar Y_{n-1}.
\]
Since $g$ and $f_{n-1}$ are isomorphisms over
$\mathbb P^1_k$, the composition
$f_{n-1}\circ g^{-1}$ is a deck transformation
of $\bar Y_{n-1}$.
Since the natural homomorphism
$C_{p^n}\to C_{p^{n-1}}$ is surjective,
we may compose $f$ with a suitable power of
$\sigma_0$ to arrange that its induced isomorphism
on the quotient is precisely $f_{n-1}$.

Let $\tau_k$ denote the reduction of $\tau$ and put
\[
 \bar\tau=f\circ\tau_k\circ f^{-1}.
\]
Since $\bar\tau$ and $\iota$ both induce
$x\mapsto-x$ on the base, their composition
$\bar\tau\iota^{-1}$ is a deck transformation.
Thus
\[
 \bar\tau=\sigma_0^b\iota
\]
for some integer $b$.
Since $f$ induces $f_{n-1}$ on the quotient and
the quotient map preserves the involutions,
$\bar\tau$ and $\iota$ induce the same involution
on $\bar Y_{n-1}$.
Hence $\sigma_0^b$ acts trivially on $\bar Y_{n-1}$,
which gives
\[
 b\equiv0\pmod{p^{n-1}}.
\]
Since $\iota\sigma_0\iota^{-1}=\sigma_0^{-1}$,
we have
\[
 \sigma_0^a\bar\tau\sigma_0^{-a}
 =\sigma_0^a(\sigma_0^b\iota)\sigma_0^{-a}
 =\sigma_0^{2a+b}\iota.
\]
Since $p$ is odd and $p^{n-1}\mid b$, we can
choose an integer $a$ satisfying
\[
 a\equiv0\pmod{p^{n-1}},\qquad
 2a+b\equiv0\pmod{p^n}.
\]
Put $f'=\sigma_0^a\circ f$.
Since $C_{p^n}$ is abelian, $f'$ remains
$C_{p^n}$-equivariant.
Moreover,
\[
 f'\circ\tau_k\circ(f')^{-1}
 =\sigma_0^a\bar\tau\sigma_0^{-a}
 =\iota.
\]
Since $\sigma_0$ and $\iota$ generate $D_{p^n}$,
the isomorphism $f'$ is $D_{p^n}$-equivariant.
Since $p^{n-1}\mid a$, the deck transformation
$\sigma_0^a$ acts trivially on $\bar Y_{n-1}$.
Thus $f'$ still induces the fixed identification
$f_{n-1}$ on the quotient.
This completes the induction.

We now return to the original local action.
For each $n\ge1$, let $R$ be the valuation ring
of the field of definition of the lifted cover
constructed above, and let $\mathcal Y$ be its
smooth integral model over $R$.
Replacing $R$ by its completion and extending
the model by base change if necessary, we may
assume that $R$ is complete.
Since the special-fiber cover is totally ramified
over $x=0$, there is a unique point $P$ above the
origin.
Since the involution fixes the origin, the point $P$
is fixed by the whole group $D_{p^n}$.
Let $\pi$ be a uniformizer of $R$.
Since $\mathcal Y$ is smooth over $R$, completion
at $P$ gives
\[
 \widehat{\mathcal O}_{\mathcal Y,P}\simeq R[[Z]],
 \qquad
 \widehat{\mathcal O}_{\mathcal Y,P}/
 \pi\widehat{\mathcal O}_{\mathcal Y,P}
 \simeq k[[z]].
\]
Choosing $Z$ to reduce to the prescribed uniformizer
$z$, we obtain a faithful action
\[
 D_{p^n}\hookrightarrow
 \operatorname{Aut}_R(R[[Z]])
\]
whose reduction is the given action on $k[[z]]$.

The preceding argument applies over every
algebraically closed field of characteristic $p$
and proves the lifting assertion for actions
without essential ramification.
By \cite[Proposition~1.11]{O}, the lifting assertion
therefore holds for arbitrary jump sequences.

Finally, we show that the valuation ring of the lift
can be taken to be finite over $W(k)$.
Let $R$ denote the completion of the valuation ring
of a lift of the original action obtained above.
Then $R$ is a complete discrete valuation ring of
mixed characteristic with residue field $k$.
By Cohen's structure theorem
\cite[Tag~032A]{Stacks}, $R$ contains $W(k)$
as a coefficient ring.
Let $\pi$ be a uniformizer of $R$ and put
$a=\operatorname{ord}_\pi(p)$.
Since $pR=\pi^aR$, the classes of
$1,\pi,\ldots,\pi^{a-1}$ form a $k$-basis of $R/pR$.
Since $R$ and $W(k)$ are $p$-adically complete,
successive approximation gives
\[
 R=\sum_{i=0}^{a-1}W(k)\pi^i.
\]
Thus $R$ is finite over $W(k)$.
Choosing a parameter $Z$ reducing to the prescribed
uniformizer $z$, we obtain a lift of the given
action on $k[[z]]$ to an action on $R[[Z]]$.
\end{proof}

\section*{AI use declaration}
The author used ChatGPT to assist with language editing, checking references, and checking mathematical arguments. 
The author takes full responsibility for the content of this paper.

\end{document}